\documentclass[11pt]{amsart}
\usepackage[utf8]{inputenc}
\usepackage[T1]{fontenc}
\usepackage{amssymb,amsmath,amsthm}
\usepackage{xcolor}
\usepackage{tikz-cd}
\usepackage{enumitem}
\setlist[enumerate,1]{wide, labelwidth=!, labelindent=0pt,
  label=(\arabic*), ref=\arabic*, font=\upshape,
  itemsep=\smallskipamount, topsep=\smallskipamount}
\newif\ifmarks \marksfalse
\definecolor{telcol}{RGB}{0,135,60}
\definecolor{trcol}{RGB}{225,110,0}
\ifmarks
\newcommand{\unv}[1]{{\color{red}#1}}

\newcommand{\nw}[1]{{\color{violet}#1}}
\else
\newcommand{\unv}[1]{#1}

\newcommand{\nw}[1]{#1}
\fi
\usepackage[colorlinks=true,linkcolor=blue,citecolor=blue,urlcolor=blue]{hyperref}

\newtheorem{theorem}{Theorem}[section]
\newtheorem{proposition}[theorem]{Proposition}
\newtheorem{lemma}[theorem]{Lemma}
\newtheorem{corollary}[theorem]{Corollary}

\newtheorem*{theorem*}{Theorem}
\newtheorem{claim}{Claim}
\newenvironment{claimproof}{\par\noindent\emph{Proof of the claim.}\ }{\hfill$\diamond$\par\smallskip}
\theoremstyle{definition}
\newtheorem{definition}[theorem]{Definition}
\newtheorem{example}[theorem]{Example}
\theoremstyle{remark}
\newtheorem{remark}[theorem]{Remark}

\newcommand{\T}{\mathcal{T}}
\newcommand{\Tc}{\mathcal{T}^{c}}
\newcommand{\G}{\mathcal{G}}
\newcommand{\C}{\mathcal{C}}
\newcommand{\Mod}{\operatorname{Mod}}
\newcommand{\modc}{\operatorname{mod}}
\newcommand{\fp}{\operatorname{fp}}
\newcommand{\Hom}{\operatorname{Hom}}
\newcommand{\End}{\operatorname{End}}
\newcommand{\Ext}{\operatorname{Ext}}
\newcommand{\Img}{\operatorname{Im}}
\newcommand{\Ker}{\operatorname{Ker}}
\newcommand{\Cone}{\operatorname{Cone}}
\newcommand{\ent}{\operatorname{ent}}
\newcommand{\rk}{\operatorname{rk}}
\newcommand{\per}{\operatorname{per}}
\newcommand{\im}{\operatorname{Im}}
\newcommand{\hocolim}{\operatorname{hocolim}}
\newcommand{\N}{\mathbb{N}}
\newcommand{\R}{\mathbb{R}}
\newcommand{\Z}{\mathbb{Z}}
\newcommand{\Q}{\mathbb{Q}}
\newcommand{\rhot}{\tilde{\rho}}
\newcommand{\Th}{\Theta}
\newcommand{\ph}{\varphi}

\theoremstyle{remark}
\newtheorem{notation}[theorem]{Notation}
\begin{document}

\title[Entropy of twisted flows]{Entropy of twisted flows and of morphisms in triangulated categories}

\author{Simion Breaz}
\address{Babe\c{s}-Bolyai University, Faculty of Mathematics and Computer Science,
	Str. Mihail Kog\u{a}lniceanu 1, 400084, Cluj-Napoca, Romania}
\email{simion.breaz@ubbcluj.ro}

\date{\today}



\begin{abstract}
Let $\T$ be a compactly generated triangulated category and $\rho$ a rank function on its compact objects. For a morphism
$f\colon A\to\Sigma^kA$ we introduce the entropy $e(f)$, which measures the linear growth of the ranks of the trajectories of $f$.
The entropy only depends on the telescope, and it is additive on triangles up to an error term given by the connecting morphisms.
The proofs rely on the theory of entropy for twisted flows $\Th M\to M$ in locally coherent Grothendieck categories. For $k=0$ the
entropy gives rank functions on the category of perfect complexes over $\Lambda[x]$, and for $k=1$ invariants of self-extensions.
\end{abstract}

\maketitle

\section{Introduction}\label{sec:intro}

\nw{Algebraic entropy measures the growth of the orbits of an endomorphism. It was introduced by Adler, Konheim and McAndrew
\cite{AKM} for endomorphisms of torsion abelian groups, next to topological entropy, and studied further by Weiss \cite{Weiss}.
For an endomorphism $\ph$ of a torsion abelian group $G$ it is the supremum, over finite subgroups $F$, of the limits
$\lim_n\frac1n\log\lvert F+\ph F+\dots+\ph^{n-1}F\rvert$. Dikranjan, Goldsmith, Salce and Zanardo \cite{DGSZ} developed a systematic theory,
including the Addition Theorem. Salce and Zanardo \cite{SZ} replaced the logarithm of the cardinality by other invariants of modules,
and this led to the entropy $\ent_L$ associated with a length function $L$ on $\Mod R$, in the sense of Northcott and Reufel \cite{NR} and
V\'amos \cite{Vamos}. An $R$-module $M$ with an endomorphism $\ph$ is the same as an $R[x]$-module, and $\ent_L(\ph)$ is the supremum, over
finitely generated submodules $N$, of $\lim_n\frac1nL(N+\ph N+\dots+\ph^{n-1}N)$. The Addition Theorem, proved in increasing generality
in \cite{SVV,SV}, says that $\ent_L$ is additive on short exact sequences of $R[x]$-modules, i.e.\ that it is a length function on $\Mod R[x]$.
Virili extended the theory to actions of amenable groups \cite{VirAmenable}. We refer to \cite{GBS,DG16} for surveys and a unifying
approach. In all these settings the entropy is attached to an endomorphism of an object, or to a group acting on it.}

\nw{In homological algebra many natural maps of an object to itself are not endomorphisms, but morphisms $f\colon A\to\Sigma^kA$ in a
derived, stable or homotopy category: Yoneda classes $f\in\Ext^k(A,A)$ such as self-extensions, and periodicity operators. Their
iterates $f^{(n)}=\Sigma^{(n-1)k}f\circ\dots\circ\Sigma^kf\circ f\colon A\to\Sigma^{kn}A$ land in different objects, so the shift has to be taken into
account. The basic example is the shift itself. The restricted Yoneda functor $H\colon\T\to\Mod\Tc$ sends $f$ to a morphism
$H(\Sigma^{-k}f)\colon S^kH(A)\to H(A)$, where $S(M)=M\circ\Sigma$, i.e.\ to a module homomorphism twisted by the autoequivalence $S^k$. The need to
keep track of the shift, rather than to ignore it, is also visible in Krause's theory of cohomological length functions
\cite{KrauseCLF}. These functions are additive along long exact sequences, but in general they are not invariant under $\Sigma$, and the
shift-invariant ones, namely the integral rank functions, are obtained by summing them over $\Sigma$-orbits (Subsection~\ref{subsec:integral}).
This suggests to develop algebraic entropy for \emph{twisted flows} $\ph\colon\Th M\to M$, where $\Th$ is an autoequivalence which preserves a
length function, and to transfer it to morphisms $f\colon A\to\Sigma^kA$.}

\nw{In this paper we attach to such a morphism, relative to a rank function on the compact objects, the \emph{entropy} $e(f)$, which
measures the linear growth of the iterates $f^{(n)}$. It is intrinsic to the triangulated category, since it is defined through ranks
of morphisms of $\T$. Besides the entropy, we identify a second invariant, the \emph{stable rank} $r(f)$, which measures how much of $A$
survives all the iterates. It is the rank of the telescope of $f$, and it is larger than the entropy: $e(f)\le r(f)$, and equality holds
only in the degenerate cases $r(f)=0$ and $e(f)=\infty$ (Corollary~\ref{cor:equality}).}

\nw{Rank functions in the sense of Chuang and Lazarev \cite{CL} assign to every morphism of the compact objects $\Tc$ a non-negative
number, additively on direct sums and with a rank-nullity formula on triangles. Examples are given by homological epimorphisms
to simple artinian rings, by the total dimension of (co)homology over a field, by Morava $K$-theory and by hom-functionals over
finite-dimensional algebras \cite{CL,CGMZ}. By a theorem of Conde, Gorsky, Marks and Zvonareva \cite{CGMZ}, rank functions on $\Tc$
are the same as shift-invariant additive functions on $\modc\Tc$. Their integral, non-shift-invariant counterparts are the cohomological length functions of Krause
\cite{KrauseCLF}, which are classified by endofinite objects (Subsection~\ref{subsec:integral}). A morphism $\alpha\colon C\to A$ with $C$ compact is a \emph{probe} of $A$, and
$\rho$ extends to probes and to arbitrary objects, $\bar\rho(A)=\sup_\alpha\rho(\alpha)$, in analogy with the extension of Sylvester rank functions to
all modules \cite{VirSylvester,LiBivariant}. For $f\colon A\to\Sigma^kA$ and a probe $\alpha$ we put
\[
r(f)=\sup_\alpha\lim_n\rho\bigl(f^{(n)}\alpha\bigr),\qquad e(f)=\sup_\alpha\lim_n\frac{\rho[\alpha,f]_n}{n},
\]
where $[\alpha,f]_n\colon\bigoplus_{i<n}\Sigma^{-ki}C\to A$ collects the first $n$ iterates of $f$ on $\alpha$. For $k=0$ and $\T=D(\Bbbk)$ with the total dimension of
cohomology, $r(f)$ is the number of non-zero eigenvalues of $H^*(f)$ when $H^*(A)$ is finite-dimensional, and $e(f)$ is the rank of
$H^*(A)$ over $\Bbbk[x]$, i.e.\ the algebraic entropy of $H^*(f)$ \cite{SZ,GBS}.}

\nw{The main results are the following. The entropy only depends on the telescope $A[f^{-1}]$ with the automorphism induced by
$f$, it is bounded by the stable rank, which is the rank of the telescope, and it vanishes when the telescope has finite rank
(Proposition~\ref{prop:telescopeB} and Theorem~\ref{thm:telescope}). It vanishes on compact objects, does not change under phantom
perturbations, is linear in $\rho$, and satisfies the logarithmic law $e(f^{(m)})=m\,e(f)$ (Section~\ref{sec:general}). On triangles it is
additive up to an error term: if $f$ is completed to a morphism of triangles $\mathbf f=(f',f,f'')$, then
\[
e(f)+2\,e_w(\mathbf f)=e(f')+e(f''),
\]
where $e_w(\mathbf f)$ is the entropy of the flow induced by $\mathbf f$ on the image of the connecting morphism $w$ (Theorem~\ref{thm:tri}). This holds for every invariant of flows which is
additive on short exact sequences, and for the length itself it is the rank-nullity formula $\bar\rho(A')-\bar\rho(A)+\bar\rho(A'')=2\bar\rho(w)$ for the rank
of arbitrary objects (Proposition~\ref{prop:barrho}), a real-valued analogue of the additivity of the index up to an error term of
Fedele, J{\o}rgensen and Shah \cite{FJS}. In degree $0$ the entropy produces new rank functions on $\per(\Lambda[x])$, the category of perfect complexes over $\Lambda[x]$, related to derived
localizations (Theorems~\ref{thm:ext} and~\ref{thm:derived}), and in degree $1$ it gives invariants of self-extensions in stable
module categories (Subsection~\ref{subsec:selfext}).}

\nw{More generally, all definitions and results hold for morphisms $f\colon A\to\Psi A$, where $\Psi$ is any triangulated autoequivalence of $\T$
with $\rho\circ\Psi=\rho$. Besides $\Psi=\Sigma^k$, examples are the derived Nakayama functor of a finite-dimensional algebra of finite global
dimension, which extends the Serre functor and the Auslander--Reiten translation of its bounded derived category to the whole
derived category, twists by ring automorphisms, and tensoring with a line bundle on a scheme (Example~\ref{ex:autoeq}). The
entropy and the stable rank of $f$ are instances of \emph{admissible invariants}: functions on flows which are additive on short exact
sequences. For each of them the value on $f$ is the sum of its values on the image of an incoming and on the coimage of an outgoing
morphism of a triangle, and it is additive on triangles up to an error term (Theorem~\ref{thm:tri}). The stable rank is the simplest
such invariant, namely the rank of the telescope, while the entropy measures its growth.}

\nw{The proofs rest on twisted flows, through the functor $H$. If $\G$ is a locally coherent Grothendieck category, $L$ a length function and
$\Th$ an exact autoequivalence with $L\circ\Th=L$, a $\Th$-flow is a morphism $\ph\colon\Th M\to M$. Flows are modules over skew polynomial
categories, and the localization $M[\ph^{-1}]$ is exact. The length $L$, the stable rank $\hat r_L(M,\ph)=L(M[\ph^{-1}])$ and the entropy $\ent_L$ are three
length functions on flows, and the triangle formulas above come from five-term exact sequences of flows
(Lemma~\ref{prop:fiveterm}). For $\hat r_L$ additivity follows from the exactness of localization, while for $\ent_L$ it is the
Addition Theorem (Theorem~\ref{thm:AT}), whose proof is direct and uses neither discreteness of $L$ nor
invertibility, localization or elements, unlike the proofs in \cite{DGSZ,SVV,SV,VirAmenable}. For $\Th=\mathrm{id}$ we recover the
algebraic entropy of Salce, V\'amos, Virili and Zanardo, and for restriction of scalars along an automorphism the entropy of
Virili for actions of $\Z$ \cite{VirAmenable}. The uniqueness of the entropy of flows is treated in the separate note
\cite{BreazUniqueness}.}

\nw{The categorical entropy of Dimitrov, Haiden, Katzarkov and Kontsevich \cite{DHKK} is of a different nature: it is attached to
an endofunctor and measures exponential growth, while ours is attached to a morphism and measures linear growth.}

\nw{The paper is organized as follows. Section~\ref{sec:length} treats length functions on locally coherent categories, and
Section~\ref{sec:flows} twisted flows, their entropy and the Addition Theorem, their localization and the five-term formula.
Section~\ref{sec:tri} recalls rank functions and defines the rank of arbitrary objects. In Section~\ref{sec:admissible} we fix a triangulated
autoequivalence $\Psi$, introduce admissible invariants of $\Psi$-morphisms, prove that they are additive on triangles up to an error
term, and treat their simplest instance, the stable rank. Section~\ref{sec:general} describes the entropy directly in the triangulated
category, through probes and trajectories, and proves its properties. Section~\ref{sec:examples} contains examples: rank functions
given by homological functors, endomorphisms, where the entropy and the stable rank are the rank and the dimension of a module over a
Laurent polynomial ring and the entropy gives rank functions on $\per(\Lambda[x])$, integral rank functions and their relation with
Krause's cohomological length functions, and self-extensions over self-injective algebras.}

\section{Length functions on locally coherent categories}\label{sec:length}
\nw{For abelian and Grothendieck categories we use the terminology, notation and definitions of Popescu's book \cite{Popescu}.}
Let $\G$ be a Grothendieck category. Recall the following notions.
\begin{enumerate}
\item An object $X$ is \emph{finitely generated} if, whenever $X=\bigcup_iX_i$ is a directed union of subobjects, $X=X_i$
for some $i$.
\item An object $X$ is \emph{finitely presented} if $\Hom_\G(X,-)$ commutes with directed colimits, i.e.\ the canonical map
$\varinjlim_i\Hom_\G(X,Y_i)\to\Hom_\G(X,\varinjlim_iY_i)$ is bijective for every directed system $(Y_i)$. We write $\fp(\G)$ for the
full subcategory of finitely presented objects.
\item $\G$ is \emph{locally finitely presented} if it has a generating set of finitely presented objects, and \emph{locally
coherent} if moreover $\fp(\G)$ is an abelian subcategory of $\G$, i.e.\ closed under kernels and cokernels.
\end{enumerate}

\textit{From now on $\G$ is a locally coherent Grothendieck category.}

%The main example is $\G=\Mod\C$, the category of additive
%functors $\C^{\mathrm{op}}\to\mathrm{Ab}$ on a small additive category $\C$ with weak kernels (modules over a ring with
%several objects); then $\fp(\G)=\modc\C$ consists of the cokernels of morphisms between representable functors.

We use the following standard facts:
\begin{enumerate}
\item[(G1)] every object is the directed union of its finitely generated subobjects ($\G$ is \emph{locally finitely
generated}),
\item[(G2)] an object is finitely generated if and only if it is a quotient of a finitely presented one,
\item[(G3)] a finitely generated subobject of a finitely presented object is finitely presented,
\item[(G4)] $\fp(\G)$ is closed under kernels, cokernels and extensions in $\G$,
\item[(G5)] directed unions commute with finite intersections and sums of subobjects.
\end{enumerate}

It is well known that if $\pi\colon M\to M''$ is a morphism in a Grothendieck category and $N_0\le M$ is finitely
generated, then $\pi(N_0)$ is finitely generated. Using (G1), we have a kind of converse of this statement, which
allows us to lift finitely generated subobjects.

\begin{lemma}\label{lem:lift-fg}
Let $\pi\colon M\to M''$ be an epimorphism in $\G$ and $N''\le M''$ finitely generated. Then there is a finitely
generated $N_0\le M$ with $\pi(N_0)=N''$. Moreover $N_0$ can be chosen to contain any given finitely generated
$N_1\le\pi^{-1}(N'')$.
\end{lemma}

\begin{proof}
Let $P=\pi^{-1}(N'')$. Since $\pi$ is an epimorphism, $\pi(P)=N''$. As $\G$ is locally finitely generated, $P$ is the
directed union of its finitely generated subobjects $P_i$, and we may restrict to those containing $N_1$. Taking
images commutes with sums of subobjects (the image of a sum is the image of the corresponding morphism from the
coproduct), so $N''=\pi(P)=\bigcup_i\pi(P_i)$, a directed union of subobjects of $N''$. Since $N''$ is finitely
generated, $N''=\pi(P_i)$ for some $i$, and $N_0=P_i$ works.
\end{proof}

The following notion was introduced in \cite{NR} and \cite{Vamos}.

\begin{definition}\label{def:length}
A \emph{length function} on $\G$ is a function $L$ from objects of $\G$ to $[0,\infty]$, invariant under
isomorphism, such that
\begin{enumerate}
\item $L(M)=L(M')+L(M'')$ for every short exact sequence $0\to M'\to M\to M''\to0$,
\item $L(M)=\sup\{L(N)\mid N\le M\text{ finitely generated}\}$.
\end{enumerate}
\end{definition}

This is also \cite[Definition 2.4]{VirAmenable}, where length functions are studied in arbitrary Grothendieck
categories. There upper continuity is defined through directed unions, which is equivalent to (2) when the category is
locally finitely generated \cite[Proposition 2.5]{VirAmenable}. %From this definition it follows that a length function
%$L$ is monotone under subobjects and quotients, subadditive on sums of subobjects, and satisfies
%$L(\bigcup_iM_i)=\sup_iL(M_i)$ for directed unions (see \cite[Lemma 2.3]{VirAmenable}).

\begin{definition}\label{def:locfinite}
\nw{Let $L$ be a length function on $\G$. An object $M$ of $\G$ is \emph{locally $L$-finite} if $L(N)<\infty$ for every finitely generated
subobject $N\le M$.}
\end{definition}

\nw{Objects of finite length are locally $L$-finite, but a locally $L$-finite object may have $L(M)=\infty$, for instance an infinite
direct sum of copies of an object $N$ with $0<L(N)<\infty$. Locally $L$-finite objects are closed under subobjects, quotients,
directed unions and direct sums, since a finitely generated subobject of a directed union or of a direct sum lies in one of its
terms or in a finite subsum. If $L$ is finite on $\fp(\G)$, every finitely generated object, being a quotient of a finitely
presented one, has finite length, so every object of $\G$ is locally $L$-finite. In general we need the notion because the invariants
of flows are computed from finitely generated subobjects of finite length.}

\begin{definition}\label{def:ext}
Let $\lambda\colon\fp(\G)\to\R_{\ge0}$ be additive on short exact sequences in $\fp(\G)$. An \emph{extension} of $\lambda$ to
$\G$ is a length function $L'$ on $\G$ with $L'|_{\fp(\G)}=\lambda$.

The \emph{canonical extension} of $\lambda$ is the function $L$ on all objects of $\G$, with values in $[0,\infty]$,
defined by the following conditions:
\begin{enumerate}
\item for $M$ finitely generated, $L(M)=\inf\{\lambda(F)\mid F\in\fp(\G),\ F\twoheadrightarrow M\}$,
\item for arbitrary $M$, $L(M)=\sup\{L(N)\mid N\le M\text{ finitely generated}\}$.
\end{enumerate}
\end{definition}

By Theorem~\ref{thm:A} below, $L$ is a length function extending $\lambda$, and it is the only one. For integer-valued
additive functions this construction is due to Crawley-Boevey \cite[Lemma 3]{CB94}, who works in locally finitely presented
Grothendieck categories. For real-valued additive functions on finitely presented modules over a ring it is considered by
Virili \cite{VirSylvester}. See also \cite{CB}.

\begin{lemma}\label{lem:pres}
Let $F$ be finitely presented and let $K\le F$ be the union of a directed family $(K_j)_{j\in J}$ of
finitely generated subobjects, indexed by a directed poset with $K_j\le K_{j'}$ for $j\le j'$. Then
\[
L(F/K)=\inf_{j\in J}\lambda(F/K_j).
\]
\end{lemma}

\begin{proof}
Put $Q_j=F/K_j$. Each $Q_j$ is finitely presented, being the quotient of a finitely presented object by
a finitely generated subobject. For $j\le j'$ there is an epimorphism $Q_j\twoheadrightarrow Q_{j'}$, and
$F/K=\varinjlim_jQ_j$, because directed colimits are exact and $K=\varinjlim_jK_j$.

For all $j$ we have canonical epimorphisms $Q_j\twoheadrightarrow F/K$. It follows from the definition of $L$ that $L(F/K)\le\inf_j\lambda(Q_j)$. Conversely, let
$G\twoheadrightarrow F/K$ be an epimorphism with $G$ finitely presented. As $\Hom(G,-)$ commutes with directed colimits, this map
factors through some $Q_j$. Let $I\le Q_j$ be the image of the induced morphism $G\to Q_j$. Then $I+K/K_j=Q_j$, so
$Q_j/I$ is a finitely generated object which is the directed union of the images of the objects $K_{j'}/K_j$, $j'\ge j$.
Since $Q_j/I$ is finitely generated, there exists $j'\ge j$ such that $I+K_{j'}/K_j=Q_j$. Therefore the composite
$G\to Q_j\twoheadrightarrow Q_{j'}$ is an epimorphism. Its kernel is finitely presented, since $\fp(\G)$ is abelian,
so additivity of $\lambda$ gives $\lambda(Q_{j'})\le\lambda(G)$. To complete the proof, it is enough to take the infimum
over $G$.
\end{proof}

The existence part of the following theorem is known in two special cases. For additive functions with values in
$\mathbb N$ it is proved by Crawley-Boevey \cite[Lemmas 3 and 4]{CB94}, even for locally finitely presented Grothendieck
categories: the canonical extension is additive on all short exact sequences, and it commutes with directed unions by
construction. For real-valued additive functions on finitely presented modules over a ring it is the Main Theorem of
\cite{VirSylvester}. Crawley-Boevey's argument uses that the infimum in Definition~\ref{def:ext}(1) is attained, which
holds for integer values but fails in general for real values. Crawley-Boevey also notes that coherence allows a simpler
argument, see \cite{CB92}. Our proof is of this kind: it uses coherence through Lemma~\ref{lem:pres}, which computes $L$
as the limit of a non-increasing net and so replaces attained minima by limits, and the proof of Claim~\ref{cl:A4} follows the proof of
\cite[Proposition 2.7]{VirAmenable}. The uniqueness statement, and hence the bijection below, is not formulated in
\cite{CB94} or \cite{VirSylvester}.

\begin{theorem}\label{thm:A}
The canonical extension $L$ of $\lambda$ (Definition~\ref{def:ext}) is a length function on $\G$ with
$L|_{\fp(\G)}=\lambda$, and it is the unique extension of $\lambda$.

Equivalently, restriction to $\fp(\G)$ is a
bijection between length functions on $\G$ that are finite on $\fp(\G)$ and additive functions
$\fp(\G)\to\R_{\ge0}$.
\end{theorem}

\begin{proof}
We prove that $L$ is a length function extending $\lambda$ through four claims, and then its uniqueness.
\setcounter{claim}{0}
\begin{claim}\label{cl:A1}
On finitely generated objects $L$ is non-increasing under quotients and under finitely generated subobjects. In particular, the
two definitions of $L$ agree on finitely generated objects, and $L$ is monotone under arbitrary subobjects.
\end{claim}
\begin{claimproof}
Let $M$ be finitely generated. If
$M\twoheadrightarrow M''$ is an epimorphism, every epimorphism $F\twoheadrightarrow M$ can be extended to an epimorphism onto $M''$. It follows that 
$L(M'')\le L(M)$. 

If $M'\le M$ is a finitely generated subobject and $\pi\colon G\twoheadrightarrow M$  is an epimorphism with
$G$ finitely presented, there exists by Lemma~\ref{lem:lift-fg} a finitely generated $P'\le\pi^{-1}(M')$ with $\pi(P')=M'$. Then
$P'$ is finitely presented and $L(M')\le\lambda(P')\le\lambda(G)$, so $L(M')\le L(M)$. Hence the
two definitions of $L$ agree on finitely generated objects, property (2) holds by definition, and
$L$ is monotone under arbitrary subobjects.
\end{claimproof}

In the following claims $0\to M'\to M\to M''\to0$ is a short exact sequence in $\G$.

\begin{claim}\label{cl:A2}
If $M'$ and $M$ are finitely generated, then $L(M)=L(M')+L(M'')$.
\end{claim}
\begin{claimproof}
Write $M=F/K$ with $F$
finitely presented, $\pi\colon F\to M$, and let $(K_j)$ be the family of all finitely generated
subobjects of $K$. Let $P=\pi^{-1}(M')$ and choose by Lemma~\ref{lem:lift-fg} a finitely generated $P_0\le P$ with
$\pi(P_0)=M'$, so that $P=P_0+K$. Put $P_j=P_0+K_j$. By (G3) and (G4), $P_j$ and
$P_0\cap K_j=\Ker(P_0\oplus K_j\to P_j)$ are finitely presented, and the sequence
\[
0\to P_0/(P_0\cap K_j)\to F/K_j\to F/P_j\to0
\]
is exact in $\fp(\G)$ (the first map is induced by $P_0/(P_0\cap K_j)\cong P_j/K_j\le F/K_j$), whence
\[
\lambda(F/K_j)=\lambda\bigl(P_0/(P_0\cap K_j)\bigr)+\lambda(F/P_j)\qquad(j\in J).
\]
Now $M=F/K$, $M'=\pi(P_0)\cong P_0/(P_0\cap K)$ and $M''=M/M'\cong F/P$. We apply Lemma~\ref{lem:pres} three times, each
time to a directed family indexed by the same directed set $J$ (directed by inclusion of the $K_j$):
\begin{enumerate}
\item[(a)] to $F$ and $K=\bigcup_jK_j$, which gives $L(M)=\inf_j\lambda(F/K_j)$,
\item[(b)] to the finitely presented object $P_0$ and $P_0\cap K=\bigcup_j(P_0\cap K_j)$ (by (G5)), a directed union of finitely
generated subobjects, which gives $L(M')=\inf_j\lambda(P_0/(P_0\cap K_j))$,
\item[(c)] to $F$ and $P=P_0+K=\bigcup_jP_j$ (again by (G5)), which gives $L(M'')=\inf_j\lambda(F/P_j)$.
\end{enumerate}
Each of these infima is the limit of the corresponding non-increasing net indexed by $J$ (if $j\le j'$, then each
object with index $j'$ is a quotient of the one with index $j$). Since
the limit of a sum of convergent nets on the same directed set is the sum of the limits, passing to the limit over $j$
in the equality for $\lambda(F/K_j)$ displayed above gives $L(M)=L(M')+L(M'')$.
\end{claimproof}

\begin{claim}\label{cl:A3}
If $M$ is finitely generated, then $L(M)=L(M')+L(M'')$.
\end{claim}
\begin{claimproof}
For finitely generated $N\le M'$, Claim~\ref{cl:A2} gives $L(M)=L(N)+L(M/N)$, where $L(N)$ increases to $L(M')$.
It remains to see that $\inf_NL(M/N)=L(M'')$. The inequality $\ge$ follows from Claim~\ref{cl:A1}. With the
notation of the proof of Claim~\ref{cl:A2}, Lemma~\ref{lem:pres} gives $L(M'')=\inf_Q\lambda(F/Q)$ over the finitely
generated $Q\le P$. If $Q\le P$ is finitely generated, then $N=(Q+K)/K$ is a finitely generated subobject of $M'$ and
$M/N=F/(Q+K)$ is a quotient of $F/Q$, so $L(M/N)\le\lambda(F/Q)$. Finally, since $L(M)<\infty$ (it is at most
$\lambda(F)$), we get \[\textstyle L(M'')=\inf_NL(M/N)=L(M)-\sup_NL(N)=L(M)-L(M'),\] the last equality by property (2).
\end{claimproof}

\begin{claim}\label{cl:A4}
$L(M)=L(M')+L(M'')$ for every short exact sequence.
\end{claim}
\begin{claimproof}
If $N\le M$ is finitely generated, we use Claim~\ref{cl:A3} to observe that
$$L(N)=L(N\cap M')+L(N/(N\cap M'))\le L(M')+L(M''),$$ since $N/(N\cap M')$ embeds in $M''$. It follows that
$L(M)\le L(M')+L(M'')$. 

Conversely, let $N'\le M'$ and $N''\le M''$ be finitely generated.
By Lemma~\ref{lem:lift-fg}, choose a finitely generated $N_0\le M$ with image $(N_0+M')/M'=N''$ and put $N=N_0+N'$. Then
$N'\le N\cap M'$ and $N/(N\cap M')\cong N''$, so
$L(M)\ge L(N)=L(N\cap M')+L(N'')\ge L(N')+L(N'')$. Taking suprema gives
$L(M)\ge L(M')+L(M'')$.
\end{claimproof}

Claims~\ref{cl:A1} and~\ref{cl:A4}, together with property (2), show that $L$ is a length function extending $\lambda$.

\emph{Uniqueness.} Let $L'$ be a length function with finite values on $\fp(\G)$ and $\lambda=L'|_{\fp(\G)}$.
For $M=F/K$ finitely generated, additivity and continuity on directed unions give
$L'(M)=\lambda(F)-\sup_jL'(K_j)=\inf_j\lambda(F/K_j)$, which is $L(M)$ by Lemma~\ref{lem:pres}. Then
$L'=L$ by property (2).
\end{proof}

We also mention for further use the next lemma. Its proof is based on straightforward computations and it is left to the reader. 

\begin{lemma}\label{lem:sums}
Let $(L_j)_{j\in J}$ be length functions on $\G$. Then $L=\sum_jL_j$, with values in $[0,\infty]$, is a length function.
If moreover each $L_j$ is finite on $\fp(\G)$ and the family is \emph{locally finite on $\fp(\G)$}, i.e.\ for every $F\in\fp(\G)$
only finitely many $L_j(F)$ are non-zero, then $L$ is finite on $\fp(\G)$, and it is the extension of
$\sum_jL_j|_{\fp(\G)}$.
\end{lemma}

\section{Twisted flows and their entropy}\label{sec:flows}

\nw{In this section $\G$ is a locally coherent Grothendieck category, $L$ a length function on $\G$ and $\Th$ an exact autoequivalence of $\G$
with $L\circ\Th=L$. For $\Th=\mathrm{id}$ and $\G=\Mod R$ the theory of entropy is presented in \cite{SVV,SV,SZ}. If $\Th=F_\sigma$ is the restriction of
scalars along a ring automorphism, invertible $\Th$-flows are modules over a skew Laurent polynomial ring, and our entropy is the
entropy of Virili \cite[Definition 4.3]{VirAmenable} (Example~\ref{ex:skew}). In general the flows used here need not be invertible.}

\subsection{Flows and trajectories}
From now on in this section, $L$ is a length function on $\G$ and $\Th\colon\G\to\G$ is an exact autoequivalence with
$L\circ\Th=L$ (in the terminology of \cite[Definition 2.17]{VirAmenable}, $L$ is \emph{compatible} with $\Th$). Then $\Th$
preserves finitely generated objects, sums, intersections and images of subobjects.

\begin{definition}\label{def:flow}
A \emph{$\Th$-flow} is a pair $(M,\ph)$ with $M\in\G$ and a morphism $\ph\colon\Th M\to M$. A \emph{morphism of flows}
$u\colon(M,\ph)\to(M_1,\ph_1)$ is a morphism $u\colon M\to M_1$ with $u\ph=\ph_1\Th(u)$. A subobject $M'\le M$ is
\emph{invariant} if $\ph(\Th M')\le M'$, where $\Th M'$ is regarded as a subobject of $\Th M$.
\end{definition}

The category of $\Th$-flows is abelian. Kernels and cokernels are computed in $\G$, using the exactness of $\Th$. We
illustrate this for invariant subobjects.

\begin{lemma}\label{lem:subflow}
Let $(M,\ph)$ be a $\Th$-flow, $M'\le M$ an invariant subobject, $\iota\colon M'\to M$ the inclusion and
$\pi\colon M\to M''=M/M'$ the projection.
\begin{enumerate}
\item There is a unique $\ph'\colon\Th M'\to M'$ with $\iota\ph'=\ph\,\Th(\iota)$. Thus $\iota$ is a monomorphism of
flows $(M',\ph')\to(M,\ph)$.
\item There is a unique $\bar\ph\colon\Th M''\to M''$ with $\pi\ph=\bar\ph\,\Th(\pi)$. Thus $\pi$ is an epimorphism
of flows $(M,\ph)\to(M'',\bar\ph)$.
\end{enumerate}
\end{lemma}

\begin{proof}
\nw{This is a straightforward verification, using the exactness of $\Th$.}
\end{proof}

In the notation of Lemma~\ref{lem:subflow}, we call $(M',\ph')$ a \emph{subflow} and $(M'',\bar\ph)$ a \emph{quotient flow} of $(M,\ph)$.

\nw{Let $u\colon(M,\ph)\to(N,\psi)$ be a morphism of flows. Then $\Ker u$ is invariant in $M$, since $u\ph=\psi\Th(u)$ vanishes on $\Th\Ker u$, and $\Img u$
is invariant in $N$, since $\psi(\Th\Img u)=\psi\Th(u)(\Th M)=u\ph(\Th M)\le\Img u$. We always regard $\Ker u$ and $\Img u$ as subflows, with the
restrictions $\ph|$ and $\psi|$, and $M/\Ker u$ as a quotient flow, with the induced flow $\bar\ph$. The canonical isomorphism $\bar u\colon M/\Ker u\to\Img u$
is an isomorphism of flows, i.e.\ $\bar u\,\bar\ph=\psi|\,\Th(\bar u)$, since this holds after composing with the epimorphism $\Th M\to\Th(M/\Ker u)$.
Thus every morphism of flows factors as an epimorphism of flows followed by a monomorphism of flows,
\[
(M,\ph)\longrightarrow(M/\Ker u,\bar\ph)\cong(\Img u,\psi|)\longrightarrow(N,\psi),
\]
and a sequence of flows is exact if and only if the underlying sequence in $\G$ is exact.}

\nw{We shall consider functions on flows which are additive on short exact sequences. Three of them appear below: the
length $L(M)$ of the underlying object, the entropy $\ent_L$ (Theorem~\ref{thm:AT}) and the stable rank $\hat r_L$ (Remark~\ref{def:stablerank}). For
all such functions, long exact sequences give the following formula.}

\begin{lemma}\label{prop:fiveterm}
\nw{Let $\lambda$ be a function on $\Th$-flows with values in $[0,\infty]$, invariant under isomorphism and additive on short exact sequences of
flows, and let
\[
(X_1,\ph_1)\xrightarrow{\ \alpha_1\ }(X_2,\ph_2)\xrightarrow{\ \alpha_2\ }(X_3,\ph_3)\xrightarrow{\ \alpha_3\ }(X_4,\ph_4)\xrightarrow{\ \alpha_4\ }(X_5,\ph_5)
\]
be an exact sequence of flows. Let $\lambda(\Img\alpha_j)$ denote the value of $\lambda$ on the subflow $(\Img\alpha_j,\ph_{j+1}|)$ of $(X_{j+1},\ph_{j+1})$. Then
\[
\lambda(X_i,\ph_i)=\lambda(\Img\alpha_{i-1})+\lambda(\Img\alpha_i)\qquad(i=2,3,4),
\]
so that $\lambda(X_2,\ph_2)+\lambda(X_4,\ph_4)=\lambda(X_3,\ph_3)+\lambda(\Img\alpha_1)+\lambda(\Img\alpha_4)$, and, if the values are finite,
\[
\lambda(X_2,\ph_2)-\lambda(X_3,\ph_3)+\lambda(X_4,\ph_4)=\lambda(\Img\alpha_1)+\lambda(\Img\alpha_4).
\]}
\end{lemma}

\begin{proof}
\nw{Let $i\in\{2,3,4\}$. By exactness, $\Img\alpha_{i-1}=\Ker\alpha_i$, a subflow of $(X_i,\ph_i)$. The quotient flow $X_i/\Ker\alpha_i$ is isomorphic to the subflow
$(\Img\alpha_i,\ph_{i+1}|)$ of $X_{i+1}$, by the factorization above. Hence
\[
0\to(\Img\alpha_{i-1},\ph_i|)\to(X_i,\ph_i)\to(\Img\alpha_i,\ph_{i+1}|)\to0
\]
is a short exact sequence of flows, and the formula follows from the additivity of $\lambda$. The other two formulas follow by
adding the cases $i=2$ and $i=4$ and subtracting the case $i=3$.}
\end{proof}

\begin{definition}\label{def:traj}
	Let $(M,\ph)$ be a $\Th$-flow. For $i\ge1$ let $\ph^{(i)}\colon\Th^iM\to M$ be the composite
	\[
	\ph^{(i)}=\ph\circ\Th(\ph)\circ\Th^2(\ph)\circ\dots\circ\Th^{i-1}(\ph),
	\]
	and put $\ph^{(0)}=\mathrm{id}_M$. For $N\le M$ and $i\ge0$ put
	\[
	\ph_\Th^iN=\ph^{(i)}(\Th^iN)\le M,
	\]
	the image of the restriction of $\ph^{(i)}$ to $\Th^iN$, and write $\ph_\Th N=\ph^1_\Th N=\ph(\Th N)$. The $n$-th
	\emph{trajectory} of $N$ is
	\[
	T_n(\ph,N)=\sum_{i<n}\ph_\Th^iN\qquad(n\ge1),\qquad T_0(\ph,N)=0 .
	\]
\end{definition}

\begin{remark}
Since $\Th$ is a functor, for all $k,\ell\ge0$ we have
\[
\ph^{(k+\ell)}=\ph^{(k)}\circ\Th^k\bigl(\ph^{(\ell)}\bigr)=\ph^{(\ell)}\circ\Th^\ell\bigl(\ph^{(k)}\bigr).
\]
In particula,r $\ph^{(i+1)}=\ph\circ\Th(\ph^{(i)})$. As $\Th$ is exact, it preserves images, so
$\Th(\ph^{(i)})(\Th^{i+1}N)=\Th\bigl(\ph^{(i)}(\Th^iN)\bigr)$, and therefore
\[
\ph_\Th^{i+1}N=\ph_\Th\bigl(\ph_\Th^iN\bigr)\qquad(i\ge0).
\]
More generally $\ph_\Th^{k+\ell}N=\ph_\Th^k(\ph_\Th^\ell N)$. For $\Th=\mathrm{id}$ we have $\ph^{(i)}=\ph^i$ and $\ph^i_\Th N=\ph^i(N)$.
\end{remark}

Here $\ph(P)$ always denotes the image of a subobject $P\le\Th M$ under $\ph$, while $\ph_\Th N$ is defined for
subobjects $N\le M$. For $\Th=\mathrm{id}$ the two agree. The subscript records the autoequivalence: for a
$\Th^m$-flow $\psi$ we write $\psi_{\Th^m}N=\psi(\Th^mN)$. A subobject $M'$ is invariant if and only if
$\ph_\Th M'\le M'$.

\nw{The basic example of a non-trivial twist is the restriction of scalars along a ring automorphism.}

\begin{example}\label{ex:skew}
	{Let $R$ be a ring, $\sigma$ an automorphism of $R$, and $\Th=F_\sigma\colon\Mod R\to\Mod R$ the restriction of scalars along $\sigma$:
	$F_\sigma M$ is the abelian group $M$ with the multiplication $r*m=\sigma(r)m$, and $F_\sigma$ does not change morphisms. It is an
	exact autoequivalence, with inverse $F_{\sigma^{-1}}$, and it does not change the lattice of submodules. Let $L$ be a length
	function with $L\circ F_\sigma=L$, for instance composition length.
	
	A $\Th$-flow $\ph\colon F_\sigma M\to M$ is an additive map $\ph\colon M\to M$ with
	\[
	\ph(r*m)=\ph(\sigma(r)m)=r\,\ph(m)\qquad(r\in R,\ m\in M).
	\]
Equivalently, $M$ is a module over the skew polynomial ring
	$R[t;\sigma^{-1}]$, with $t$ acting as $\ph$ and $tr=\sigma^{-1}(r)t$. The flow is invertible exactly when $\ph$ is bijective, and then
	$M$ is a module over the skew Laurent polynomial ring $R[t,t^{-1};\sigma^{-1}]$, i.e.\ over the crossed product $R*\Z$ of $R$ with
	the group $\Z$ acting through $\sigma^{-1}$.
	
%	For $i\ge0$, $\Th^iN$ has the same underlying set as $N\le M$, and $\ph^{(i)}$ is, as a map of sets, the $i$-th power of $\ph$. Hence
%	$\ph^i_\Th N=\ph^i(N)$, which is an $R$-submodule of $M$ since $\ph^i$ is $\sigma^{-i}$-semilinear and $\sigma$ is bijective, and
%	\[
%	T_n(\ph,N)=\sum_{i<n}\ph^i(N).
%	\]
	The trajectory $T_n(\ph,N)=\sum_{i<n}\ph^i(N)$ is that used by Virili for actions of amenable groups \cite[Definition 4.3]{VirAmenable}. %: for $G=\Z$, acting
%	on $M$ through $t=\ph$, and the F{\o}lner sequence $F_n=\{0,1,\dots,n-1\}$, one has $\sum_{g\in F_n}gN=T_n(\ph,N)$ and
%	$|F_n|=n$. The condition $L\circ F_\sigma=L$ is Virili's compatibility of $L$ with the crossed product
%	\cite[Definition 3.6]{VirAmenable}. Therefore, 
For invertible flows, the entropy of Definition~\ref{def:entropy} below is
	Virili's entropy of the $R*\Z$-module $M$, but our flows need not be invertible.
	%: they correspond to modules over $R[t;\sigma^{-1}]$,
	%i.e.\ to actions of the monoid $\N$. For $\sigma=\mathrm{id}$ these are the $R[X]$-modules of \cite{SVV}, and we recover the
	%classical case. 
	The several-object analogue of $F_\sigma$, for an automorphism of a small additive category, is treated in Subsection~\ref{subsec:mitchell}.}
\end{example}

\begin{remark}
We shall often use the following construction. If $N,N'\le M$ satisfy $\ph_\Th N\le N'$, then the composite
$\Th N\hookrightarrow\Th M\xrightarrow{\ph}M$ has image $\ph_\Th N\le N'$, so it factors uniquely through the inclusion
$N'\hookrightarrow M$. The resulting morphism $\Th N\to N'$ is called the morphism \emph{induced} by $\ph$. It is obtained by
restricting the domain of $\ph$ to $\Th N$ and enlarging the codomain from $\ph_\Th N$ to $N'$, and we still denote it
by $\ph$. For instance, $\ph'$ in Lemma~\ref{lem:subflow} is the morphism $\Th M'\to M'$ induced by $\ph$.
\end{remark}

The following rules are immediate from exactness of $\Th$ and the equality $L\circ\Th=L$.

\begin{enumerate}
\item[(F1)] $\ph_\Th(N+N')=\ph_\Th N+\ph_\Th N'$, and $N'\le N$ implies $\ph_\Th N'\le\ph_\Th N$.
\item[(F2)] If $N'\le N$ and $P\le M$, then $(\ph_\Th^iN+P)/(\ph_\Th^iN'+P)$ is a quotient of $\Th^i(N/N')$. In
particular, its length is at most $L(N/N')$, and $L(\ph_\Th^iN)\le L(N)$.
\item[(F3)] We have the equalities \[T_{n+1}(\ph,N)=N+\ph_\Th T_n(\ph,N)=T_n(\ph,N)+\ph_\Th^nN,\] and
\[T_n(\ph,T_m(\ph,N))=T_{n+m-1}(\ph,N).\]
\item[(F4)] $T_n(\ph,N)$ is the image of the morphism $\bigoplus_{i<n}\Th^iN\to M$ with components the restrictions of the
$\ph^{(i)}$, and $\ph_\Th^nN$ is the image of the restriction of $\ph^{(n)}$ to $\Th^nN$. In particular $T_n(\ph,N)$ is a
quotient of $\bigoplus_{i<n}\Th^iN$ and $\ph_\Th^nN$ is a quotient of $\Th^nN$. It follows that if $L'$ is a length function with
$L'\circ\Th=L'$ and $L'(N)=0$, then $L'(T_n(\ph,N))=0=L'(\ph_\Th^nN)$.
\end{enumerate}

\nw{Morphisms of flows map trajectories to trajectories.}

\begin{lemma}\label{lem:image-traj}
Let $u\colon(M,\ph)\to(M_1,\ph_1)$ be a morphism of $\Th$-flows, i.e.\ $u\ph=\ph_1\Th(u)$, and let $N\le M$. Then
\[
u(\ph_\Th N)=(\ph_1)_\Th(uN),
\]
and consequently $u(\ph_\Th^iN)=(\ph_1)_\Th^i(uN)$ for all $i\ge0$ and $u(T_n(\ph,N))=T_n(\ph_1,uN)$ for all $n\ge1$.
\end{lemma}

\begin{proof}
Since $\Th$ is exact, it preserves images. This means that we have the equality $\Th(u)(\Th N)=\Th(uN)$ as subobjects of $\Th M_1$. Hence
\[
u(\ph_\Th N)=u\ph(\Th N)=\ph_1\Th(u)(\Th N)=\ph_1\bigl(\Th(uN)\bigr)=(\ph_1)_\Th(uN).
\]
Applying this to $\ph_\Th^{i}N$ in place of $N$ gives the second statement by induction on $i$, and the third follows
because taking images commutes with sums of subobjects.
\end{proof}

\nw{Trajectories behave well with respect to subflows and quotient flows.}

\begin{lemma}\label{lem:traj-sub}
Let $(M,\ph)$ be a $\Th$-flow, $M'\le M$ an invariant subobject, $\iota\colon M'\to M$ the inclusion and
$\pi\colon M\to M''=M/M'$ the projection (i.e., we are in the same hypothesis as in  Lemma~\ref{lem:subflow}). Then:
\begin{enumerate}
\item for $N\le M'$ and $n\ge1$, we have $\ph'_\Th N=\ph_\Th N$ and $T_n(\ph',N)=T_n(\ph,N)$ as subobjects of $M$, and, in
particular, $T_n(\ph,N)\le M'$,
\item for $N\le M$ and $n\ge1$, the equality $\pi(T_n(\ph,N))=T_n(\bar\ph,\pi N)$ is true.
\end{enumerate}
\end{lemma}

\begin{proof}
(1) By Lemma~\ref{lem:subflow}(1) and Lemma~\ref{lem:image-traj} applied to $\iota$, $\iota(\ph'_\Th N)=\ph_\Th(\iota N)$,
that is, $\ph'_\Th N=\ph_\Th N$ once subobjects of $M'$ are regarded as subobjects of $M$ via $\iota$. By induction
$\ph'^{\,i}_\Th N=\ph^i_\Th N$, and summing gives $T_n(\ph',N)=T_n(\ph,N)$, which lies in $M'$.

(2) is Lemma~\ref{lem:image-traj} applied to $\pi$, using Lemma~\ref{lem:subflow}(2).
\end{proof}

\nw{An invariant subobject splits every trajectory into a part in the subflow and a part in the quotient flow.}

\begin{lemma}\label{lem:split}
Let $(M,\ph)$ be a $\Th$-flow, $M'\le M$ invariant, $\pi\colon M\to M''=M/M'$ the projection, and $N\le M$. Put
$T_n=T_n(\ph,N)$, $B_n=T_n\cap M'$ and $T''_n=\pi(T_n)$.
\begin{enumerate}
\item $T''_n=T_n(\bar\ph,\pi N)$, and there is a commutative diagram with exact rows, whose vertical maps are inclusions:
\[
\begin{tikzcd}
0\arrow[r] & B_n\arrow[r]\arrow[d,hook] & T_n\arrow[r,"\pi|_{T_n}"]\arrow[d,hook] & T''_n\arrow[r]\arrow[d,hook] & 0\\
0\arrow[r] & M'\arrow[r,"\iota"] & M\arrow[r,"\pi"] & M''\arrow[r] & 0
\end{tikzcd}.
\]
\item If $N_1\le N\cap M'$, then $T_n(\ph',N_1)\le B_n$.
\item If $L(N)<\infty$, then
\[
L(T_n)=L(B_n)+L(T''_n)<\infty .
\]
\end{enumerate}
\end{lemma}

\begin{proof}
(1) The restriction $\pi|_{T_n}$ is an epimorphism onto $\pi(T_n)$, which is $T_n(\bar\ph,\pi N)$ by
Lemma~\ref{lem:traj-sub}(2). Its kernel is $T_n\cap\Ker\pi=T_n\cap M'=B_n$.

(2) $T_n(\ph',N_1)=T_n(\ph,N_1)$ by Lemma~\ref{lem:traj-sub}(1). Moreover, it lies in $M'$, and in $T_n$ because $N_1\le N$.

(3) $L(T_n)\le\sum_{i<n}L(\ph_\Th^iN)\le nL(N)<\infty$ by (F2), and the equality follows from additivity of $L$ on the
top row of the diagram.
\end{proof}

\subsection{Definition of the entropy}\label{subsec:defent}
As in \cite{SVV} and \cite{SZ}, the entropy of a flow is the growth rate of the lengths of the trajectories of subobjects of
finite length. The basic observation is that the increments of these lengths are non-increasing, so that the growth
rate is a limit.

\begin{lemma}\label{lem:mono}
Let $(M,\ph)$ be a $\Th$-flow and $N\le M$ with $L(N)<\infty$. Put $T_n=T_n(\ph,N)$ and
$d_n=L(T_{n+1}/T_n)$ for $n\ge0$. Then $d_{n+1}\le d_n\le L(\ph_\Th^nN)$, and
\[
\lim_{n}\frac{L(T_n)}{n}=\lim_nd_n=\inf_nd_n .
\]
\end{lemma}

\begin{proof}
By (F3), $T_{n+1}/T_n$ is a quotient of $\ph_\Th^nN$.

Let $n\ge1$. By (F3), $\ph_\Th T_{n-1}\le T_n$ and $\ph_\Th T_n\le T_{n+1}$, so $\ph$ induces morphisms
$\Th T_{n-1}\to T_n$ and $\Th T_n\to T_{n+1}$. Since $\Th$ is exact, we obtain a commutative diagram with exact rows
\[
\begin{tikzcd}
0\arrow[r] & \Th T_{n-1}\arrow[r,hook]\arrow[d,"\ph"] & \Th T_n\arrow[r,two heads]\arrow[d,"\ph"]
 & \Th(T_n/T_{n-1})\arrow[r]\arrow[d,dashed,"\bar\ph_n"] & 0\\
0\arrow[r] & T_n\arrow[r,hook] & T_{n+1}\arrow[r,two heads] & T_{n+1}/T_n\arrow[r] & 0
\end{tikzcd}.
\]
%The left square commutes because both vertical maps are induced by $\ph$, and $\bar\ph_n$ is the induced morphism between the cokernels. 
The image of the composite $\Th T_n\to T_{n+1}\to T_{n+1}/T_n$ is $(\ph_\Th T_n+T_n)/T_n$, and
$\ph_\Th T_n+T_n=T_{n+1}$ by (F3), since $N\le T_n\le T_{n+1}$. Hence this composite is an epimorphism. It follows that  $\bar\ph_n$ is also an epimorphism. Using $L\circ\Th=L$, we obtain
\[
d_n=L(T_{n+1}/T_n)\le L\bigl(\Th(T_n/T_{n-1})\bigr)=L(T_n/T_{n-1})=d_{n-1}.
\]

The conclusion follows from the equality $L(T_n)=\sum_{i<n}d_i$.
\end{proof}

\begin{definition}\label{def:lfin}
An object $M$ of $\G$ is \emph{locally $L$-finite} if $L(N)<\infty$ for every finitely generated $N\le M$. A flow
$(M,\ph)$ is locally $L$-finite if $M$ is.
\end{definition}

\begin{lemma}\label{lem:lfin}
Let $M$ be locally $L$-finite. Then every subobject and every quotient of $M$ is locally $L$-finite, and
$L(T_n(\ph,N))\le nL(N)<\infty$ for every flow $(M,\ph)$ and every finitely generated $N\le M$.
\end{lemma}

\begin{proof}
A finitely generated subobject of a subobject of $M$ is a finitely generated subobject of $M$. Let $\pi\colon M\to M''$ be
an epimorphism and $N''\le M''$ finitely generated. By Lemma~\ref{lem:lift-fg} there is a finitely generated $N\le M$
with $\pi(N)=N''$, so $L(N'')\le L(N)<\infty$. The last statement follows from (F2), since
$T_n(\ph,N)$ is a quotient of $\bigoplus_{i<n}\Th^iN$ (or directly from Lemma~\ref{lem:mono}).
\end{proof}

\begin{definition}\label{def:entropy}
For a $\Th$-flow $(M,\ph)$ with $M$ locally $L$-finite and $N\le M$ with $L(N)<\infty$ we define the following
\emph{entropies}:
\begin{gather*}
\ent_L(\ph,N)=\lim_n\frac{L(T_n(\ph,N))}{n},\\
\ent_L(\ph)=\sup\{\ent_L(\ph,N)\mid N\le M\text{ finitely generated}\}\in[0,\infty].
\end{gather*}
We write $\ent_L^\Th$ when the autoequivalence has to be specified.
\end{definition}

\begin{remark}\label{rem:classical-entropies}
For $\Th=\mathrm{id}$ and $\G=\Mod R$ this is the algebraic $L$-entropy of Salce and Zanardo \cite{SZ}. It was studied for discrete
$L$ in \cite{SVV} and for arbitrary $L$ in \cite{SV}. The above Lemma~\ref{lem:mono} is \cite[Lemma 1.9]{SZ} and
\cite[Lemma 3.1, Proposition 3.2]{SV}. For $\G=\Mod\Z$ and $L=\log|-|$ it is the algebraic entropy of torsion abelian groups
\cite{DGSZ}. The restriction to locally $L$-finite flows is necessary for the Addition Theorem \cite[Example 3.4]{SV}.
\end{remark}

\begin{lemma}\label{lem:basic}
Let $(M,\ph)$ be a $\Th$-flow with $M$ locally $L$-finite and $N,N'\le M$ of finite length.
\begin{enumerate}
\item If $N'\le N$ then $\ent_L(\ph,N')\le\ent_L(\ph,N)\le\ent_L(\ph,N')+L(N/N')$,
\item $\ent_L(\ph,N+N')\le\ent_L(\ph,N)+\ent_L(\ph,N')$,
\item $\ent_L(\ph,T_m(\ph,N))=\ent_L(\ph,N)$ for $m\ge1$,
\item $\ent_L(\ph,N)\le\ent_L(\ph)$, even if $N$ is not finitely generated.
\end{enumerate}
\end{lemma}

\begin{proof}
(1) By (F2), $T_n(\ph,N)/T_n(\ph,N')$ has length at most $nL(N/N')$.

(2) $T_n(\ph,N+N')=T_n(\ph,N)+T_n(\ph,N')$ by (F1).

(3) follows from (F3).

(4) We follow the argument of \cite[Lemma 2.1, Proposition 4.2]{SV}. Let $\varepsilon>0$. By property (2) of a length function,
$L(N)=\sup\{L(N')\mid N'\le N\text{ finitely generated}\}$, and this supremum is finite by hypothesis, so there
is a finitely generated $N'\le N$ with $L(N')>L(N)-\varepsilon$. By additivity on
$0\to N'\to N\to N/N'\to0$, and since $L(N')\le L(N)<\infty$, we get $L(N/N')=L(N)-L(N')<\varepsilon$. As
$N'$ is finitely generated, $\ent_L(\ph,N')\le\ent_L(\ph)$, and (1) gives
$\ent_L(\ph,N)\le\ent_L(\ph,N')+\varepsilon\le\ent_L(\ph)+\varepsilon$.
\end{proof}

We list in the following proposition some important properties. For modules and $\Th=\mathrm{id}$ they are in
\cite{SZ,SVV,SV}, and for actions of amenable groups in \cite[Section 4]{VirAmenable}. For instance, (2), (3) and (5)
correspond to \cite[Example 4.5, Lemma 4.6, Corollaries 4.10, 4.11]{VirAmenable} and to \cite[\S2.2, Facts (i), (v)]{SVV}.

\begin{proposition}\label{prop:first}
Let $(M,\ph)$ be a $\Th$-flow with $M$ locally $L$-finite.
\begin{enumerate}
\item \emph{(Invariance)} Isomorphic flows have the same entropy.
\item \emph{(Vanishing)} If $L(M)<\infty$, or more generally if $L\bigl(\sum_{i\ge0}\ph_\Th^iN\bigr)<\infty$ for
every finitely generated $N\le M$, then $\ent_L(\ph)=0$.
\item \emph{(Monotonicity)} If $M'\le M$ is invariant then $\ent_L(\ph')\le\ent_L(\ph)$ and
$\ent_L(\bar\ph)\le\ent_L(\ph)$.
\item \emph{(Logarithmic law)} For $m\ge1$, $(M,\ph^{(m)})$ is a $\Th^m$-flow and
$\ent^{\Th^m}_L(\ph^{(m)})=m\cdot\ent^\Th_L(\ph)$.
\item \emph{(Continuity)} If $M=\bigcup_iM_i$ is a directed union of invariant subobjects, then
$\ent_L(\ph)=\sup_i\ent_L(\ph|_{M_i})$. More generally, if $(M,\ph)=\varinjlim_{i\in I}(M_i,\ph_i)$ is the colimit of a
directed system of locally $L$-finite flows, then
\[
\ent_L(\ph)\le\liminf_{i\in I}\ent_L(\ph_i):=\sup_{i\in I}\inf_{j\ge i}\ent_L(\ph_j).
\]
\end{enumerate}
\end{proposition}

\begin{proof}
(1) and (2) are clear, since $L(T_n)$ is bounded in (2).

(3) The first inequality is clear. For the
second, a finitely generated $N''\le M/M'$ is the image of a finitely generated $N\le M$ by
Lemma~\ref{lem:lift-fg} (as in Lemma~\ref{lem:lfin}), and
$T_n(\bar\ph,N'')$ is a quotient of $T_n(\ph,N)$ by Lemma~\ref{lem:image-traj}.

(4) Write $\psi=\ph^{(m)}$. Since $\ph^{(a)}\circ\Th^a(\ph^{(b)})=\ph^{(a+b)}$, we have $\psi^{(j)}=\ph^{(mj)}$, so the
operation on subobjects defined by the $\Th^m$-flow $\psi$ is $N\mapsto\psi_{\Th^m} N=\ph_\Th^mN$, and
\[
T_n\bigl(\psi,T_m(\ph,N)\bigr)=\sum_{j<n}\sum_{i<m}\ph_\Th^{mj+i}N=T_{nm}(\ph,N).
\]
Hence $\ent_L^{\Th^m}(\psi,T_m(\ph,N))=\lim_nL(T_{nm}(\ph,N))/n=m\,\ent_L(\ph,N)$.

In order to prove the inequality $\le$, we observe that for every
finitely generated $N$ we can apply Lemma~\ref{lem:basic}(1) and the last formula to obtain
\[
\ent_L^{\Th^m}(\psi,N)\le\ent_L^{\Th^m}(\psi,T_m(\ph,N))=m\,\ent_L(\ph,N)\le m\,\ent_L(\ph).
\]
For the converse inequality, the same formula gives
\[
m\,\ent_L(\ph,N)=\ent_L^{\Th^m}(\psi,T_m(\ph,N))\le\ent_L^{\Th^m}(\psi),
\]
since $T_m(\ph,N)$ is finitely generated.

(5) Every finitely generated subobject $N\le M$ factorizes through some $M_i$. It follows that
$\ent_L(\ph,N)=\ent_L(\ph|_{M_i},N)\le\ent_L(\ph|_{M_i})$. The reverse inequality is a consequence of (3).

For the second statement, since the colimits of flows are computed in $\G$ and $\Th$ 
commutes with colimits, we have $\Th M=\varinjlim\Th M_i$ and $\ph=\varinjlim\ph_i$, and the canonical morphisms
$\mu_i\colon M_i\to M$ are morphisms of flows. 

Since directed colimits are exact, $M$ is the directed union of the images
$\mu_i(M_i)$. Let $N\le M$ be finitely generated. Then $N\le\mu_{i_0}(M_{i_0})$ for some $i_0$, hence
$N\le\mu_j(M_j)$ for all $j\ge i_0$, since $\mu_{i_0}(M_{i_0})\le\mu_j(M_j)$. For such $j$, Lemma~\ref{lem:lift-fg} applied
to $M_j\twoheadrightarrow\mu_j(M_j)$ gives a finitely generated $N_j\le M_j$ with $\mu_j(N_j)=N$, and by
Lemma~\ref{lem:image-traj} $T_n(\ph,N)=\mu_j(T_n(\ph_j,N_j))$ is a quotient of $T_n(\ph_j,N_j)$. Therefore
$\ent_L(\ph,N)\le\ent_L(\ph_j,N_j)\le\ent_L(\ph_j)$ for all $j\ge i_0$, so $\ent_L(\ph,N)\le\inf_{j\ge i_0}\ent_L(\ph_j)\le
\liminf_i\ent_L(\ph_i)$. Taking the supremum over $N$ gives the claim.
\end{proof}

\begin{remark}\label{rem:loglaw}
The proof of (4) uses only that $\ent_L(\psi,-)$ is monotone and  $\ent_L(\psi,T_m(\ph,N))=m\,\ent_L(\ph,N)$. The equality
$\ent_L(\psi,N)=\ent_L(\psi,T_m(\ph,N))$ fails in general. The analogous wrong step invalidated the original proof of the
logarithmic law for the intrinsic entropy of \cite{DGSV}, which is not monotone. See \cite{TV}.
\end{remark}

We now consider a situation where the entropy is attained after finitely many steps.

\begin{proposition}\label{prop:discrete}
Let $(M,\ph)$ be a $\Th$-flow, let $N\le M$ be finitely generated with $L(N)<\infty$, and suppose that the set
$V(N)=\{L(Q)\mid Q\text{ a quotient of }N\}$ is finite. Then $d_n=\ent_L(\ph,N)$ for $n\gg0$. 

If
moreover $\ent_L(\ph,N)=0$ and $L(Q)=0$ implies $Q=0$ for quotients $Q$ of $N$, then
$T_m(\ph,N)$ is invariant for some $m$. Conversely, if some $T_m(\ph,N)$ is invariant then
$\ent_L(\ph,N)=0$.
\end{proposition}

\begin{proof}
By (F3), $T_{n+1}/T_n$ is a quotient of $\ph_\Th^nN$, hence of $\Th^nN$. Since $\Th^n$ is an autoequivalence with
$L\circ\Th^n=L$, the quotients of $\Th^nN$ are the objects $\Th^nQ$ with $Q$ a quotient of $N$, and $L(\Th^nQ)=L(Q)$. It follows that
$d_n\in V(N)$. By Lemma~\ref{lem:mono} the sequence $(d_n)$ is non-increasing, and this is enough to conclude that $\lim_nd_n=\ent_L(\ph,N)$ for $n>>0$.

If we also have $\ent_L(\ph,N)=0$, then $d_m=0$ for some $m$. Write $T_{m+1}/T_m\cong\Th^mQ$ with $Q$ a quotient of $N$. Then
$L(Q)=d_m=0$, so $Q=0$ by hypothesis, hence $T_{m+1}=T_m$, i.e.\ $\ph_\Th T_m\le T_m$ by (F3). Conversely, if $T_m$ is
invariant then $T_n=T_m$ for all $n\ge m$ by (F3), so $L(T_n)$ is bounded and $\ent_L(\ph,N)=0$.
\end{proof}

\begin{remark}\label{rem:discrete}
The hypothesis on $V(N)$ holds if the finite values of $L$ form a discrete subset of $\R$ (the \emph{discrete} length
functions of \cite{SVV}), e.g.\ if $L$ is integer valued. It fails for the length functions of valuation domains with dense
value group \cite{NR}, \cite[\S4]{SV}, and for them the conclusion may fail as well \cite[Example 4.5]{SV}.
\end{remark}

\subsection{The Addition Theorem}

The Addition Theorem is the main structural property of algebraic entropy: entropy is additive on short exact sequences
of flows, i.e.\ it is a length function on the category of locally $L$-finite flows. For modules and $\Th=\mathrm{id}$ it is
due to \cite{DGSZ} for torsion abelian groups, to \cite{SVV} for discrete $L$ and to \cite{SV} in general. Our proof is
different and works for arbitrary $\Th$ (see Remark~\ref{rem:AT-literature}).

\nw{The following result is the Addition Theorem for the entropy of twisted flows.}

\begin{theorem}\label{thm:AT}
Let $(M,\ph)$ be a $\Th$-flow with $M$ locally $L$-finite and let $M'\le M$ be invariant. Then
\[
\ent_L(\ph)=\ent_L(\ph')+\ent_L(\bar\ph),
\]
where $\ph'$ and $\bar\ph$ are the induced flows on $M'$ and $M''=M/M'$, respectively.
\end{theorem}

\begin{proof}
As in Lemma~\ref{lem:subflow}, we have a diagram \[
\begin{tikzcd}
	0\arrow[r] & \Th M'\arrow[r,"\Th(\iota)"]\arrow[d,"\ph'"] & \Th M\arrow[r,"\Th(\pi)"]\arrow[d,"\ph"]
	& \Th M''\arrow[r]\arrow[d,"\bar\ph"] & 0\\
	0\arrow[r] & M'\arrow[r,"\iota"] & M\arrow[r,"\pi"] & M''\arrow[r] & 0
\end{tikzcd}
\] By Lemma~\ref{lem:lfin}, $M'$ and $M''$ are locally $L$-finite, so all entropies of these flows are defined.

\emph{The inequality $\ge$.} Let $N_1\le M'$ and $N_2\le M''$ be finitely generated. Since $\pi$ is an
epimorphism and $N_2$ is finitely generated, Lemma~\ref{lem:lift-fg} gives a finitely generated $N_0\le M$ with
$\pi(N_0)=N_2$. Put $N=N_0+N_1$, which is a finitely generated subobject with $\pi(N)=N_2$. Denoting
$B_n=T_n(\ph,N)\cap M'$, Lemma~\ref{lem:split} gives us a diagram \[
\begin{tikzcd}
	0\arrow[r] & B_n\arrow[r]\arrow[d,hook] & T_n(\ph,N)\arrow[r,"\pi|_{T_n}"]\arrow[d,hook] &  T_n(\bar\ph,N_2)\arrow[r]\arrow[d,hook] & 0\\
	0\arrow[r] & M'\arrow[r,"\iota"] & M\arrow[r,"\pi"] & M''\arrow[r] & 0
\end{tikzcd}.
\] with $T_n(\ph',N_1)\le B_n$ and $\pi(T_n(\ph,N))=T_n(\bar\ph,N_2)$. Since this is valid for all $N_1$, $N_2$ and $n$, we obtain
\[\ent_L(\ph)\ge\ent_L(\ph')+\ent_L(\bar\ph).\]

\emph{The inequality $\le$.} Fix a finitely generated $N\le M$, and put
\begin{align*}
& T_n=T_n(\ph,N),\qquad B_n=T_n\cap M',\\ & N''=\pi(N),\qquad T_n''=\pi(T_n)=T_n(\bar\ph,N''),
\end{align*}
as in Lemma~\ref{lem:split}. Then $N''$ is finitely generated, and $L(N'')\le L(N)<\infty$.

Put
$c_n=L(T''_{n+1}/T''_n)$ for all $n\ge0$. By Lemma~\ref{lem:mono} applied to the flow $(M'',\bar\ph)$ and to $N''$, the sequence
$(c_n)$ is non-increasing and we denote
\[
c:=\lim_nc_n=\inf_nc_n=\ent_L(\bar\ph,N'').
\]

We prove the inequality through three claims.

\setcounter{claim}{0}
\begin{claim}\label{cl:AT1}
$L\bigl(B_{n+1}/(B_n+\ph_\Th B_n)\bigr)\le c_{n-1}-c_n$ for $n\ge1$.
\end{claim}
\begin{claimproof}
For every $n\ge0$ the inclusions of the above diagram can be completed in the following way: 
\[\begin{tikzcd}
	0\arrow[r] & B_n\arrow[r]\arrow[d,hook] & T_n(\ph,N)\arrow[r,"\pi|_{T_n}"]\arrow[d,hook] &  T_n(\bar\ph,N'')\arrow[r]\arrow[d,hook] & 0\\
	0\arrow[r] & B_{n+1}\arrow[r]\arrow[d,hook] & T_{n+1}(\ph,N)\arrow[r,"\pi|_{T_{n+1}}"]\arrow[d,hook] &  T_{n+1}(\bar\ph,N'')\arrow[r]\arrow[d,hook] & 0 \\
	0\arrow[r] & M'\arrow[r,"\iota"] & M\arrow[r,"\pi"] & M''\arrow[r] & 0
\end{tikzcd}.\]
By the $3\times 3$ lemma applied to the top rectangle, we have a short exact sequence
\[
E_n\colon\qquad 0\to B_{n+1}/B_n\to T_{n+1}/T_n\to T''_{n+1}/T''_n\to0 .
\]
We apply the exact functor $\Th$ on the short exact sequence $E_{n-1}$. From the proof of Lemma~\ref{lem:mono} there are canonical epimorphisms $\lambda_n:\Th\bigl(T_n/T_{n-1}\bigr)\twoheadrightarrow T_{n+1}/T_n$ and $\mu_n:\Th\bigl(T''_n/T''_{n-1}\bigr)\twoheadrightarrow T''_{n+1}/T''_n$, hence we have a commutative diagram 
\[
\begin{tikzcd}
	0\arrow[r] & \Th\bigl(B_n/B_{n-1}\bigr)\arrow[r]\arrow[d,"\kappa_n"] & \Th\bigl(T_n/T_{n-1}\bigr)\arrow[r]\arrow[d,two heads,"\lambda_n"]
	& \Th\bigl(T''_n/T''_{n-1}\bigr)\arrow[r]\arrow[d,two heads,"\mu_n"] & 0\\
	0\arrow[r] & B_{n+1}/B_n\arrow[r] & T_{n+1}/T_n\arrow[r] & T''_{n+1}/T''_n\arrow[r] & 0
\end{tikzcd}
\]
The snake lemma gives an epimorphism 
$
\Ker\mu_n\twoheadrightarrow \operatorname{Coker}\kappa_n,
$
so $\operatorname{Coker}\kappa_n=B_{n+1}/(B_n+\ph_\Th B_n)$ is a quotient of $\Ker\mu_n$, whose length is
$L(\Th(T''_n/T''_{n-1}))-L(T''_{n+1}/T''_n)=c_{n-1}-c_n$.
\end{claimproof}

\begin{claim}\label{cl:AT2}
$L(B_{m+n})\le L\bigl(T_{n+1}(\ph',B_m)\bigr)+n\,(c_{m-1}-c)$ for all $m,n\geq 1$.
\end{claim}
\begin{claimproof}
Fix $m\ge1$ and put
\[
U_i=B_{m+i}\quad(i\ge0),\qquad \eta_m=c_{m-1}-c\ \ge0 .
\]
Since $\ph_\Th B_k\le B_{k+1}$, $\ph$ induces morphisms $\Th U_{i-1}\to U_i$, and we have the
commutative diagram of inclusions and morphisms induced by $\ph$
\[
\begin{tikzcd}[column sep=small]
\Th U_0\arrow[r,hook]\arrow[dr,"\ph"] & \Th U_1\arrow[r,hook]\arrow[dr,"\ph"] & \Th U_2\arrow[r,hook]\arrow[dr,"\ph"]
 & \cdots\arrow[r,hook] & \Th U_{n-1}\arrow[dr,"\ph"] & \\
U_0\arrow[r,hook] & U_1\arrow[r,hook] & U_2\arrow[r,hook] & U_3\arrow[r,hook] & \cdots\arrow[r,hook] & U_n.
\end{tikzcd}
\]
Composing $j$ diagonal arrows (and $\Th$ applied to them) gives the morphism $\Th^jU_i\to U_{i+j}$ induced by
$\ph^{(j)}$, hence $\ph_\Th^jU_i\le U_{i+j}$.

Put $W_i=U_{i-1}+\ph_\Th U_{i-1}\le U_i$, the image of
$U_{i-1}\oplus\Th U_{i-1}\to U_i$. By Claim~\ref{cl:AT1} with $n=m+i-1$, we have for all $i\geq 1$ the inequality
\[
\varepsilon_i:=L(U_i/W_i)=L\bigl(B_{m+i}/(B_{m+i-1}+\ph_\Th B_{m+i-1})\bigr)\le c_{m+i-2}-c_{m+i-1}.
\]
It follows that $\sum_{i\ge1}\varepsilon_i\le c_{m-1}-c=\eta_m$. 

Fix $n\ge1$ and define
\[
Z_0=T_{n+1}(\ph',U_0),\qquad Z_i=Z_{i-1}+T_{n-i+1}(\ph',U_i)\quad(1\le i\le n).
\]
By Lemma~\ref{lem:traj-sub}(1), $T_k(\ph',U_i)=T_k(\ph,U_i)$, and since $\ph_\Th^jU_i\le U_{i+j}$, all $Z_i$ lie in $U_n$.
Moreover, we have $Z_n\ge U_n$, hence we obtain a finite filtration
\[
Z_0\le Z_1\le\dots\le Z_{n-1}\le Z_n=U_n=B_{m+n}.
\]
Let $1\le i\le n$. For $0\le j\le n-i$, both $\ph_\Th^jU_{i-1}$ and
$\ph_\Th^{j+1}U_{i-1}$ lie in $T_{n-i+2}(\ph',U_{i-1})\le Z_{i-1}$, so $\ph_\Th^jW_i\le Z_{i-1}$. Consider the
morphism $\Th^jU_i\to Z_i/Z_{i-1}$ obtained from the morphism $\Th^jU_i\to Z_i$ induced by $\ph^{(j)}$ (its image is
$\ph_\Th^jU_i\le Z_i$) by composing with the projection. It kills $\Th^jW_i$, and $\Th^jU_i/\Th^jW_i=\Th^j(U_i/W_i)$ because $\Th$ is
exact. Summing over $j$ we get a commutative diagram
\[
\begin{tikzcd}
\displaystyle\bigoplus_{j=0}^{n-i}\Th^jU_i\arrow[r,two heads]\arrow[dr,"(\ph^{(j)})_j"'] &
\displaystyle\bigoplus_{j=0}^{n-i}\Th^j\bigl(U_i/W_i\bigr)\arrow[d,two heads]\\
& Z_i/Z_{i-1}
\end{tikzcd}.
\]
In this diagram the diagonal map is an epimorphism, because $Z_i=Z_{i-1}+\sum_{j\le n-i}\ph_\Th^jU_i$, and it follows that the
vertical map is also an epimorphism. Since $L(\Th^j(U_i/W_i))=L(U_i/W_i)=\varepsilon_i$, we obtain $L(Z_i/Z_{i-1})\le(n-i+1)\varepsilon_i$.
Therefore
\begin{align*}
L(B_{m+n})=L(U_n)&\le L\bigl(T_{n+1}(\ph',B_m)\bigr)+\sum_{i=1}^n(n-i+1)\varepsilon_i\\
&\le L\bigl(T_{n+1}(\ph',B_m)\bigr)+n\,\eta_m .
\end{align*}
\end{claimproof}

\begin{claim}\label{cl:AT3}
$\ent_L(\ph,N)\le\ent_L(\ph')+\ent_L(\bar\ph)+c_{m-1}-c$ for every $m\ge1$.
\end{claim}
\begin{claimproof}
Fix $m\ge1$. Since $L(B_j)\le L(T_j)\le jL(N)$, the sequence $L(B_j)/j$ is bounded, and
$\limsup_n\frac{L(B_{m+n})}{n}=\limsup_n\frac{L(B_{m+n})}{m+n}\frac{m+n}{n}=\limsup_j\frac{L(B_j)}{j}.$

Applying Lemma~\ref{lem:mono} to the flow $(M',\ph')$, we have
$L(T_{n+1}(\ph',B_m))/n\to\ent_L(\ph',B_m)$. 

Dividing the inequality of Claim~\ref{cl:AT2} by $n$ and letting $n\to\infty$ we obtain,
using Lemma~\ref{lem:basic}(4) for $B_m\le M'$,
\[
\limsup_j\frac{L(B_j)}{j}\le\ent_L(\ph',B_m)+\eta_m\le\ent_L(\ph')+\eta_m .
\]
By Lemma~\ref{lem:split}(3), $L(T_j)/j=L(B_j)/j+L(T''_j)/j$, and $L(T''_j)/j\to c$, so
\[
\ent_L(\ph,N)\le\ent_L(\ph')+\eta_m+\ent_L(\bar\ph,N'')\le\ent_L(\ph')+\ent_L(\bar\ph)+\eta_m .
\]
\end{claimproof}

Since $\eta_m=c_{m-1}-c\to0$, Claim~\ref{cl:AT3} gives $\ent_L(\ph,N)\le\ent_L(\ph')+\ent_L(\bar\ph)$, and we obtain the conclusion by taking the
supremum over $N$.
\end{proof}

\begin{corollary}\label{cor:AT}
\begin{enumerate}
\item $\ent_L(\ph_1\oplus\ph_2)=\ent_L(\ph_1)+\ent_L(\ph_2)$.
\item Let $(M_1,\ph_1)\xrightarrow{u}(M,\ph)\xrightarrow{v}(M_2,\ph_2)$ be morphisms of locally $L$-finite
flows, exact at $M$. Then $\ent_L(\ph)\le\ent_L(\ph_1)+\ent_L(\ph_2)$, with equality if the sequence represents a short exact sequence.
\end{enumerate}
\end{corollary}

\begin{proof}
(2) $\Img u$ is invariant, an equivariant quotient of $M_1$, and $M/\Img u\cong\Img v$ is an invariant
subobject of $M_2$. Apply Theorem~\ref{thm:AT} and Proposition~\ref{prop:first}(3).
\end{proof}

\begin{remark}\label{rem:AT-literature}
The proof of Theorem~\ref{thm:AT} differs from the known proofs in the classical case. In \cite{DGSZ}, for torsion abelian
groups, the proof reduces to $p$-groups, computes the entropy of cyclic trajectories through Ulm--Kaplansky invariants and
argues by induction on $\ent(\bar\ph)/\log p$. In \cite{SVV}, for discrete $L$, it uses $L$-purifications, $L$-minimal elements
and induction on the values of $L$. In \cite{SV}, for arbitrary $L$, it first treats automorphisms, then passes to the
quotient by the hyperkernel $\bigcup_n\Ker\ph^n$ and uses the central localization $-\otimes_{R[X]}R[X^{\pm1}]$, and in
\cite{VirAmenable}, for amenable groups, it uses Ornstein--Weiss quasi-tilings for finitely generated modules and then an
extension argument. Our proof uses neither discreteness, nor invertibility, localization or elements. Its ingredients are
the snake-lemma estimate of Claim~\ref{cl:AT1} and the filtration $(Z_i)$ in the proof of Claim~\ref{cl:AT2}. %\unv{We did not find this argument in the
%literature.}

\end{remark}

\subsection{Bernoulli flows}\label{subsec:bernoulli}
For an endomorphism of modules the basic example is the Bernoulli shift on $K^{(\N)}=K\otimes_RR[X]$, whose entropy is
$L(K)$ \cite[Example 2.14]{SVV}. In our setting the Bernoulli flows are the free $\Th$-flows. To what extent their entropies
determine the entropy of all flows is discussed in \cite{SVV} and in the note \cite{BreazUniqueness}.

\begin{definition}\label{def:bernoulli}
Let $N_0\in\G$ and $B=\bigoplus_{i\ge0}\Th^iN_0$. Since $\Th$ commutes with coproducts,
$\Th B\cong\bigoplus_{i\ge0}\Th^{i+1}N_0=\bigoplus_{i\ge1}\Th^iN_0$ canonically. The \emph{Bernoulli flow} on $N_0$
is $(B,\beta)$, where $\beta\colon\Th B\to B$ is this isomorphism followed by the inclusion of
$\bigoplus_{i\ge1}\Th^iN_0$ into $B$.
\end{definition}

Thus $(B,\beta)$ is the free $\Th$-flow on $N_0$: morphisms of flows $(B,\beta)\to(M,\ph)$ correspond to morphisms $u\colon N_0\to M$,
the morphism of flows corresponding to $u$ having components $\ph^{(i)}\circ\Th^i(u)$ on the summands $\Th^iN_0$.

\nw{The entropy of a Bernoulli flow is the length of the object on which it is built.}

\begin{proposition}\label{prop:bernoulli}
If $L(N_0)<\infty$, then $\ent_L(\beta)=L(N_0)$ for the Bernoulli flow $(B,\beta)$ on $N_0$.
\end{proposition}

\begin{proof}
$\beta_\Th^iN_0$ is the $i$-th summand, so $L(T_n(\beta,N_0))=nL(N_0)$ and $\ent_L(\beta)\ge L(N_0)$ by
Lemma~\ref{lem:basic}(4). Any finitely generated $N\le B$ lies in $T_m(\beta,N_0)$ for some $m$, hence
$\ent_L(\beta,N)\le\ent_L(\beta,T_m(\beta,N_0))=L(N_0)$.
\end{proof}

\subsection{Entropy and localization}\label{subsec:localization}\label{subsec:stableR}\label{subsec:stable}

\nw{We show that the entropy of a flow only depends on its localization, the invertible flow obtained by inverting $\ph$, and we
compare it with the length of the localization, the stable rank.}
\nw{Let $(M,\ph)$ be a $\Th$-flow. Put $M_n=\Th^{-n}M$ and $g_n=\Th^{-n-1}(\ph)\colon M_n=\Th^{-n-1}\Th M\to M_{n+1}$, and let $M[\ph^{-1}]$ be the colimit of the
sequence
\[
M\xrightarrow{\ g_0\ }\Th^{-1}M\xrightarrow{\ g_1\ }\Th^{-2}M\to\cdots,
\]
with canonical morphisms $\iota_n\colon M_n\to M[\ph^{-1}]$. Put $\iota=\iota_0$ and $I_n=\Img\iota_n$. Note that $\Th(g_n)=g_{n-1}$ for $n\ge1$, $\Th(g_0)=\ph$, and the
composite $M\to M_n$ of the first $n$ arrows is $\Th^{-n}(\ph^{(n)})$.}

\begin{proposition}\label{prop:loc}
\nw{\begin{enumerate}
\item There is a unique isomorphism $\psi\colon\Th M[\ph^{-1}]\to M[\ph^{-1}]$ with $\psi\circ\Th(\iota_n)=\iota_{n-1}$ for $n\ge1$. Thus $(M[\ph^{-1}],\psi)$ is an
invertible $\Th$-flow, and $\iota\colon(M,\ph)\to(M[\ph^{-1}],\psi)$ is a morphism of flows.
\item The assignment $(M,\ph)\mapsto(M[\ph^{-1}],\psi)$ is a functor from $\Th$-flows to invertible $\Th$-flows, and $\iota$ is a natural transformation.
The functor $(M,\ph)\mapsto M[\ph^{-1}]$ from $\Th$-flows to $\G$ is exact and preserves colimits.
\item $I_0\le I_1\le\cdots$ are invariant subobjects of $M[\ph^{-1}]$ with union $M[\ph^{-1}]$, and $\psi^{(n)}$ restricts to an isomorphism of flows
$\Th^nI_n\cong I_0$.
\item $\Ker\iota=\bigcup_n\Ker\Th^{-n}(\ph^{(n)})$ is the part of $M$ killed by the iterates of $\ph$, and $\iota$ is an isomorphism if and only if $\ph$
is an isomorphism.
\item For $m\ge1$, the localization of the $\Th^m$-flow $(M,\ph^{(m)})$ is $M[\ph^{-1}]$.
\end{enumerate}}
\end{proposition}

\begin{proof}
\nw{(1) Since $\Th$ commutes with colimits, $\Th M[\ph^{-1}]=\varinjlim_n\Th M_n=\varinjlim_nM_{n-1}$, with canonical morphisms $\Th(\iota_n)$. As
$\iota_n\circ g_{n-1}=\iota_{n-1}$, the morphisms $\iota_{n-1}$ are compatible and define $\psi$, which is the shift of the colimit, hence an
isomorphism. Moreover $\psi\Th(\iota_0)=\psi\Th(\iota_1)\Th(g_0)=\iota_0\ph$.

(2) A morphism of flows $u\colon(M,\ph)\to(M',\ph')$ satisfies $\Th^{-n-1}(\ph')\circ\Th^{-n}(u)=\Th^{-n-1}(\ph'\Th(u))=\Th^{-n-1}(u)\circ\Th^{-n-1}(\ph)$, so the morphisms
$\Th^{-n}(u)$ form a morphism of sequences and induce $u[\ph^{-1}]\colon M[\ph^{-1}]\to M'[\ph'^{-1}]$, compatible with $\iota$ and $\psi$. The functor
$M\mapsto M[\ph^{-1}]$ is a directed colimit of the exact, colimit-preserving functors $(M,\ph)\mapsto\Th^{-n}M$, and directed colimits are exact
in $\G$ and commute with colimits.

(3) From $\iota_n=\iota_{n+1}g_n$ we get $I_n\le I_{n+1}$, and $M[\ph^{-1}]=\bigcup_nI_n$ since directed colimits are exact. As $\Th$ preserves images,
$\psi_\Th I_{n+1}=\Img(\psi\Th(\iota_{n+1}))=I_n\le I_{n+1}$ and $\psi_\Th I_0=\Img(\iota_0\ph)\le I_0$, so the $I_n$ are invariant. The isomorphism
$\psi^{(n)}\colon\Th^nM[\ph^{-1}]\to M[\ph^{-1}]$ is an isomorphism of flows $(\Th^nM[\ph^{-1}],\Th^n\psi)\to(M[\ph^{-1}],\psi)$, since both composites are $\psi^{(n+1)}$,
and it maps $\Th^nI_n$ onto $\psi^n_\Th I_n=I_0$.

(4) The first assertion holds since directed colimits are exact and the composite $M\to M_n$ is $\Th^{-n}(\ph^{(n)})$. If $\ph$ is an isomorphism,
so are all $g_n$, and hence $\iota$. Conversely, if $\iota$ is an isomorphism, then $\ph=\iota^{-1}\psi\Th(\iota)$ is an isomorphism.

(5) The colimit defining $M[(\ph^{(m)})^{-1}]$ is that of the subsequence $M_0\to M_m\to M_{2m}\to\cdots$, which is cofinal.}
\end{proof}

\begin{remark}\label{def:stablerank}\label{prop:rhat}\label{prop:stable}\label{rem:almkvist}
\nw{Since localization is exact and preserves directed unions (Proposition~\ref{prop:loc}), every $\Th$-invariant length function $L$ on $\G$
gives a length function on $\Th$-flows,
\[
\hat r_L(M,\ph)=L\bigl(M[\ph^{-1}]\bigr),
\]
which we call the \emph{stable rank} of the flow. For $N\le M$ of finite length, $L(\iota N)=\lim_nL(\ph^n_\Th N)=:r_L(\ph,N)$, since $M\to M_n$ maps $N$ onto
$\Th^{-n}\ph^n_\Th N$, and if $M$ is locally $L$-finite, then $\hat r_L(M,\ph)=L(\Img\iota)=\sup_Nr_L(\ph,N)=:r_L(\ph)$, since $M[\ph^{-1}]=\bigcup_nI_n$ with
$I_n\cong\Th^{-n}I_0$. For $\Th=\mathrm{id}$ and finite-dimensional vector spaces, $r_L(\ph)$ is the number of non-zero eigenvalues of $\ph$.}
\end{remark}

\nw{The entropy only depends on the localization, and it is bounded by the stable rank.}

\begin{proposition}\label{prop:entloc}
\nw{Let $(M,\ph)$ be a locally $L$-finite $\Th$-flow and $N\le M$ of finite length.
\begin{enumerate}
\item $\ent_L(\ph,N)\le r_L(\ph,N)$, hence $\ent_L(\ph)\le r_L(\ph)$.
\item $M[\ph^{-1}]$ is locally $L$-finite and $\ent_L(\ph)=\ent_L\bigl(M[\ph^{-1}],\psi\bigr)$.
\item If $r_L(\ph)<\infty$, then $\ent_L(\ph)=0$.
\end{enumerate}}
\end{proposition}

\begin{proof}
\nw{(1) By Lemma~\ref{lem:mono}, $\ent_L(\ph,N)=\lim_nd_n$, and $d_n=L(T_{n+1}/T_n)\le L(\ph_\Th^nN)$, since $T_{n+1}=T_n+\ph^n_\Th N$.

(2) Let $K=\Ker\iota$. It is the union of the kernels of the morphisms $\Th^{-n}(\ph^{(n)})\colon M\to\Th^{-n}M$, and it is invariant. If $N\le K$ is
finitely generated, then $N$ lies in one of these kernels, so $\ph^m_\Th N=0$ for some $m$, hence $T_j(\ph,N)=T_m(\ph,N)$ for $j\ge m$ and
$\ent_L(\ph|_K,N)=0$. Thus $\ent_L(\ph|_K)=0$. By the Addition Theorem~\ref{thm:AT}, $\ent_L(\ph)=\ent_L(M/K)=\ent_L(I_0)$, since $\iota$ induces an
isomorphism of flows $M/K\cong I_0$. For a $\Th$-flow $(P,\chi)$ and $n\ge0$, $(\Th^nP,\Th^n\chi)$ is a $\Th$-flow with trajectories $\Th^nT_j(\chi,Q)$, so it
has the same entropy, since $L\circ\Th=L$. Hence $\ent_L(I_n)=\ent_L(\Th^nI_n)=\ent_L(I_0)$ for all $n$. Every $I_n\cong\Th^{-n}I_0$ is locally $L$-finite,
and every finitely generated subobject of $M[\ph^{-1}]=\bigcup_nI_n$ lies in some $I_n$. So $M[\ph^{-1}]$ is locally $L$-finite, and by
Proposition~\ref{prop:first}(5), $\ent_L(M[\ph^{-1}])=\sup_n\ent_L(I_n)=\ent_L(I_0)=\ent_L(\ph)$.

(3) If $L(M[\ph^{-1}])<\infty$, then $\ent_L(\psi)=0$ by Proposition~\ref{prop:first}(2), and we conclude by (2).}
\end{proof}

\begin{remark}\label{rem:rankentropy}
\nw{For $\Th=\mathrm{id}$, $\G=\Mod\Bbbk$ and $L=\dim_\Bbbk$, a flow is a $\Bbbk[x]$-module $M$, and $r_L(\ph)=\dim_\Bbbk M[x^{-1}]$, while $\ent_L(\ph)=\operatorname{rk}_{\Bbbk[x]}M$
is the rank of $M[x^{-1}]$ over $\Bbbk[x^{\pm1}]$. A Laurent module of finite dimension is torsion, which explains Proposition~\ref{prop:entloc}(3).
For $N$ finitely generated, the increment $d_n$ is the part of $\ph^n_\Th N$ which is new at step $n$, while $L(\ph^n_\Th N)$ is the part which
survives, so $\ent_L(\ph,N)\le r_L(\ph,N)$.}
\end{remark}

\begin{remark}\label{prop:sumsent}
\nw{Entropy and stable rank are additive in the length function. Let $(L_j)_{j\in J}$ be length functions on $\G$ with $L_j\circ\Th=L_j$,
each finite on $\fp(\G)$, such that the family is locally finite on $\fp(\G)$, and let $L=\sum_jL_j$, which is a length function with
$L\circ\Th=L$ by Lemma~\ref{lem:sums}. Then $\ent_L(\ph)=\sum_j\ent_{L_j}(\ph)$ and $r_L(\ph)=\sum_jr_{L_j}(\ph)$ for every $\Th$-flow $(M,\ph)$. Indeed, for
$N$ finitely generated only finitely many $L_j(N)$ are non-zero, by (G2), so the lengths of the trajectories and of the
iterated images of $N$ are finite sums, and one passes to the limit and then to the supremum over $N$, using the monotonicity in
$N$ (Lemma~\ref{lem:basic}(1)). We leave the details to the reader.}
\end{remark}

\subsection{Flows as modules over twisted polynomial categories}\label{subsec:mitchell}
\nw{We conclude this section with a description of the category of flows, which explains the analogy with polynomial rings
used throughout. It is not needed for the proofs above.}

\nw{Let $\C$ be a small additive category, $\G=\Mod\C$ the category of additive functors $\C^{\mathrm{op}}\to\mathrm{Ab}$, and $\sigma$ an
automorphism of $\C$. Let $\Th=\sigma^*$ be the restriction along $\sigma$, $(\Th M)(c)=M(\sigma c)$. It is an exact autoequivalence of
$\G$ commuting with coproducts.}

\nw{Let $\C[t;\sigma]$ be the additive category with the same objects as $\C$, with
\[
\C[t;\sigma](c,d)=\bigoplus_{i\ge0}\C(\sigma^ic,d),
\]
the summand of index $i$ being thought of as $\C(\sigma^ic,d)\,t^i$, and with the composition $(g\,t^j)\circ(h\,t^i)=\bigl(g\circ\sigma^j(h)\bigr)\,t^{i+j}$.
For $\C$ with one object, i.e.\ a ring $R$, this is a skew polynomial ring, compare Example~\ref{ex:skew}.}

\begin{proposition}\label{prop:mitchell}
\nw{The category of $\Th$-flows in $\Mod\C$ is equivalent to $\Mod\C[t;\sigma]$. Under this equivalence, the flow
$(M,\ph)$ corresponds to the functor which agrees with $M$ on $\C$ and on which the morphism
$1_{\sigma c}\,t\in\C[t;\sigma](c,\sigma c)$ acts through $\ph_c\colon M(\sigma c)=(\Th M)(c)\to M(c)$, and the Bernoulli flow on the representable functor $\C(-,c)$ corresponds to the
representable functor $\C[t;\sigma](-,c)$.}
\end{proposition}

\begin{proof}
\nw{The category of $\Th$-flows is abelian with exact coproducts, computed in $\G$. By the universal property of Bernoulli flows,
\[
\Hom_{\mathrm{flows}}\bigl(B(\C(-,c)),(M,\ph)\bigr)\cong\Hom_\G(\C(-,c),M)\cong M(c),
\]
so the Bernoulli flows $B(\C(-,c))$, $c\in\C$, are small projective
objects, and they generate, since every flow $(M,\ph)$ is a quotient of $B(M)$ and $M$ is a quotient of a coproduct of
representable functors. By the theorem of Gabriel and Mitchell \cite{Mitchell}, the category of flows is equivalent to the
category of modules over the full subcategory formed by these generators. Finally,
\[
\Hom_{\mathrm{flows}}\bigl(B(\C(-,c)),B(\C(-,d))\bigr)\cong B(\C(-,d))(c)=\bigoplus_{i\ge0}\C(\sigma^ic,d),
\]
since $(\Th^i\C(-,d))(c)=\C(\sigma^ic,d)$, and one checks that the composition is the one of $\C[t;\sigma]$.}
\end{proof}

\nw{Since $\sigma$ is an automorphism, $\{t^n\}$ is an Ore system in $\C[t;\sigma]$, and the Ore localization at $t$ is the twisted Laurent category, i.e.\ the
crossed product of $\C$ with $\Z$. Under the equivalence of Proposition~\ref{prop:mitchell}, the localization $M\mapsto M[\ph^{-1}]$ of
Subsection~\ref{subsec:localization} is this Ore localization, and the invertible flows are the modules over the twisted Laurent
category.}

\nw{The category of flows inherits finiteness properties from $\G$. Here $\G$ is again an arbitrary locally coherent Grothendieck
category and $\Th$ an exact autoequivalence of $\G$. We write $\mathcal F$ for the category of $\Th$-flows, $U\colon\mathcal F\to\G$ for the forgetful
functor and $B\colon\G\to\mathcal F$ for its left adjoint, $N\mapsto(B(N),\beta)$.}

\nw{We record the finiteness properties of the category of flows. They are not used in the sequel, and we only sketch the
proofs. Part (2) extends Hilbert's basis theorem: for $\Th=\mathrm{id}$ and $\G=\Mod R$, the category of flows is $\Mod R[X]$, and (2) says that
$R[X]$ is right noetherian if $R$ is. The proof follows Hilbert's method, with the leading coefficients of the elements of an
ideal replaced by the leading coefficients of an invariant subobject of a Bernoulli flow.}

\begin{proposition}\label{prop:flowsfinite}\label{lem:leading}
\nw{Let $\G$ be a locally coherent Grothendieck category and $\Th$ an exact autoequivalence of $\G$, and let $\mathcal F$ be the category of
$\Th$-flows.
\begin{enumerate}
\item $\mathcal F$ is a locally finitely presented Grothendieck category. The Bernoulli flows $B(P)$, $P\in\fp(\G)$, are finitely presented
and generate $\mathcal F$, and the finitely presented flows are the cokernels of morphisms $B(P_1)\to B(P_0)$ with $P_0,P_1\in\fp(\G)$.
\item If $\G$ is locally noetherian, then so is $\mathcal F$.
\end{enumerate}}
\end{proposition}

\begin{proof}[Sketch of proof]
\nw{(1) This follows from Proposition~\ref{prop:mitchell} and the adjunction between $B$ and the forgetful functor. 
	
	(2) An invariant
subobject $K$ of $B(P)$ is determined by its leading coefficients: if $K_{\le d}=K\cap\bigoplus_{i\le d}\Th^iP$, then $K_{\le d}/K_{\le d-1}\cong\Th^dA_d(K)$ for
an increasing chain $A_0(K)\le A_1(K)\le\cdots$ of subobjects of $P$, and $K\le K'$ with $A_d(K)=A_d(K')$ for all $d$ implies $K=K'$. If $P$ is
noetherian, an ascending chain of invariant subobjects of $B(P)$ therefore stabilizes, as in the Hilbert basis theorem.}
\end{proof}

\begin{remark} 
\nw{In general $\mathcal F$ is not locally coherent: for $\Th=\mathrm{id}$ and $\G=\Mod R$, $\mathcal F=\Mod R[X]$, and there are coherent rings $R$ for which
$R[X]$ is not coherent} \unv{\cite{Soublin}}\nw{.}
\end{remark}

\section{Rank functions on compactly generated triangulated categories}\label{sec:tri}

\nw{For triangulated categories we use the terminology, notation and axioms of Neeman's book \cite{NeemanBook}. In particular (TR2)
and (TR3) denote the axioms on rotations of triangles and on the completion of commutative squares to morphisms of triangles.}

In this section we fix the setting. The restricted Yoneda functor $H\colon\T\to\Mod\Tc$ turns objects of $\T$ into objects
of a locally coherent Grothendieck category, and a rank function on $\Tc$ gives a length function on $\Mod\Tc$ (via
\cite{CGMZ} and Theorem~\ref{thm:A}). We extend the rank to all morphisms with compact source
(Definition~\ref{def:extrank} and Proposition~\ref{prop:ident}) and to all objects (Subsection~\ref{subsec:barrho}).

\subsection{The functor category of a compactly generated category}
Let $\T$ be a compactly generated triangulated category with suspension $\Sigma$ and subcategory of
compact objects $\Tc$. Let
\[
H\colon\T\to\Mod\Tc,\qquad H(X)=\Hom_\T(-,X)|_{\Tc}.
\]
We recall standard facts from \cite{KrauseSmashing}:
\begin{enumerate}
\item[(H1)] $\Mod\Tc$ is locally coherent and $\modc\Tc$ is an abelian Frobenius category,
\item[(H2)] every finitely presented object of $\Mod\Tc$ is the image of $H(g)$ for some morphism $g$ in $\Tc$, and embeds
in a representable functor,
\item[(H3)] $H$ is cohomological and preserves coproducts,
\item[(H4)] $H(X)$ is a filtered colimit of representables $H(D)$, $D\in\Tc$,
\item[(H5)] $\Hom(H(C),H(X))\cong\Hom_\T(C,X)$ for $C$ compact,
\item[(H6)] $H$ sends a homotopy colimit of a sequence to the colimit.
\end{enumerate}
For (H2): a finitely presented $F$ has a presentation $H(X)\xrightarrow{H(u)}H(Y)\to F\to0$ by Yoneda, so
$F=\operatorname{Coker}H(u)$. Completing $u$ to a triangle $X\xrightarrow{u}Y\xrightarrow{g}Z\to\Sigma X$, the sequence
$H(X)\to H(Y)\to H(Z)$ is exact, so $F\cong\Img H(g)\le H(Z)$. Conversely every $\Img H(g)$ is finitely presented,
being the image of a morphism between finitely presented objects in the abelian category $\modc\Tc$.

Consequently:
\begin{enumerate}
\item the finitely generated subobjects of $H(X)$ are exactly the images $\Img H(\alpha)$ of morphisms
$\alpha\colon C\to X$ with $C$ compact. We call such $\alpha$ \emph{probes} of $X$,
\item for a triangle $U\xrightarrow{\gamma}X\xrightarrow{\beta}Y\to$ one has $\Ker H(\beta)=\Img H(\gamma)$.
\end{enumerate}
Let $S$ be the autoequivalence of $\Mod\Tc$ given by $S(M)=M\circ\Sigma$. Then
$H(\Sigma^{-1}X)=S\,H(X)$ and $H(\Sigma^{-1}g)=S\,H(g)$.

\subsection{Rank functions and the associated length function}
\nw{We recall the definition of rank functions due to Chuang and Lazarev \cite[Definition 2.3]{CL}.}

\begin{definition}\label{def:rank}
A \emph{rank function} on $\Tc$ assigns to each morphism $g$ of $\Tc$ a number $\rho(g)\ge0$ such that:
\begin{enumerate}
\item[(M1)] $\rho(\Sigma g)=\rho(g)$,
\item[(M2)] $\rho(g\oplus g')=\rho(g)+\rho(g')$,
\item[(M3)] $\rho(g)+\rho(g')=\rho(\mathrm{id}_Y)$ for every triangle $X\xrightarrow{g}Y\xrightarrow{g'}Z\to$.
\end{enumerate}
One writes $\rho(X)=\rho(\mathrm{id}_X)$. The rank function is \emph{integral} if it takes integer values.
\end{definition}

\nw{Rank functions are determined by their values on objects, as shown by Chuang and Lazarev \cite[Proposition 2.4]{CL}.}

\begin{proposition}\label{prop:rank-objects}
Rank functions on $\Tc$ correspond bijectively to functions $\rho$ with non-negative values, defined on objects of $\Tc$ such that:
\begin{enumerate}
\item[(O1)] $\rho(\Sigma X)=\rho(X)$,
\item[(O2)] $\rho(X\oplus Y)=\rho(X)+\rho(Y)$,
\item[(O3)] $\rho(Y)\le\rho(X)+\rho(Z)$ for every triangle $X\to Y\to Z\to$.
\end{enumerate}
The correspondence is $X\mapsto\rho(\mathrm{id}_X)$, with inverse
$\rho(g)=\tfrac12\bigl(\rho(X)+\rho(Y)-\rho(\Cone g)\bigr)$ for $g\colon X\to Y$.
\end{proposition}

%We restrict to this ($1$-periodic, real-valued) case. See Remark~\ref{rem:periodic}.

\nw{The following theorem of Conde, Gorsky, Marks and Zvonareva \cite[Theorem A]{CGMZ} describes rank functions through the functor category.}

\begin{theorem}\label{thm:CGMZ}
Rank functions on $\Tc$ correspond bijectively to additive functions $\rhot\colon\modc\Tc\to\R_{\ge0}$ with $\rhot\circ S=\rhot$, via
\[
\rho(g)=\rhot\bigl(\Img H(g)\bigr).
\]
\end{theorem}

Let $L$ be the length function on $\Mod\Tc$ extending $\rhot$ (Theorem~\ref{thm:A}). Then $L\circ S=L$, and $L(H(C))=\rho(C)$ for
$C$ compact.

\emph{From now on $\rho$, $\rhot$ and $L$ are fixed.}

Now we extend the rank to all probes.

\begin{definition}\label{def:extrank}
For a probe $\alpha\colon C\to X$ ($C$ compact, $X\in\T$ arbitrary) put
\[
\rho(\alpha)=\inf\{\rho(\beta)\mid\beta\colon C\to D,\ D\in\Tc,\ \alpha\text{ factors through }\beta\}.
\]
\end{definition}
If $X$ is compact this agrees with the given value, because $\rho(\gamma\beta)\le\rho(\beta)$ in $\Tc$.

\begin{proposition}\label{prop:ident}
For every probe $\alpha\colon C\to X$, $\rho(\alpha)=L(\Img H(\alpha))$.
\end{proposition}

\begin{proof}
Write $K=\Ker H(\alpha)\le H(C)$ as the directed union of its finitely generated subobjects
$K_j$. The quotients $Q_j=H(C)/K_j$ are finitely presented. Since $N=\Img H(\alpha)\cong H(C)/K$, we obtain by
Lemma~\ref{lem:pres} that $L(N)=\inf_j\rhot(Q_j)$.

Let $\alpha=\gamma\beta$ with $\beta\colon C\to D$, $D\in\Tc$. Then $H(\alpha)=H(\gamma)H(\beta)$, so $H(\gamma)$ maps the
subobject $\Img H(\beta)\le H(D)$ onto $\Img H(\alpha)=N$:
\[
\begin{tikzcd}
H(C)\arrow[r,two heads]\arrow[dr,two heads] & \Img H(\beta)\arrow[r,hook]\arrow[d,two heads,"H(\gamma)|"] & H(D)\arrow[d,"H(\gamma)"]\\
& N=\Img H(\alpha)\arrow[r,hook] & H(X)
\end{tikzcd}
\]
Here $\Img H(\beta)$ is finitely presented by (H2), and from Theorem~\ref{thm:CGMZ} we have $\rhot(\Img H(\beta))=\rho(\beta)$. It follows that
$\Img H(\beta)$ is a finitely presented objects such that there exists an epimorphism $\Img H(\beta)\twoheadrightarrow N$. Using Definition~\ref{def:ext}(1), we have
$L(N)\le\rhot(\Img H(\beta))=\rho(\beta)$. Taking the infimum over the factorizations of $\alpha$ gives $L(N)\le\rho(\alpha)$.

Conversely, if we take an index $j$, the induced map $Q_j\to H(X)$ factors through some representable $H(D)\to H(X)$,
because $Q_j$ is finitely presented and $H(X)$ is a filtered colimit of representables. The composite
$H(C)\to Q_j\to H(D)$ has the form $H(\beta)$ for some $\beta\colon C\to D$, the map $H(D)\to H(X)$ is
$H(\gamma)$. Since $C$ is compact, from $H(\gamma\beta)=H(\alpha)$ we obtain $\gamma\beta=\alpha$. Since
$\Img H(\beta)$ is a quotient of $Q_j$, we obtain $\rho(\alpha)\le\rho(\beta)\le\rhot(Q_j)$, and taking the
infimum over $j$ gives $\rho(\alpha)\le L(N)$.
\end{proof}

Now, we record the basic properties for the values of rank functions applied to probes. The proofs follow from Proposition~\ref{prop:ident} and the properties of $L$, and are left to the reader.

\begin{corollary}\label{cor:rank}
Let $\alpha\colon C\to X$ and $\alpha'\colon C'\to X$ be probes.
\begin{enumerate}
\item $\rho(g\alpha)\le\rho(\alpha)$ for every morphism $g\colon X\to Y$, $\rho(\alpha\gamma)\le\rho(\alpha)$ for
$\gamma\colon C''\to C$ a morphism from $\Tc$, and $\rho(\Sigma\alpha)=\rho(\alpha)$.
\item $\max\{\rho(\alpha),\rho(\alpha')\}\le\rho(\alpha,\alpha')\le\rho(\alpha)+\rho(\alpha')$, where
$(\alpha,\alpha')\colon C\oplus C'\to X$, and $\rho(\alpha\oplus\alpha'')=\rho(\alpha)+\rho(\alpha'')$ for a
probe $\alpha''$ of another object.
\item If $g\colon X\to\Cone(\alpha)$ is the canonical map, then
$\rho(\alpha,\alpha')-\rho(\alpha)=\rho(g\alpha')$.
\item $\rho(\alpha)\le\rho(C)=\rho(\mathrm{id}_C)$, so $H(X)$ is locally $L$-finite (Definition~\ref{def:locfinite}) for every $X\in\T$, and
\[
L(H(X))=\sup\{\rho(\alpha)\mid\alpha\colon C\to X\text{ a probe of }X\},
\]
the supremum being over all compact objects $C$ and all morphisms $\alpha\colon C\to X$.
\item Let $X_0\xrightarrow{x_0}X_1\xrightarrow{x_1}X_2\to\cdots$ be a sequence in $\T$ with homotopy colimit $X=\hocolim_{i\in\N}X_i$ and
structure maps $\mu_i\colon X_i\to X$. If $\alpha=\mu_{i_0}\alpha_{i_0}$ for a probe $\alpha_{i_0}\colon C\to X_{i_0}$, and
$\alpha_{i+1}=x_i\alpha_i$ for $i\ge i_0$, then $\rho(\alpha)=\lim_i\rho(\alpha_i)$.
\end{enumerate}
\end{corollary}

%\begin{proof}
%All follow from Proposition~\ref{prop:ident} and the properties of $L$.

%For (3),
%$\Ker H(g)=\Img H(\alpha)$, so $\Img H(\alpha,\alpha')/\Img H(\alpha)\cong\Img H(g\alpha')$.

%For (4), $\rho(\alpha)=L(\Img H(\alpha))\le L(H(C))=\rho(C)$, and the finitely generated subobjects of $H(X)$ are the
%$\Img H(\alpha)$. Apply property (2) of a length function.

%For (5), $H(\alpha_i)=H(x_{i-1})\cdots H(x_{i_0})H(\alpha_{i_0})$ and, by (H6), $H(X)=\varinjlim_iH(X_i)$ with canonical morphisms
%$H(\mu_i)$. Let $N=\Img H(\alpha_{i_0})$, a quotient of $H(C)$, and let $K_i\le N$ be the kernel of the morphism
%$N\to H(X_i)$ induced by $H(x_{i-1}\cdots x_{i_0})$, so that $\Img H(\alpha_i)\cong N/K_i$. Since directed colimits are exact,
%$\Img H(\alpha)\cong N/\bigcup_iK_i$, and as $L(N)<\infty$,
%$L(\Img H(\alpha))=L(N)-%\sup_iL(K_i)=\lim_iL(N/K_i)=\lim_i\rho(\alpha_i)$.
%\end{proof}

If $C$ is a compact, the values of $L$ on quotients of $H(C)$ are controlled by the ranks of morphisms with source $C$, a result which generalizes Proposition~\ref{prop:ident}.

\begin{lemma}\label{lem:quotients}
Let $C\in\Tc$ and let $Q$ be a quotient of $H(C)$, say $Q=H(C)/K'$. Then
\[
L(Q)=\inf\{\rho(\beta)\mid\beta\colon C\to D,\ D\in\Tc,\ \Ker H(\beta)\le K'\},
\]
the infimum being over the morphisms $\beta$ such that $H(C)\to Q$ factors through $H(C)\twoheadrightarrow\Img H(\beta)$.
\end{lemma}

\begin{proof}
Every finitely presented quotient $\bar Q$ of $H(C)$ embeds in a representable $H(D)$ by (H2), and the composite
$H(C)\twoheadrightarrow\bar Q\hookrightarrow H(D)$ is $H(\beta)$ for some $\beta\colon C\to D$ by (H5), so $\bar Q\cong\Img H(\beta)$ and
$\rhot(\bar Q)=\rho(\beta)$. Conversely every $\Img H(\beta)$ is a finitely presented quotient of $H(C)$. The quotients
$H(C)/K'_j$, where $K'_j$ runs through the finitely generated subobjects of $K'$, are finitely presented, and they are
exactly the finitely presented quotients $\Img H(\beta)$ of $H(C)$ with $\Ker H(\beta)$ finitely generated and contained in $K'$.
Since $\Ker H(\beta)$ is always finitely generated (it is a kernel in the abelian category $\modc\Tc$, (G4)),
Lemma~\ref{lem:pres} gives the statement of this lemma, since $L(Q)=\inf_j\rhot\bigl(H(C)/K'_j\bigr)$.
%\[
%L(Q)=\inf_j\rhot\bigl(H(C)/K'_j\bigr)=\inf\{\rho(\beta)\mid\Ker H(\beta)\le K'\}.
%\]
\end{proof}

%For $Q=\Img H(\alpha)$, $\alpha\colon C\to X$ a probe, this is compatible with Proposition~\ref{prop:ident}: if %$\alpha$ factors through
%$\beta$ then $\Ker H(\beta)\le\Ker H(\alpha)$, and conversely, by the proof of Proposition~\ref{prop:ident}, for every $\beta$ with
%$\Ker H(\beta)\le\Ker H(\alpha)$ there is $\beta'$ with $\rho(\beta')\le\rho(\beta)$ through which $\alpha$ factors.

\subsection{The rank of an arbitrary object}\label{subsec:barrho}

From Corollary~\ref{cor:rank}(4), it follows that we can define the following notion of rank.

\begin{definition}\label{def:barrho}
\nw{For $A\in\T$ we define \textit{the rank of $A$} as $$\bar\rho(A)=L(H(A))=\sup\{\rho(\alpha)\mid\alpha\text{ a probe of }A\}\in[0,\infty].$$
More generally, for a morphism $g\colon X\to Y$ in $\T$ we put $\bar\rho(g)=L(\Img H(g))\in[0,\infty]$. Thus $\bar\rho(A)=\bar\rho(\mathrm{id}_A)$, and
$\bar\rho(g)=\rho(g)$ if $g$ is a morphism between compact objects, or, more generally, a probe (Proposition~\ref{prop:ident}).}
\end{definition}

The next proposition shows that $\bar\rho$ has the standard properties associated to a rank, if we cansider pure triangles. Moreover, it is compatible with the homotopy colimits computed in $\T$.

\begin{proposition}\label{prop:barrho}
\nw{\begin{enumerate}
\item \begin{enumerate} \item If $C$ is compact, then $\bar\rho(C)=\rho(C)$, 
\item for every object $A$ we have $\bar\rho(\Sigma A)=\bar\rho(A)$, and
%\item $\bar\rho(A)$ depends only on $H(A)$. \end{enumerate} 
\item 
$\bar\rho(A)=\bar\rho(A')$ if $H(A)\cong H(A')$. \end{enumerate}
\item For a triangle $A'\xrightarrow{u}A\xrightarrow{v}A''\xrightarrow{w}\Sigma A'$ we have
\[
\bar\rho(A')=\bar\rho(w)+\bar\rho(u),\qquad \bar\rho(A)=\bar\rho(u)+\bar\rho(v),\qquad \bar\rho(A'')=\bar\rho(v)+\bar\rho(w).
\]
In particular, if these values are finite, then
\[
\bar\rho(A')-\bar\rho(A)+\bar\rho(A'')=2\,\bar\rho(w),
\]
so $\bar\rho(A)\le\bar\rho(A')+\bar\rho(A'')$, with equality if and only if $\bar\rho(w)=0$, for instance if $w$ is a phantom map. In particular $\bar\rho$ is
additive on direct sums.
\item If $A=\hocolim A_i$ along a sequence whose structure maps $\mu_i$ satisfy that the $H(\mu_i)$ are monomorphisms, then
$\bar\rho(A)=\sup_i\bar\rho(A_i)$.
\item If $\rho=\sum_jc_j\rho_j$ is a locally finite sum of rank functions with $c_j\ge0$, then $\bar\rho=\sum_jc_j\bar\rho_j$.
\end{enumerate}}
\end{proposition}

\begin{proof}
(1) $L(H(C))=\rho(C)$, and $H(\Sigma A)=S^{-1}H(A)$ with $L\circ S=L$. 

(2) The sequence
\[
H(\Sigma^{-1}A'')\xrightarrow{H(\Sigma^{-1}w)}H(A')\xrightarrow{H(u)}H(A)\xrightarrow{H(v)}H(A'')\xrightarrow{H(w)}H(\Sigma A')
\]
is exact. Hence $H(A')$ is an extension of $\Img H(u)$ by $\Img H(\Sigma^{-1}w)$, $H(A)$ an extension of $\Img H(v)$ by $\Img H(u)$, and $H(A'')$ an
extension of $\Img H(w)$ by $\Img H(v)$. Since $H(\Sigma^{-1}w)=S\,H(w)$ and $L\circ S=L$, we have $L(\Img H(\Sigma^{-1}w))=\bar\rho(w)$, and the three
equalities follow from the additivity of $L$. The other assertions are immediate. If $w$ is phantom, then $H(w)=0$. 

(3) By (H6), $H(A)=\varinjlim H(A_i)$ is the directed union of
the subobjects $\Img H(\mu_i)\cong H(A_i)$. Apply continuity of $L$. 

(4) By Lemma~\ref{lem:sums} and the uniqueness in
Theorem~\ref{thm:A}, $L_\rho=\sum_jc_jL_{\rho_j}$, as in Corollary~\ref{prop:linear}.
\end{proof}

\begin{remark} The rank of large objects $\bar\rho$, defined through $H$, is the triangulated analogue of the extension of
Sylvester rank functions to all modules \cite{VirSylvester,LiBivariant}. 
\end{remark}

\nw{Proposition~\ref{prop:barrho}(2) says that $\bar\rho$, extended to morphisms, satisfies on all triangles of $\T$ the rank--nullity
formula of Chuang and Lazarev \cite{CL}, with values in $[0,\infty]$. It has some elementary but useful consequences.}

\begin{remark}\label{rem:errorterm}
\nw{(1) The formula $\bar\rho(A')-\bar\rho(A)+\bar\rho(A'')=2\bar\rho(w)$ says that $\bar\rho$ is additive on triangles up to an error term, given
by the rank of the connecting morphism, i.e.\ by the length of $\Img H(w)$. This is the real-valued analogue of the additivity of
the index up to an error term of Fedele, J{\o}rgensen and Shah \cite[Theorems F and G]{FJS}, for the subcategory $\Tc$ of $\T$. In
their notation, the triangles with $\T(\Tc,w)=0$ are exactly the pure triangles, and Proposition~\ref{prop:barrho}(2) shows that
$\bar\rho$ is additive on them.

(2) The three values $\bar\rho(A')$, $\bar\rho(A)$, $\bar\rho(A'')$ are of the form $a+b$, $b+c$, $c+a$ with $a=\bar\rho(w)$, $b=\bar\rho(u)$, $c=\bar\rho(v)$ in
$[0,\infty]$. Hence they satisfy the three triangle inequalities. If one of them is infinite, then at least two of them are
infinite, and otherwise they are the side lengths of a possibly degenerate triangle, $a,b,c$ being the distances from its
vertices to the points of contact of the inscribed circle. In particular, if $\bar\rho(A')=0$, then $\bar\rho(A)=\bar\rho(A'')$, so $\bar\rho$ does not
change along a morphism whose cone has rank zero.}
\end{remark}

\section{Twisted morphisms and admissible invariants}\label{sec:admissible}\label{subsec:admissible}

\nw{In this section we fix the setting for the rest of the paper, introduce admissible invariants of twisted morphisms and
show that they are additive on triangles up to an error term. The simplest one, the stable rank, is treated at the end of the
section. The main one, the entropy, is the subject of Section~\ref{sec:general}.}

\subsection{Twisted morphisms}\label{subsec:twisted}

\nw{Throughout the rest of the paper we fix the following data and notation.}

\begin{notation}\label{not:psi}
\nw{\begin{enumerate}
\item \emph{The autoequivalence.} $\Psi$ is a triangulated autoequivalence of $\T$. Thus $\Psi$ is an additive autoequivalence together with a
natural isomorphism $\theta\colon\Psi\Sigma\to\Sigma\Psi$ such that, for every triangle $X\xrightarrow{u}Y\xrightarrow{v}Z\xrightarrow{w}\Sigma X$,
\[
\Psi X\xrightarrow{\Psi u}\Psi Y\xrightarrow{\Psi v}\Psi Z\xrightarrow{\theta_X\circ\Psi w}\Sigma\Psi X
\]
is a triangle, called the \emph{image of the triangle under $\Psi$}. Note that $\Psi w$ ends in $\Psi\Sigma X$, and $\theta_X$ identifies this object
with $\Sigma\Psi X$. We assume that $\rho\circ\Psi=\rho$ on $\Tc$. Since $\Psi$ is an equivalence, it preserves coproducts and compact objects.
\item \emph{$\Psi$-pairs.} A \emph{$\Psi$-morphism} is a morphism $f\colon A\to\Psi A$, and we then call $(A,f)$ a \emph{$\Psi$-pair}. A
\emph{morphism of $\Psi$-pairs} $u\colon(A,f)\to(B,g)$ is a morphism $u\colon A\to B$ with $g\circ u=\Psi u\circ f$, i.e.\ such that the square
\[
\begin{tikzcd}[ampersand replacement=\&]
A \arrow[r,"u"] \arrow[d,"f"'] \& B \arrow[d,"g"] \\
\Psi A \arrow[r,"\Psi u"'] \& \Psi B
\end{tikzcd}
\]
commutes.
\item \emph{Shifts.} For a $\Psi$-pair $(A,f)$ we put $f_\Sigma=\theta_A^{-1}\circ\Sigma f\colon\Sigma A\to\Psi\Sigma A$, so that $(\Sigma A,f_\Sigma)$ is a $\Psi$-pair. If
$u\colon(A,f)\to(B,g)$ is a morphism of $\Psi$-pairs, then so is $\Sigma u\colon(\Sigma A,f_\Sigma)\to(\Sigma B,g_\Sigma)$, since by the naturality of $\theta$
\[
g_\Sigma\circ\Sigma u=\theta_B^{-1}\circ\Sigma(\Psi u\circ f)=\Psi\Sigma u\circ\theta_A^{-1}\circ\Sigma f=\Psi\Sigma u\circ f_\Sigma.
\]
\item \emph{Flows.} Let $S_\Psi$ be the autoequivalence of $\Mod\Tc$ given by $S_\Psi(M)=M\circ\Psi$, and $S=S_\Sigma$. Then $S_\Psi H(A)\cong H(\Psi^{-1}A)$
naturally, and $S$ and $S_\Psi$ commute up to the isomorphism induced by $\theta$. To a $\Psi$-pair $(A,f)$ we associate the $S_\Psi$-flow
$(H(A),H(\Psi^{-1}f))$, where $H(\Psi^{-1}f)\colon S_\Psi H(A)\cong H(\Psi^{-1}A)\to H(A)$.
\item \emph{The main example.} For $\Psi=\Sigma^k$ we have $\theta=(-1)^k\operatorname{id}$, the $\Psi$-morphisms are the morphisms of degree $k$, and
$f_\Sigma=(-1)^k\Sigma f$. Other examples are given in Example~\ref{ex:autoeq}.
\end{enumerate}}
\end{notation}

\nw{We have $L\circ S_\Psi=L$, since the additive function $\tilde\rho$ on $\modc\Tc$ is invariant under $S_\Psi$ and $L$ is determined by it
(Theorem~\ref{thm:A}). Hence the locally coherent category $\G=\Mod\Tc$, with the length function $L$ and with $\Th=S_\Psi$, satisfies the
hypotheses of Section~\ref{sec:flows}, and all results there apply. Since $S_\Psi$ is the restriction along the automorphism $\Psi$ of $\Tc$,
Proposition~\ref{prop:mitchell} identifies the $S_\Psi$-flows with the modules over the twisted polynomial category $\Tc[t;\Psi]$, and the
localization of flows with the Ore localization at $t$. If $\Tc$ is locally finite, then $\Mod\Tc$ is locally noetherian, and so is the category
of $S_\Psi$-flows, by Proposition~\ref{prop:flowsfinite}(2).}

\begin{lemma}\label{lem:H-flows}
\nw{\begin{enumerate}
\item For every $\Psi$-pair $(A,f)$, the flow $(H(A),H(\Psi^{-1}f))$ is locally $L$-finite.
\item If $u\colon(A,f)\to(B,g)$ is a morphism of $\Psi$-pairs, then $H(u)$ is a morphism of flows $(H(A),H(\Psi^{-1}f))\to(H(B),H(\Psi^{-1}g))$, i.e.\ the square
\[
\begin{tikzcd}[ampersand replacement=\&]
S_\Psi H(A) \arrow[r,"S_\Psi H(u)"] \arrow[d,"H(\Psi^{-1}f)"'] \& S_\Psi H(B) \arrow[d,"H(\Psi^{-1}g)"] \\
H(A) \arrow[r,"H(u)"'] \& H(B)
\end{tikzcd}
\]
commutes.
\item The flow associated to $(\Sigma A,f_\Sigma)$ is the conjugate by $S^{-1}$ of the flow associated to $(A,f)$, through the isomorphism induced by $\theta$.
\end{enumerate}}
\end{lemma}

\begin{proof}
\nw{(1) Local $L$-finiteness is Corollary~\ref{cor:rank}(4).

(2) Applying $\Psi^{-1}$ to
$g\circ u=\Psi u\circ f$ and then $H$, we get $H(\Psi^{-1}g)\circ S_\Psi H(u)=H(u)\circ H(\Psi^{-1}f)$.

(3) We have $H(\Sigma A)\cong S^{-1}H(A)$, and under this isomorphism and the one induced by $\theta$, $H(\Psi^{-1}f_\Sigma)=H(\Psi^{-1}\theta_A^{-1})\circ H(\Psi^{-1}\Sigma f)$
corresponds to $S^{-1}H(\Psi^{-1}f)$.}
\end{proof}

\nw{The examples of $\Psi$ that we have in mind are the following.}

\begin{example}\label{ex:autoeq}\label{rem:auto}\label{rem:periodic}
\nw{\begin{enumerate}
\item[(a)] If $\Tc$ is locally finite, the canonical rank function $\rho_\ell$ is the unique basic morphism-faithful one
\cite[Proposition 4.14]{CGMZ}. Every triangulated autoequivalence $\Psi$ of $\T$ restricts to one of $\Tc$, so $\rho_\ell\circ\Psi=\rho_\ell$. For instance, let
$\Lambda$ be a finite-dimensional algebra of finite global dimension and $\T=D(\Lambda)=D(\operatorname{Mod}\Lambda)$, so that $\Tc=\per\Lambda\simeq D^b(\modc\Lambda)$.
The derived Nakayama functor $\nu=-\otimes^{\mathbf L}_\Lambda D\Lambda$, with $D\Lambda=\Hom_\Bbbk(\Lambda,\Bbbk)$, maps tilting complexes to cotilting complexes, i.e.\ $K^b(\operatorname{proj}\Lambda)$
to $K^b(\operatorname{inj}\Lambda)$, and $D\Lambda=\nu(\Lambda)$ is always a cotilting module \cite[Chapter I, 4.6]{Happel}, \cite[Section 2]{Miyachi}. Since $\Lambda$ has
finite global dimension, $K^b(\operatorname{proj}\Lambda)=K^b(\operatorname{inj}\Lambda)=D^b(\modc\Lambda)$, so $D\Lambda$ is also a tilting module, and the bimodule $D\Lambda$ is a
two-sided tilting complex. Hence $\nu$ is a triangulated autoequivalence of $D(\Lambda)$, with inverse $\mathbf R\Hom_\Lambda(D\Lambda,-)$
\unv{\cite[Theorem 3.3]{RickardDF}}, which preserves the compact objects. Its restriction to $D^b(\modc\Lambda)$ is the Serre functor
\cite[Chapter I, 4.6]{Happel}, and $\nu\circ\Sigma^{-1}$ restricts to the Auslander--Reiten translation of $D^b(\modc\Lambda)$. Note that $\nu$ is a Serre
functor only on compact objects. On $D(\Lambda)$ it is just an autoequivalence extending it, which is all we need. If $\Lambda=\Bbbk Q$ for a
Dynkin quiver $Q$, then $\per\Lambda$ is locally finite, and $\rho_\ell$ is invariant under $\nu$ and $\nu\circ\Sigma^{-1}$. This extends verbatim to
Iwanaga--Gorenstein algebras $\Lambda$: then still $K^b(\operatorname{proj}\Lambda)=K^b(\operatorname{inj}\Lambda)$, so $D\Lambda$ is tilting and $\nu$ is an autoequivalence of $D(\Lambda)$
preserving $\per\Lambda$, on which it is a Serre functor \unv{\cite{HappelGor}}, although now $\per\Lambda\neq D^b(\modc\Lambda)$ in general. For a
general $\Lambda$, $D\Lambda$ is only cotilting, and $\nu$ does not preserve $\per\Lambda$.
\item[(b)] If $\T=D(R)$ and $\Psi$ is the restriction of scalars along an automorphism $\sigma$ of $R$, every rank function given by a morphism $R\to K$
to a simple artinian ring which is compatible with $\sigma$ is $\Psi$-invariant. Here $\Psi$-morphisms are $\sigma$-semilinear endomorphisms of complexes,
and the flows are those of Example~\ref{ex:skew}.
\item[(c)] If $\T=D_{\mathrm{qc}}(X)$ for a quasi-compact separated scheme $X$ and $\mathcal L$ is a line bundle, then $\Psi=-\otimes\mathcal L$ is a triangulated
autoequivalence, and $\Tc$ consists of the perfect complexes \cite[Theorem 3.1.1]{BondalVdB}. For a point $x\in X$ with residue field $k(x)$,
$\rho_x(C)=\dim_{k(x)}H^*\bigl(C\otimes^{\mathbf L}_{\mathcal O_X}k(x)\bigr)$ is a rank function on $\Tc$ (Proposition~\ref{prop:transferR}), and a trivialization
$\mathcal L\otimes k(x)\cong k(x)$ gives $\rho_x\circ\Psi=\rho_x$. A section $s\in\Gamma(X,\mathcal L)$ is a $\Psi$-morphism $\mathcal O_X\to\mathcal L$, and one checks as in
Example~\ref{ex:homological}(b) that $r(s)=1$ if $s(x)\neq0$, $r(s)=0$ if $s(x)=0$, and $e(s)=0$.
\item[(d)] The theory also applies to the $d$-periodic rank functions of \cite[Definition 2.6]{CL}, with values in $\R_{\ge0}[q^{\pm1}]$ or
$\R_{\ge0}[q]/(q^d-1)$, through their reduction $q=1$, which is a rank function in the above sense with the same kernel
\cite[Remarks 2.7 and 4.5]{CL}.
\end{enumerate}}
\end{example}

\subsection{Admissible invariants}\label{subsec:adm}

\nw{Invariants of flows give invariants of $\Psi$-morphisms. We single out those which behave well on triangles.}

\begin{definition}\label{def:admissible}
\nw{An \emph{admissible invariant} is a function $\lambda$ on $S_\Psi$-flows in $\Mod\Tc$, with values in $[0,\infty]$, invariant under isomorphism,
additive on short exact sequences of flows, invariant under the change of sign of the flow, and invariant under conjugation by $S$,
i.e.\ $\lambda(SM,S\ph)=\lambda(M,\ph)$, where $S\ph$ is made into an $S_\Psi$-flow through the isomorphism induced by $\theta$. For a $\Psi$-morphism
$f\colon A\to\Psi A$ we put
\[
\tilde\lambda(f)=\lambda\bigl(H(A),H(\Psi^{-1}f)\bigr).
\]}
\end{definition}

\begin{example}\label{ex:admissible}
\nw{The following are admissible invariants. They are additive by Proposition~\ref{prop:loc}(2) and the Addition Theorem~\ref{thm:AT},
and invariant under signs and under conjugation by $S$ since these do not change images of subobjects and $L\circ S=L$.
\begin{enumerate}
\item[(a)] The length $\lambda(M,\ph)=L(M)$. Then $\tilde\lambda(f)=\bar\rho(A)$ does not depend on $f$.
\item[(b)] The stable rank $\lambda=\hat r_L$, $\hat r_L(M,\ph)=L(M[\ph^{-1}])$, of Remark~\ref{def:stablerank}. We call $r(f)=\tilde\lambda(f)$ the
\emph{stable rank} of $f$. It is the rank of the telescope of $f$ (Subsection~\ref{subsec:stablerankmor}).
\item[(c)] The entropy $\lambda=\ent_L$. We call $e(f)=\tilde\lambda(f)=\ent_L(H(A),H(\Psi^{-1}f))$ the \emph{entropy} of $f$. It is described through
probes in Section~\ref{sec:general}, and $e(f)\le r(f)$ by Proposition~\ref{prop:entloc}.
\end{enumerate}
More generally, every $S_\Psi$-invariant length function $\mu$ on invertible $S_\Psi$-flows which is invariant under conjugation by $S$ gives the
admissible invariant $\lambda(M,\ph)=\mu(M[\ph^{-1}],\psi)$, by the exactness of localization.}
\end{example}

\subsection{Triangles}\label{subsec:trianglesadm}

\nw{We now show that admissible invariants are additive on triangles up to an error term. We use the $\Psi$-pairs and their morphisms
from Notation~\ref{not:psi}, and the fact that $H$ turns them into flows and morphisms of flows (Lemma~\ref{lem:H-flows}).}

\begin{definition}\label{def:rku}
\nw{Let $\lambda$ be an admissible invariant and $f\colon A\to\Psi A$ a $\Psi$-morphism.
\begin{enumerate}
\item If $u\colon X\to A$ is a morphism such that $\Img H(u)$ is invariant in $(H(A),H(\Psi^{-1}f))$, then $\lambda_u(f)$ denotes the value of $\lambda$ on
$\Img H(u)$ with the restricted flow, the value of $\lambda$ \emph{on the image of $u$}.
\item If $v\colon A\to Y$ is a morphism such that $\Ker H(v)$ is invariant, then $\lambda^v(f)$ denotes the value of $\lambda$ on $H(A)/\Ker H(v)\cong\Img H(v)$ with
the induced flow, the value \emph{on the coimage of $v$}.
\end{enumerate}
For $\lambda=\hat r_L$ and $\lambda=\ent_L$ we write $r_u(f)$, $r^v(f)$ and $e_u(f)$, $e^v(f)$.}
\end{definition}

\begin{lemma}\label{lem:kerim}\label{lem:rku}
\nw{Let $\lambda$ be an admissible invariant and $u\colon(A,f)\to(B,g)$ a morphism of $\Psi$-pairs.
\begin{enumerate}
\item $\Ker H(u)$ and $\Img H(u)$ are invariant, and $H(u)$ induces an isomorphism of flows from $H(A)/\Ker H(u)$ onto $\Img H(u)$. Hence
$\lambda^u(f)=\lambda_u(g)$.
\item $\lambda_u(g)\le\min\{\tilde\lambda(f),\tilde\lambda(g)\}$.
\item With $f_\Sigma$, $g_\Sigma$ as in Notation~\ref{not:psi}(3), $\pm\Sigma u\colon(\Sigma A,\pm f_\Sigma)\to(\Sigma B,\pm g_\Sigma)$ are morphisms
of $\Psi$-pairs, $\tilde\lambda(\pm f_\Sigma)=\tilde\lambda(f)$ and $\lambda_{\pm\Sigma u}(\pm g_\Sigma)=\lambda_u(g)$.
\end{enumerate}}
\end{lemma}

\begin{proof}
\nw{(1) Since $H(u)\circ H(\Psi^{-1}f)=H(\Psi^{-1}g)\circ S_\Psi H(u)$, the kernel and the image are invariant, and the canonical isomorphism
$H(A)/\Ker H(u)\to\Img H(u)$ commutes with the flows, as this holds after composing with $S_\Psi H(A)\to S_\Psi(H(A)/\Ker H(u))$.

(2) $\lambda$ is
additive, hence monotone on subflows and quotient flows.

(3) The morphisms of $\Psi$-pairs are given by Notation~\ref{not:psi}(3). By Lemma~\ref{lem:H-flows}(3) the flows of $(\Sigma A,f_\Sigma)$ and
$(\Sigma B,g_\Sigma)$ are the conjugates by $S^{-1}$ of those of $(A,f)$ and $(B,g)$, and $\Img H(\Sigma u)=S^{-1}\Img H(u)$. Signs do not change images.
Conclude by the invariance of $\lambda$ under conjugation by $S$.}
\end{proof}

\begin{notation}\label{not:rfuv}\label{not:euv}
\nw{Let $A'\xrightarrow{u}A\xrightarrow{v}A''\xrightarrow{w}\Sigma A'$ be a triangle and $f\colon A\to\Psi A$ a $\Psi$-morphism with $\Psi v\circ f\circ u=0$. Then
$H(v)\circ H(\Psi^{-1}f)\circ S_\Psi H(u)=0$, so $H(\Psi^{-1}f)(S_\Psi\Img H(u))\le\Ker H(v)=\Img H(u)$, by the exactness of $H(A')\to H(A)\to H(A'')$. Thus
$\Img H(u)=\Ker H(v)$ is invariant, and $\lambda_u(f)$, $\lambda^v(f)$ are defined. Moreover $f$ can be completed to a morphism $\mathbf f=(f',f,f'')$ from the
triangle to its image under $\Psi$, i.e.\ there are $f'$ and $f''$ such that the diagram}
\[
\begin{tikzcd}[ampersand replacement=\&]
A' \arrow[r,"u"] \arrow[d,"f'"'] \& A \arrow[r,"v"] \arrow[d,"f"] \& A'' \arrow[r,"w"] \arrow[d,"f''"] \& \Sigma A' \arrow[d,"\Sigma f'"]\\
\Psi A' \arrow[r,"\Psi u"'] \& \Psi A \arrow[r,"\Psi v"'] \& \Psi A'' \arrow[r,"\theta_{A'}\Psi w"'] \& \Sigma\Psi A'
\end{tikzcd}
\]
\nw{commutes. Indeed, $\Psi u$ is a weak kernel of $\Psi v$, so $f\circ u=\Psi u\circ f'$ for some $f'$, and $f''$ exists by (TR3), since the bottom row is the
image of the triangle under $\Psi$, hence a triangle by Notation~\ref{not:psi}(1). As $\theta_{A'}$ is an isomorphism and $f'_\Sigma=\theta_{A'}^{-1}\circ\Sigma f'$
(Notation~\ref{not:psi}(3)), the commutativity of the right-hand square is equivalent to $\Psi w\circ f''=f'_\Sigma\circ w$. Hence $u\colon(A',f')\to(A,f)$,
$v\colon(A,f)\to(A'',f'')$ and $w\colon(A'',f'')\to(\Sigma A',f'_\Sigma)$ are morphisms of $\Psi$-pairs, and $\lambda^w(f'')=\lambda_w(f'_\Sigma)$ by Lemma~\ref{lem:kerim}(1). We denote this common value by $\lambda_w(\mathbf f)$.}
\end{notation}

\begin{theorem}\label{thm:triR}\label{thm:tri}
Let $A'\xrightarrow{u}A\xrightarrow{v}A''\xrightarrow{w}\Sigma A'$ be a triangle, $f\colon A\to\Psi A$ a $\Psi$-morphism with $\Psi v\circ f\circ u=0$, and $\mathbf f=(f',f,f'')$ a
completion of $f$ to a morphism of triangles. With Notation~\ref{not:rfuv}, for every admissible invariant $\lambda$:
\begin{enumerate}
\item $\tilde\lambda(f)=\lambda_u(f)+\lambda^v(f)$,
\item $\lambda_u(f)=\lambda^u(f')$ and $\lambda^v(f)=\lambda_v(f'')$,
\item $\tilde\lambda(f')=\lambda_u(f)+\lambda_w(\mathbf f)$ and $\tilde\lambda(f'')=\lambda^v(f)+\lambda_w(\mathbf f)$,
\item $\tilde\lambda(f)+2\,\lambda_w(\mathbf f)=\tilde\lambda(f')+\tilde\lambda(f'')$, so that, if these values are finite, $\tilde\lambda(f)=\tilde\lambda(f')+\tilde\lambda(f'')-2\,\lambda_w(\mathbf f)$.
\end{enumerate}
\end{theorem}

\begin{proof}
\nw{By Lemma~\ref{lem:H-flows}, $H$ applied to the triangle gives an exact sequence of $S_\Psi$-flows
\[
H(\Sigma^{-1}A'')\xrightarrow{H(\Sigma^{-1}w)}H(A')\xrightarrow{H(u)}H(A)\xrightarrow{H(v)}H(A'')\xrightarrow{H(w)}H(\Sigma A'),
\]
the flows on the last term being induced by $f'_\Sigma$ and on the first by the corresponding conjugate of $f''$. By
Lemma~\ref{prop:fiveterm}, applied to $\lambda$, the value of $\lambda$ on each of the three middle terms is the sum of its values on the images of
the incoming and of the outgoing morphism. For $H(A)$ this gives $\tilde\lambda(f)=\lambda_u(f)+\lambda_v(f'')$, for $H(A'')$ it gives $\tilde\lambda(f'')=\lambda_v(f'')+\lambda_w(f'_\Sigma)$,
and for $H(A')$ it gives $\tilde\lambda(f')=\lambda_{\Sigma^{-1}w}(f')+\lambda_u(f)$. By Lemma~\ref{lem:kerim}(1), applied to $u$ and $v$, $\lambda_u(f)=\lambda^u(f')$ and
$\lambda_v(f'')=\lambda^v(f)$, which gives (1) and (2). Moreover $\lambda_w(f'_\Sigma)=\lambda_w(\mathbf f)$, and $\lambda_{\Sigma^{-1}w}(f')=\lambda_w(f'_\Sigma)$ by Lemma~\ref{lem:kerim}(3), since
$\Img H(\Sigma^{-1}w)$ corresponds to $\Img H(w)$ under the conjugation by $S$. This gives (3), and (4) follows by adding the two
formulas of (3) and using (1). It is an equality in $[0,\infty]$, which needs no subtraction.}
\end{proof}

\begin{remark}\label{rem:completion}
\nw{The values $\lambda_u(f)$ and $\lambda^v(f)$ only depend on $f$, while $\lambda_w(\mathbf f)$ depends on the completion $\mathbf f$, through $f''$ or, equivalently,
through $f'$. The completion is not unique, and $\tilde\lambda(f')$, $\tilde\lambda(f'')$ and $\lambda_w(\mathbf f)$ may depend on it, but, when these values are finite,
the combination $\tilde\lambda(f')+\tilde\lambda(f'')-2\lambda_w(\mathbf f)=\tilde\lambda(f)$ does not. The commutativity of the third square does not follow from that of
the first two: for the triangle $0\to0\to\Sigma A'\xrightarrow{\mathrm{id}}\Sigma A'$, the first two squares commute for all $f'$ and $f''$. For $\lambda=L$ and the
identities, the theorem is the rank-nullity formula of Proposition~\ref{prop:barrho}(2). The factor $2$ in the error term comes from the fact that in the five-term exact sequence of Lemma~\ref{prop:fiveterm}
obtained from a triangle, the two outer images are related by the suspension.}
\end{remark}

\begin{corollary}\label{cor:triR}
\nw{Let $A'\xrightarrow{u}A\xrightarrow{v}A''\xrightarrow{w}\Sigma A'$ be a triangle, $f\colon A\to\Psi A$ a $\Psi$-morphism with $\Psi v\circ f\circ u=0$, and $\lambda$ an
admissible invariant.
\begin{enumerate}
\item For all $f'$, $f''$ such that $u\colon(A',f')\to(A,f)$ and $v\colon(A,f)\to(A'',f'')$ are morphisms of $\Psi$-pairs, $\lambda^u(f')=\lambda_u(f)$, $\lambda_v(f'')=\lambda^v(f)$
and $\tilde\lambda(f)\le\tilde\lambda(f')+\tilde\lambda(f'')$.
\item If $\mathbf f$ is a morphism of triangles as in Notation~\ref{not:rfuv}, then $\tilde\lambda(f)=\tilde\lambda(f')+\tilde\lambda(f'')$ whenever $\lambda_w(\mathbf f)=0$, for
instance if $w$ is a phantom map. In particular $\tilde\lambda(f\oplus g)=\tilde\lambda(f)+\tilde\lambda(g)$. Moreover $\tilde\lambda(f')$, $\tilde\lambda(f)$, $\tilde\lambda(f'')$ satisfy the
triangle inequalities, and if $\tilde\lambda(f')=0$ then $\tilde\lambda(f)=\tilde\lambda(f'')$.
\end{enumerate}}
\end{corollary}

\begin{proof}
\nw{(1) follows from Lemma~\ref{lem:kerim}(1),(2) and Theorem~\ref{thm:tri}(1).

(2) If $w$ is phantom, then $H(w)=0$ and $\lambda_w(\mathbf f)=0$. The
three values are of the form $a+b$, $b+c$, $c+a$ by Theorem~\ref{thm:tri}(1)--(3), and we argue as in Remark~\ref{rem:errorterm}(2).}
\end{proof}

\subsection{The stable rank}\label{subsec:stablerankmor}

\nw{The simplest non-trivial admissible invariant is the stable rank. Let $f\colon A\to\Psi A$ be a $\Psi$-morphism and put $\Th=S_\Psi$ and
$\ph=H(\Psi^{-1}f)$. Put $f^{(0)}=\mathrm{id}_A$ and $f^{(i)}=\Psi^{i-1}f\circ\dots\circ\Psi f\circ f\colon A\to\Psi^iA$. The \emph{telescope} of $f$ is
\[
A[f^{-1}]=\hocolim\bigl(A\xrightarrow{f}\Psi A\xrightarrow{\Psi f}\Psi^2A\to\cdots\bigr),
\]
with structure map $\iota\colon A\to A[f^{-1}]$. For a probe $\alpha$ of $A$ put $r(\alpha,f)=\lim_n\rho(f^{(n)}\alpha)$.}

\begin{theorem}\label{thm:telescope}
\nw{Let $f\colon A\to\Psi A$ be a $\Psi$-morphism.
\begin{enumerate}
\item $H(A[f^{-1}])\cong H(A)[\ph^{-1}]$, with $H(\iota)$ the canonical morphism, and $r(f)=\bar\rho\bigl(A[f^{-1}]\bigr)$.
\item For every probe $\alpha$ with $N=\Img H(\alpha)$, the sequence $\rho(f^{(n)}\alpha)=L(\ph^n_\Th N)$ is non-increasing, and $r(\alpha,f)=r_L(\ph,N)=\rho(\iota\alpha)$.
\item $r(f)=\sup_\alpha r(\alpha,f)=L(\Img H(\iota))$, the supremum being over all probes of $A$.
\item If $r(f)<\infty$, then $L(\operatorname{Coker}H(\iota))=0$.
\end{enumerate}}
\end{theorem}

\begin{proof}
\nw{(1) We have $H(\Psi^iA)\cong\Th^{-i}H(A)$ and $H(\Psi^if)=\Th^{-i-1}(\ph)$ under these isomorphisms, so $H(A[f^{-1}])=H(A)[\ph^{-1}]$ by (H6). Hence
$r(f)=\hat r_L(H(A),\ph)=L(H(A[f^{-1}]))=\bar\rho(A[f^{-1}])$.

(2) Since $H(\Psi^{-n}f^{(n)})=\ph^{(n)}$, the image of $H(\Psi^{-n}(f^{(n)}\alpha))$ is $\ph^n_\Th N$, so $\rho(f^{(n)}\alpha)=L(\ph^n_\Th N)$ by
Proposition~\ref{prop:ident} and $L\circ\Th=L$. It is non-increasing by (F2), and its limit is $L(\iota N)=L(\Img H(\iota\alpha))=\rho(\iota\alpha)$ by
Remark~\ref{def:stablerank}.

(3) Every finitely generated subobject of $H(A)$ is the image of some $H(\alpha)$, so this follows from (2) and Remark~\ref{def:stablerank}.

(4) Let $I_n$ be the image of $H(\Psi^nA)\to H(A[f^{-1}])$. Then $I_n\cong\Th^{-n}I_0$, so $L(I_n)=L(I_0)=r(f)$, and $H(A[f^{-1}])=\bigcup_nI_n$. As
$L(I_0)<\infty$, we get $L(I_n/I_0)=0$ for all $n$, and $L(\operatorname{Coker}H(\iota))=\sup_nL(I_n/I_0)=0$.}
\end{proof}

\nw{For an isomorphism $f$ the telescope is isomorphic to $A$, so $r(f)=\bar\rho(A)$. In particular the rank of an object is the stable
rank of its identity, for $\Psi=\mathrm{id}$. By Theorem~\ref{thm:tri}, applied to $\lambda=\hat r_L$, the stable rank is additive on triangles
up to an error term, $r(f)+2\,r_w(\mathbf f)=r(f')+r(f'')$, and $r(f)=r_u(f)+r^v(f)$. If $\T=D(K)$ for a field $K$, $\Psi=\mathrm{id}$ and $\rho$ is the
total dimension of cohomology, then $r(f)$ is the dimension of the localization of the $K[x]$-module $H^*(A)$ at $x$, where $x$ acts by
$H^*(f)$. If $H^*(A)$ is finite-dimensional, it is the number of non-zero eigenvalues of $H^*(f)$, counted with multiplicity. Further
examples are given in Section~\ref{sec:examples}.}

\section{The entropy of a morphism}\label{sec:general}\label{sec:stable}

\nw{Let $\Psi$ be as in Section~\ref{sec:admissible}. We describe the entropy of a $\Psi$-morphism $f\colon A\to\Psi A$ directly in the
triangulated category, through probes and their trajectories, and derive its properties.}

\subsection{Definitions}

We now define the main invariants. A $\Psi$-morphism $f\colon A\to\Psi A$ is iterated by applying $\Psi$. The
trajectory of a probe $\alpha$ is the morphism collecting the iterates of $\alpha$, and its rank plays the role of
$L(T_n)$.

Fix a $\Psi$-morphism $f\colon A\to\Psi A$ in $\T$. Put $f^{(0)}=\mathrm{id}_A$ and
\[
f^{(i)}=\Psi^{i-1}f\circ\dots\circ\Psi f\circ f\colon A\to\Psi^{i}A .
\]
Signs play no role below, since only images of morphisms are used.

\begin{definition}\label{def:ek}
For a probe $\alpha\colon C\to A$ and $n\ge1$ let
\[
[\alpha,f]_n=\bigl(\Psi^{-i}(f^{(i)}\alpha)\bigr)_{0\le i<n}\colon\ \bigoplus_{i<n}\Psi^{-i}C\to A .
\]
The \emph{trajectory} of $\alpha$ is $[\alpha,f]_n$, and we put
\[
e(\alpha,f)=\lim_n\frac{\rho[\alpha,f]_n}{n}.
\]
By Theorem~\ref{thm:translate}, this limit exists and $e(f)=\sup_\alpha e(\alpha,f)$, the supremum being over all probes of $A$. For $\Psi=\Sigma^k$ the
degree $k$ is determined by $f$, so it is not recorded in the notation.
\end{definition}

Up to the shift $\Psi^{n-1}$, $[\alpha,f]_n$ is the morphism into $\Psi^{n-1}A$ given by
\[
\bigl(\Psi^{n-1}\alpha,\ \Psi^{n-2}(f\alpha),\ \dots,\ f^{(n-1)}\alpha\bigr),
\]
which can be built inductively: $[\alpha,f]_{n+1}$ is induced by $\Psi[\alpha,f]_n$ and $f^{(n)}\alpha$.
For $\Psi=\mathrm{id}$ it is $(\alpha,f\alpha,\dots,f^{n-1}\alpha)\colon C^n\to A$.

\begin{theorem}\label{thm:translate}
Let $f\colon A\to\Psi A$, $M=H(A)$, $\Th=S_\Psi$ and $\ph=H(\Psi^{-1}f)\colon\Th M\to M$. Then $(M,\ph)$ is a
locally $L$-finite $\Th$-flow, and for every probe $\alpha$ of $A$ with $N=\Img H(\alpha)$ the following are true:
\begin{enumerate}
\item $\rho[\alpha,f]_n=L\bigl(T_n(\ph,N)\bigr)$,
\item the limit in Definition~\ref{def:ek} exists and $e(\alpha,f)=\ent_L(\ph,N)$,
\item $e(f)=\ent^{S_\Psi}_L\bigl(H(A),H(\Psi^{-1}f)\bigr)=\sup_\alpha e(\alpha,f)$.
\end{enumerate}
\end{theorem}

\begin{proof}
We have the equalities \[H(\Psi^{-i}f^{(i)})=\ph^{(i)} \text{ and } H(\Psi^{-i}\alpha)=\Th^iH(\alpha),\] hence
\[\Img H(\Psi^{-i}(f^{(i)}\alpha))=\ph^{(i)}(\Th^iN)=\ph_\Th^iN \text{ and } \Img H[\alpha,f]_n=T_n(\ph,N).\] Apply
Proposition~\ref{prop:ident}, Corollary~\ref{cor:rank}(1),(4) and Lemma~\ref{lem:mono}.

The statement (3) holds because
every finitely generated subobject of $H(A)$ is the image of a morphism $H(\alpha)$ where $\alpha$ is a probe of $A$.
\end{proof}

\begin{remark}
In particular $e(f)$ only depends on the flow $(H(A),H(\Psi^{-1}f))$, and all results of
Section~\ref{sec:flows} apply.
\end{remark}

\begin{remark}\label{prop:linear}
\nw{The entropy and the stable rank are linear in the rank function. If $(\rho_j)_{j\in J}$ are rank functions on $\Tc$ and $c_j\ge0$ are such that
for every $C\in\Tc$ only finitely many $c_j\rho_j(C)$ are non-zero, then $\rho=\sum_jc_j\rho_j$ is a rank function, and
$e^\rho(f)=\sum_jc_j\,e^{\rho_j}(f)$ and $r^\rho(f)=\sum_jc_j\,r^{\rho_j}(f)$ for every $f\colon A\to\Psi A$. This follows from
Theorem~\ref{thm:CGMZ}, Lemma~\ref{lem:sums}, Remark~\ref{prop:sumsent} and Theorem~\ref{thm:translate}, and we leave the details to the reader.}
\end{remark}

\subsection{General properties}
We now translate the results of Section~\ref{sec:flows} into statements about $f$ and probes, and add those which
are specific to the triangulated setting (cones, phantom maps, homotopy colimits).

\emph{Notation.} Throughout the section we fix a $\Psi$-morphism $f\colon A\to\Psi A$ and a probe $\alpha\colon C\to A$. As
in Theorem~\ref{thm:translate} we put
\begin{align*}
&M=H(A),\qquad\Th=S_\Psi,\qquad\ph=H(\Psi^{-1}f)\colon\Th M\to M,\\
&N=\Img H(\alpha),\qquad T_n=T_n(\ph,N).
\end{align*}
For $n\ge1$ let $P_n=\bigoplus_{i<n}\Psi^{-i}C$, which is compact, and complete $[\alpha,f]_n$ to a triangle
\[
P_n\xrightarrow{[\alpha,f]_n}A\xrightarrow{\beta_n}Y_n\longrightarrow\Sigma P_n .
\]
We recall the dictionary of Theorem~\ref{thm:translate} and its proof:
\begin{enumerate}
\item[(D1)] $T_n=\Img H([\alpha,f]_n)$ and $\ph_\Th^nN=\Img H(\Psi^{-n}(f^{(n)}\alpha))$,
\item[(D2)] $\rho[\alpha,f]_n=L(T_n)$ and $\rho(f^{(n)}\alpha)=L(\ph_\Th^nN)$,
\item[(D3)] $\Ker H(\beta_n)=T_n$, since $H$ is cohomological, so $H(\beta_n)$ induces a monomorphism $M/T_n\hookrightarrow H(Y_n)$.
\end{enumerate}
By (D3), for every subobject $P\le M$ the image $H(\beta_n)(P)$ is isomorphic to $(P+T_n)/T_n$.

\nw{The entropy is the limit of the increments of the ranks of the trajectories.}

\begin{proposition}\label{prop:increments}
Put $d_n=\rho[\alpha,f]_{n+1}-\rho[\alpha,f]_n$. Then
\[
d_n=\rho\bigl(\beta_n\circ\Psi^{-n}(f^{(n)}\alpha)\bigr)=\rho\bigl(\Psi \beta_n\circ f\circ[\alpha,f]_n\bigr),
\]
the sequence $(d_n)$ is non-increasing, $d_n\le\rho(f^{(n)}\alpha)\le\rho(\alpha)$, and
$e(\alpha,f)=\lim d_n=\inf d_n$. Consequently
\[
0\le e(\alpha,f)\le r(\alpha,f)\le\rho(\alpha)\le\rho(C).
\]
\end{proposition}

\begin{proof}
By (D2) and additivity of $L$, $d_n=L(T_{n+1})-L(T_n)=L(T_{n+1}/T_n)$. The two morphisms in the statement are obtained by
composing $\beta_n$ with $\Psi^{-n}(f^{(n)}\alpha)$, respectively $\Psi \beta_n$ with $f\circ[\alpha,f]_n$:
\[
\begin{tikzcd}[column sep=large]
\Psi^{-n}C\arrow[dr,"\Psi^{-n}(f^{(n)}\alpha)"] & & & \\
P_n\arrow[r,"{[\alpha,f]_n}"] & A\arrow[r,"\beta_n"]\arrow[d,"f"] & Y_n\arrow[r] & \Sigma P_n\\
& \Psi A\arrow[r,"\Psi \beta_n"] & \Psi Y_n &
\end{tikzcd}
\]
Applying $H$ to the first one we obtain
\[
\begin{tikzcd}
\ph_\Th^nN\arrow[r,hook]\arrow[dr,two heads] & M\arrow[r,two heads] & M/T_n\arrow[r,hook] & H(Y_n),\\
& T_{n+1}/T_n\arrow[ur,hook] & &
\end{tikzcd}
\]
and applying $H\circ\Psi^{-1}$ to the second one (which does not change ranks) we obtain
\[
\begin{tikzcd}
\Th T_n\arrow[r,"\ph"]\arrow[dr,two heads] & M\arrow[r,two heads] & M/T_n\arrow[r,hook] & H(Y_n).\\
& T_{n+1}/T_n\arrow[ur,hook] & &
\end{tikzcd}
\]
By (D1), \[\im H(\beta_n\circ\Psi^{-n}(f^{(n)}\alpha))=H(\beta_n)(\ph_\Th^nN)\cong(\ph_\Th^nN+T_n)/T_n,\] and
\begin{align*}\im H\bigl(\Psi^{-1}(\Psi \beta_n\circ f\circ[\alpha,f]_n)\bigr)& =H(\beta_n)\circ\ph\circ\Th H([\alpha,f]_n)\\ &=H(\beta_n)(\ph_\Th T_n)\cong(\ph_\Th T_n+T_n)/T_n.\end{align*} By (F3) both quotients equal $T_{n+1}/T_n$, so both ranks equal $d_n$, by
Proposition~\ref{prop:ident}. The remaining assertions are Lemma~\ref{lem:mono} and (D2), together with
$\rho(f^{(n)}\alpha)\le\rho(\alpha)\le\rho(C)$ (Corollary~\ref{cor:rank}(1),(4)).
\end{proof}

\begin{definition}\label{def:invariant}
Let $U\xrightarrow{\gamma}A\xrightarrow{\beta}Y\to\Sigma U$ be a triangle. The morphism $\gamma$ is \emph{$f$-invariant} if
$\Psi \beta\circ f\circ\gamma=0$. Since $\Hom(U,-)$ takes triangles to exact sequences, this holds if and only if $f\gamma$ factors through
$\Psi \gamma$, i.e.\ if there is a (dashed) morphism $h$ making the left square commute:
\[
\begin{tikzcd}
U\arrow[r,"\gamma"]\arrow[d,dashed,"h"] & A\arrow[r,"\beta"]\arrow[d,"f"] & Y\arrow[r] & \Sigma U\\
\Psi U\arrow[r,"\Psi \gamma"] & \Psi A\arrow[r,"\Psi \beta"] & \Psi Y\arrow[r] & \Sigma\Psi U
\end{tikzcd}
\]
(By the axioms of triangulated categories, $h$ then extends to a morphism of triangles.)
\end{definition}

\begin{lemma}\label{lem:invariant}
Let $\gamma\colon U\to A$ be as in Definition~\ref{def:invariant} and $V=\Img H(\gamma)\le M$. If $\gamma$ is $f$-invariant, then
$V$ is an invariant subobject of the flow $(M,\ph)$. The converse holds if $U$ is compact.
\end{lemma}

\begin{proof}
Since $H$ is cohomological, $\Ker H(\beta)=V$. We have
$H\bigl(\Psi^{-1}(\Psi \beta\circ f\circ\gamma)\bigr)=H(\beta)\circ\ph\circ\Th H(\gamma)$, whose image is $H(\beta)(\ph_\Th V)$. So
$H(\Psi \beta\circ f\circ\gamma)=0$ if and only if $\ph_\Th V\le\Ker H(\beta)=V$, i.e.\ if and only if $V$ is invariant. If $\gamma$ is
$f$-invariant this holds. Conversely, if $U$ is compact, a morphism $U\to\Psi Y$ is zero as soon as its image under $H$ is
zero, by (H5).
\end{proof}

\begin{corollary}
In particular, $[\alpha,f]_m$ is $f$-invariant if and only if $T_m$ is invariant, i.e.\ $T_{m+1}=T_m$.
\end{corollary}

\nw{We next characterize the vanishing of the entropy.}

\begin{proposition}\label{prop:zero}
In the above notation, the following are true.
\begin{enumerate}
\item $e(\alpha,f)=0$ if and only if for every $\varepsilon>0$ there is $m$ with
$\rho\bigl(\Psi \beta_m\circ f\circ[\alpha,f]_m\bigr)<\varepsilon$.
\item If $\rho$ is discrete, then $d_n=e(\alpha,f)$ for $n\gg0$. In particular $e(\alpha,f)=0$ if and
only if $\rho\bigl(\Psi \beta_m\circ f\circ [\alpha,f]_m\bigr)=0$ for some $m$, and then
$\rho[\alpha,f]_n=\rho[\alpha,f]_m$ for $n\ge m$.
\item If $\rho$ is discrete and morphism-faithful, then $e(\alpha,f)=0$ if and only if $[\alpha,f]_m$
is $f$-invariant for some $m$.
\end{enumerate}
\end{proposition}

\begin{proof}
(1) By Proposition~\ref{prop:increments}, $e(\alpha,f)=\inf_md_m$ with $d_m=\rho(\Psi \beta_m\circ f\circ[\alpha,f]_m)$, and an
infimum of non-negative numbers is $0$ if and only if they take arbitrarily small values.

For (2) and (3) we check the hypotheses of Proposition~\ref{prop:discrete} for the flow $(M,\ph)$ and $N=\Img H(\alpha)$.
Every quotient $Q$ of $N$ is a quotient of $H(C)$. By Lemma~\ref{lem:quotients}(1), $L(Q)\in V(C)$, so $V(N)\subseteq V(C)$ is
finite.

(2) By Proposition~\ref{prop:discrete}, $d_n=e(\alpha,f)$ for $n\gg0$. Hence $e(\alpha,f)=0$ if and only if $d_m=0$ for some
$m$, and then $d_n\le d_m=0$ for $n\ge m$ since $(d_n)$ is non-increasing, i.e.\ $\rho[\alpha,f]_n=\rho[\alpha,f]_m$.

(3) By Lemma~\ref{lem:quotients}(2), $L(Q)=0$ implies $Q=0$ for quotients $Q$ of $N$. By Proposition~\ref{prop:discrete},
$e(\alpha,f)=0$ if and only if $T_m$ is invariant for some $m$, and by Lemma~\ref{lem:invariant} (with $U=P_m$ compact) this
means that $[\alpha,f]_m$ is $f$-invariant.
\end{proof}

\nw{For discrete rank functions the values of the invariants are controlled by the value sets of $\rho$.}

\begin{corollary}\label{prop:values}
\unv{Let $\rho$ be discrete, $f\colon A\to\Psi A$ and $\alpha\colon C\to A$ a probe. There is $n_0$ such that for $n\ge n_0$
\[
e(\alpha,f)=\rho[\alpha,f]_{n+1}-\rho[\alpha,f]_n\in V(C),\qquad r(\alpha,f)=\rho(f^{(n)}\alpha)\in V(C).
\]
In particular, if $\rho$ is integral, then $e(f),r(f)\in\N\cup\{\infty\}$.}
\end{corollary}

\begin{proof}
\unv{If $\gamma$ is a probe with source $C$, then $\rho(\gamma)\in V(C)$, being the infimum of a non-empty subset of the finite set
$V(C)$ (Definition~\ref{def:extrank}), and $V(\Sigma^mC)=V(C)$ by (M1). By Proposition~\ref{prop:increments} and
Corollary~\ref{cor:rank}(1), the sequences $d_n=\rho[\alpha,f]_{n+1}-\rho[\alpha,f]_n=\rho\bigl(\beta_n\circ\Psi^{-n}(f^{(n)}\alpha)\bigr)$ and
$\rho(f^{(n)}\alpha)$ are non-increasing, and they consist of ranks of probes with source $\Psi^{-n}C$, respectively $C$. Hence
they take values in the finite set $V(C)$, so they are eventually constant, equal to their limits $e(\alpha,f)$ and
$r(\alpha,f)$.}
\end{proof}

\begin{remark}\label{rem:zero-nondiscrete}
In the non-discrete case, part (1) cannot be strengthened to the existence of an $f$-invariant
$[\alpha,f]_m$ modulo $\Ker\rho$: already for modules, \cite[Example 4.5]{SV} gives, over a non-discrete
archimedean valuation domain, an endomorphism of entropy zero with a cyclic trajectory of infinite length,
so that no partial trajectory is invariant up to length zero. In the discrete case the trajectories of
entropy zero stabilize, as in part (2) and \cite[Proposition 1.10]{SZ}.
\end{remark}

\nw{We collect some elementary properties of the entropy.}

\begin{proposition}\label{prop:basic}
\begin{enumerate}
\item \emph{(Phantoms)} If $f-f'$ is a phantom map, then $e(f)=e(f')$ and $r(f)=r(f')$.
\item \emph{(Conjugation, shift)} $e(\Psi g\circ f\circ g^{-1})=e(f)$ for an isomorphism
$g\colon A\to A_1$, and $e(\theta_A^{-1}\Sigma f)=e(f)$. Similarly for $r$.
\item \emph{(Vanishing)} If $L(H(A))<\infty$, e.g.\ $A$ compact, then $e(f)=0$. If for every compact
$C$ there is $n_C$ with $\Hom(C,\Psi^{n}A)=0$ for $n\ge n_C$, then $e(f)=r(f)=0$.
\item \emph{(Logarithmic law)} $e(f^{(m)})=m\,e(f)$ for $m\ge1$.
\item \emph{(Dependence on the probe)}
$|e(\alpha,f)-e(\alpha',f)|\le\rho(g\alpha')+\rho(g'\alpha)$ for probes $\alpha,\alpha'$ with cone
maps $g,g'$, and $e((\alpha,\alpha'),f)\le e(\alpha,f)+e(\alpha',f)$.
\item \emph{(Bernoulli)} Let $C\in\Tc$, $A=\bigoplus_{i\ge0}\Psi^{-i}C$, and let
$f\colon A\to\Psi A$ be $\Psi$ of the inclusion $\Psi^{-1}A=\bigoplus_{i\ge1}\Psi^{-i}C\to A$.
Then $e(f)=\rho(C)$.
\item \emph{(Homotopy colimits)} Let $A=\hocolim A_i$ along a sequence $x_i\colon A_i\to A_{i+1}$, with structure maps
$\mu_i$, and let $f_i\colon A_i\to\Psi A_i$ satisfy $f_{i+1}x_i=\Psi x_i\,f_i$. Then there is $f\colon A\to\Psi A$ with
$f\mu_i=\Psi\mu_i\,f_i$ for all $i$, unique up to a phantom map, and $e(f)\le\liminf_ie(f_i)$, with
$e(f)=\sup_ie(f_i)$ if every $H(\mu_i)$ is a monomorphism.
\end{enumerate}
\end{proposition}

\begin{proof}
(1), (2): $H(f)=H(f')$, respectively the flows are isomorphic (for $\Sigma f$, apply $S^{-1}$).

(3) Proposition~\ref{prop:first}(2). In the second case $f^{(n)}\alpha=0$ for $n\ge n_C$.

(4) Proposition~\ref{prop:first}(4), since $H(\Psi^{-m}f^{(m)})=\ph^{(m)}$.

(5) Lemma~\ref{lem:basic}(1),(2) applied to $N$, $N'$ and $N+N'$, with Corollary~\ref{cor:rank}(3).

(6) Proposition~\ref{prop:bernoulli} with $N_0=H(C)$.

(7) \unv{Write $\sigma\colon\bigoplus_iA_i\to\bigoplus_iA_i$ for the morphism with components $x_i$. By the compatibility,
$\bigoplus_if_i$ (followed by the identification $\bigoplus_i\Psi A_i=\Psi \bigoplus_iA_i$) commutes with $1-\sigma$, so the
axiom (TR3) gives a morphism $f$ between the triangles defining $A$ and $\Psi A=\hocolim\Psi A_i$:
\[
\begin{tikzcd}[column sep=large,ampersand replacement=\&]
\bigoplus_iA_i \arrow[r,"1-\sigma"] \arrow[d,"\bigoplus_if_i"'] \& \bigoplus_iA_i \arrow[r,"(\mu_i)_i"] \arrow[d,"\bigoplus_if_i"'] \&
A \arrow[r,"w"] \arrow[d,dashed,"f"] \& \Sigma\bigoplus_iA_i \arrow[d,"\Sigma\bigoplus_if_i"] \\
\bigoplus_i\Psi A_i \arrow[r,"1-\Psi \sigma"] \& \bigoplus_i\Psi A_i \arrow[r,"(\Psi\mu_i)_i"] \&
\Psi A \arrow[r,"\Psi w"] \& \Psi\Sigma\bigoplus_iA_i
\end{tikzcd}
\]
The middle square says $f\mu_i=\Psi\mu_if_i$. The rows are pure triangles: $H(1-\sigma)$ is a monomorphism, so $H(w)=0$.
If $f'$ is another such morphism, then $f-f'$ vanishes on $(\mu_i)_i$, hence factors through the phantom map $w$, and is
phantom. By Lemma~\ref{lem:H-flows}(2) the $H(x_i)$ are morphisms of flows, and by (H6) the colimit of the directed system of
flows $(H(A_i),H(\Psi^{-1}f_i))$ is $H(A)$ with the flow $H(\Psi^{-1}f)$: both morphisms $S_\Psi H(A)\to H(A)$ agree on every
$S_\Psi H(\mu_i)$, and $S_\Psi H(A)=\varinjlim S_\Psi H(A_i)$. Now apply Proposition~\ref{prop:first}(5). If the $H(\mu_i)$ are
monomorphisms, $H(A)$ is the directed union of the invariant subobjects $\Img H(\mu_i)\cong H(A_i)$.}
\end{proof}

\subsection{Entropy and telescopes}\label{subsec:telescopes}

\begin{proposition}\label{prop:telescopeB}
\nw{Let $f\colon A\to\Psi A$, with telescope $A[f^{-1}]$ and structure maps $\mu_i\colon\Psi^{i}A\to A[f^{-1}]$. There is an isomorphism
$\tilde f\colon A[f^{-1}]\to\Psi A[f^{-1}]$ with $\tilde f\mu_i=\Psi\mu_i\circ\Psi^{i}f$ for all $i$, unique up to a phantom map, and
\[
e(f)=e(\tilde f),\qquad r(f)=\bar\rho\bigl(A[f^{-1}]\bigr).
\]
In particular $e(f)=0$ if $\bar\rho(A[f^{-1}])<\infty$.}
\end{proposition}

\begin{proof}
\nw{Apply Proposition~\ref{prop:basic}(7) to the sequence $x_i=\Psi^{i}f\colon\Psi^{i}A\to\Psi^{i+1}A$ and to $f_i=\Psi^{i}f$. The compatibility
$f_{i+1}x_i=\Psi x_i\,f_i$ is clear. With $\ph=H(\Psi^{-1}f)$, we have $H(A[f^{-1}])=H(A)[\ph^{-1}]$ by (H6), and $H(\Psi^{-1}\tilde f)$ agrees with
the flow $\psi$ of Proposition~\ref{prop:entloc} on the images of the $H(\mu_i)$, hence everywhere. So $H(\tilde f)$ is an isomorphism and,
the compact objects generating $\T$, $\tilde f$ is an isomorphism. By Theorem~\ref{thm:translate} and Proposition~\ref{prop:entloc},
$e(\tilde f)=\ent_L(H(A)[\ph^{-1}],\psi)=\ent_L(H(A),\ph)=e(f)$. The second equality is Theorem~\ref{thm:telescope}, and the last
assertion follows from Proposition~\ref{prop:entloc}.}
\end{proof}

\nw{The entropy and the stable rank only coincide in degenerate cases.}

\begin{corollary}\label{cor:equality}
\nw{For every $f\colon A\to\Psi A$ we have $e(f)\le r(f)$, and $e(f)=r(f)$ if and only if either $r(f)=0$ or $e(f)=\infty$. In particular, if
$0<r(f)<\infty$, then $e(f)=0<r(f)$. The same holds for locally $L$-finite flows, with $\ent_L$ and $\hat r_L$.}
\end{corollary}

\begin{proof}
\nw{The inequality is Proposition~\ref{prop:entloc}(1), via Theorem~\ref{thm:translate}. If $r(f)<\infty$, then $e(f)=0$ by
Proposition~\ref{prop:telescopeB}, so equality holds exactly when $r(f)=0$. If $r(f)=\infty$, equality holds exactly when $e(f)=\infty$.}
\end{proof}

\nw{Both cases occur. If $f$ is locally nilpotent on probes, then $e(f)=r(f)=0$, and for the Bernoulli shift on $\bigoplus_{i\ge0}\Psi^{-i}C$ with
$C$ compact, $e=\rho(C)$ and $r=\infty$ when $\rho(C)>0$, while $e=r=\infty$ for the Bernoulli shift on an infinite coproduct of such objects.
Thus a positive entropy forces an infinite stable rank, and the entropy is a finer invariant precisely in this range: it is the
growth rate of the telescope, while the stable rank is its size.}

\subsection{Triangles}\label{subsec:triangles}

\nw{By Example~\ref{ex:admissible}, the entropy and the stable rank are admissible invariants, so Theorem~\ref{thm:tri} and
Corollary~\ref{cor:triR} apply to them. In particular, for a triangle $A'\xrightarrow{u}A\xrightarrow{v}A''\xrightarrow{w}\Sigma A'$ and a morphism of triangles
$\mathbf f=(f',f,f'')$ to its image under $\Psi$,
\[
e(f)=e_u(f)+e^v(f),\qquad e(f)+2\,e_w(\mathbf f)=e(f')+e(f''),
\]
and similarly for $r$. Entropy is subadditive on triangles, additive on pure triangles and on direct sums, and $e(f)=e(f'')$ if $A'$ is
compact.}

\section{Examples}\label{sec:examples}\label{sec:homological}\label{sec:special}\label{sec:k1}\label{sec:examplesR}

\nw{We compute the invariants in some algebraic situations. Most rank functions in the examples are given by homological functors with
values in a category with a length function, and then the entropy and the stable rank are computed in that category
(Subsection~\ref{subsec:transfer}). We apply this to endomorphisms, where both invariants come from a derived localization
(Subsection~\ref{subsec:endo}), relate integral rank functions to Krause's cohomological length functions (Subsection~\ref{subsec:integral}),
and treat self-extensions in stable module categories (Subsection~\ref{subsec:selfext}).}

\subsection{Rank functions given by homological functors}\label{subsec:transfer}\label{subsec:homologicalR}

\begin{remark}\label{rem:exact}\label{lem:exact}\label{lem:exactR}
\nw{Let $\G'$ be a locally finitely generated Grothendieck category, $F\colon\G\to\G'$ an exact functor which preserves directed unions of
subobjects, $\Th'$ an exact autoequivalence of $\G'$ with $F\Th\cong\Th'F$, and $\lambda$ a length function on $\G'$ with $\lambda\circ\Th'=\lambda$. Then
$L=\lambda\circ F$ is a length function on $\G$ with $L\circ\Th=L$: it is additive since $F$ is exact, and continuous on directed unions since $F$
preserves them. A $\Th$-flow $\ph$ on $M$ induces a $\Th'$-flow $F\ph\colon\Th'FM\cong F\Th M\to FM$. Since $F$ preserves images and sums of
subobjects, it maps the trajectories of $\ph$ to those of $F\ph$, $F(T_n(\ph,N))=T_n(F\ph,FN)$, and every finitely generated subobject of
$FM$ lies in some $FN$ with $N\le M$ finitely generated. Hence $\ent_L(\ph)=\ent_\lambda(F\ph)$ when $M$ is locally $L$-finite. If moreover $F$
preserves directed colimits, it maps the sequence defining $M[\ph^{-1}]$ to the one defining $FM[(F\ph)^{-1}]$, so
$\hat r_L(M,\ph)=\hat r_\lambda(FM,F\ph)$.}
\end{remark}

\nw{Let $\mathcal A$ be a locally finitely generated Grothendieck category with a length function $\lambda$ and an exact autoequivalence
	$\Th_{\mathcal A}$ with $\lambda\circ\Th_{\mathcal A}=\lambda$. Let $h\colon\T\to\mathcal A$ be a coproduct-preserving homological functor. By
	\cite[Corollary 2.4]{KrauseSmashing}, $h$ factors as $h\cong\hat h\circ H$ for an exact, coproduct-preserving functor
	$\hat h\colon\Mod\Tc\to\mathcal A$, unique up to isomorphism. In particular $\hat h$ preserves directed colimits. Suppose that
	$h\circ\Sigma^{-1}\cong\Th_{\mathcal A}\circ h$. Since $H\circ\Sigma^{-1}\cong S\circ H$, the uniqueness of the factorization gives
	$\hat h\circ S\cong\Th_{\mathcal A}\circ\hat h$, i.e.\ $\Th_{\mathcal A}$ plays the role of $S$ in $\mathcal A$. For $f\colon A\to\Sigma^kA$, the
	isomorphism $\Th_{\mathcal A}^{k}h(A)\cong h(\Sigma^{-k}A)$ composed with $h(\Sigma^{-k}f)$ is a $\Th_{\mathcal A}^{k}$-flow
	\[
	\psi\colon\Th_{\mathcal A}^{k}h(A)\to h(A),
	\]
	which corresponds to $\hat h(H(\Sigma^{-k}f))$ under these isomorphisms.
	In particular $h(A)[\psi^{-1}]$ is the colimit of $h(A)\to\Th_{\mathcal A}^{-k}h(A)\to\Th_{\mathcal A}^{-2k}h(A)\to\cdots$, which is $h$ applied to
	the sequence $A\xrightarrow{f}\Sigma^kA\xrightarrow{\Sigma^kf}\Sigma^{2k}A\to\cdots$, and
	$\hat r_\lambda(h(A),\psi)=\lambda\bigl(h(A)[\psi^{-1}]\bigr)$ as in Definition~\ref{def:stablerank}.}

\begin{proposition}\label{prop:transferR}\label{thm:transfer}
	\nw{Let $\mathcal A$ be a locally finitely generated Grothendieck category with a length function $\lambda$ and an exact autoequivalence
		$\Th_{\mathcal A}$ with $\lambda\circ\Th_{\mathcal A}=\lambda$, and let $h\colon\T\to\mathcal A$ be a coproduct-preserving homological functor with
		$h\circ\Sigma^{-1}\cong\Th_{\mathcal A}\circ h$ and $\lambda(h(C))<\infty$ for $C\in\Tc$. Then $\rho(g)=\lambda(\Img h(g))$ is a rank function on $\Tc$,
		$\bar\rho(X)=\lambda(h(X))$ for every $X\in\T$, and for $f\colon A\to\Sigma^kA$
		\[
		r(f)=\lambda\bigl(h(A[f^{-1}])\bigr)=\hat r_\lambda\bigl(h(A),\psi\bigr),\qquad e(f)=\ent^{\Th_{\mathcal A}^{k}}_\lambda\bigl(h(A),\psi\bigr),
		\]
		where $\psi\colon\Th_{\mathcal A}^{k}h(A)\cong h(\Sigma^{-k}A)\to h(A)$ is induced by $h(\Sigma^{-k}f)$. Similarly for every probe $\alpha$, with $\Img h(\alpha)$ in place
		of $h(A)$.}
\end{proposition}

\begin{proof}
	\nw{Since $h$ is exact on triangles, $\Img h(\Sigma^{-1}g)\cong\Th_{\mathcal A}\Img h(g)$, so $\lambda(\Img h(g))$ is invariant under $\Sigma$,
		and for a triangle $X\xrightarrow{g}Y\xrightarrow{g'}Z\to$ we get $\lambda(h(Y))=\lambda(\Ker h(g'))+\lambda(\Img h(g'))$, so $\rho$ is a rank function. By
		Remark~\ref{lem:exactR}, $\lambda\circ\hat h$ is a length function on $\Mod\Tc$. It restricts to $\rhot$ on $\modc\Tc$ by (H2), so it is $L$ by
		Theorem~\ref{thm:A}. Hence $\bar\rho(X)=\lambda(\hat hH(X))=\lambda(h(X))$, and the formula for $r(f)$ follows from
		Theorem~\ref{thm:telescope} and Remark~\ref{lem:exactR}. The formula for $e(f)$ follows from Remark~\ref{lem:exact}, applied to $F=\hat h$,
		$\Th=S^k$, $\Th'=\Th_{\mathcal A}^{k}$ and the flow $H(\Sigma^{-k}f)$, together with Theorem~\ref{thm:translate}. For a probe, we use that $\hat h$
		preserves images and Proposition~\ref{prop:ident}.}
\end{proof}

\nw{Proposition~\ref{prop:transferR} and its proof hold for an arbitrary $\Psi$ as in Section~\ref{sec:admissible}, if moreover
	$h\circ\Psi^{-1}\cong\Th'\circ h$ for an exact autoequivalence $\Th'$ of $\mathcal A$ with $\lambda\circ\Th'=\lambda$. Then $\hat h\circ S_\Psi\cong\Th'\circ\hat h$,
	and a $\Psi$-morphism $f$ gives a $\Th'$-flow $\psi\colon\Th'h(A)\cong h(\Psi^{-1}A)\to h(A)$, whose entropy and stable rank are $e(f)$ and $r(f)$.}

\nw{The twist disappears when $\Th_{\mathcal A}=\mathrm{id}$, i.e.\ when there is a natural isomorphism $\tau\colon h\Sigma\to h$. This happens for total theories
$h=\bigoplus_{i\in\Z}h_0\circ\Sigma^i$, where $h_0$ is a coproduct-preserving homological functor, for instance $\Hom(N,-)$ with $N$ compact. Then
$\psi=\tau^k_A\circ h(f)$ is an endomorphism of $h(A)$, the localization $h(A)[\psi^{-1}]$ is the colimit of $h(A)\xrightarrow{\psi}h(A)\xrightarrow{\psi}\cdots$,
and the image of $h(A)$ in it is $h(A)/\bigcup_n\Ker\psi^n$.}

\begin{example}\label{ex:homological}\label{ex:homologicalR}
\nw{Suppose $\Th_{\mathcal A}=\mathrm{id}$, given by $\tau$, and let $\psi=\tau^k_A\circ h(f)$.
\begin{enumerate}
\item[(a)] If $\mathcal A=\Mod S$ and $\lambda=\ell$ is the composition length, then $\rho$ is integral, $e(f)=\ent_\ell(h(A),\psi)$ is the algebraic entropy
of the $S[x]$-module $(h(A),\psi)$ \cite{SZ,SVV}, and $r(f)=\ell\bigl(h(A)/\bigcup_n\Ker\psi^n\bigr)$.
\item[(b)] If $S=K$ is a field, then $e(f)=\rk_{K[x]}(h(A),\psi)=\dim_{K(x)}h(A)\otimes_{K[x]}K(x)$ \cite[Section 4]{GBS} and
$r(f)=\dim_Kh(A)/\bigcup_n\Ker\psi^n$.
\item[(c)] $\T=D(\Bbbk)$, $h=H^*=\bigoplus_iH^i$, $\lambda=\dim_\Bbbk$, and $\tau$ the regrading isomorphism. Then
$\rho(C)=\dim H^*(C)$, $\bar\rho(A)=\dim H^*(A)$ and $r(f)=\dim H^*(A)/\bigcup_n\Ker H^*(f)^n$. For $A=\Bbbk[x]$ and $f$ the multiplication by
$x$, $r(f)=\infty$ and $e(f)=1$. For an automorphism $f$ of a compact $A$, $r(f)=\dim H^*(A)$ and $e(f)=0$.
\item[(d)] $\T=D(\Z)$, $h=H^*(-\otimes^{\mathbf L}\mathbb Q)$ with values in $\Mod\mathbb Q$, or $h=H^*(-\otimes^{\mathbf L}\mathbb F_p)$ with values in $\Mod\mathbb F_p$, with
$\lambda=\dim$ and $\tau$ given by regrading. These are the rank functions $\rho_{\mathbb Q}$ and $\rho_p$. Multiplication by a prime $p$ on $\Z$
has $\psi=p$ invertible on $H^*(\Z\otimes\mathbb Q)=\mathbb Q$ and $\psi=0$ on $H^*(\Z\otimes^{\mathbf L}\mathbb F_p)$, so $r(p)=1$ for $\rho_{\mathbb Q}$ and $r(p)=0$ for $\rho_p$.
\end{enumerate}}
\end{example}

\subsection{Endomorphisms and derived localization}\label{subsec:endo}

\nw{Let $k=0$, i.e.\ $\Psi=\mathrm{id}$, and let $\rho$ be given, as in Example~\ref{ex:homological}(b), by a coproduct-preserving homological functor
$h\colon\T\to\Mod K$ to vector spaces over a field $K$, with $h\Sigma\cong h$ and finite-dimensional on compact objects. For $f\in\End_\T(A)$ we get
$e(f)=\rk_{K[x]}(h(A),h(f))$, the rank of the $K[x]$-module $h(A)$ on which $x$ acts by $h(f)$.}

\begin{example}\label{ex:k0}
(a) $\T=D(\Bbbk)$ for a field $\Bbbk$, and $h=\bigoplus_iH^i\colon D(\Bbbk)\to\Mod\Bbbk$, the total cohomology. Then $\rho(C)=\dim_\Bbbk H^*(C)$. For
$A=\Bbbk[x]$, $\Bbbk[x,x^{-1}]$ or $\Bbbk(x)$ in degree $0$ and $f$ the multiplication by $x$, $h(A)=A$ is a $\Bbbk[x]$-module of rank $1$, so
$e(f)=1$. If $A$ has finite-dimensional total cohomology, $h(A)$ is a finite-dimensional, hence torsion, $\Bbbk[x]$-module, and
$e(f)=0$ for every $f$.

(b) $\T=D(R)$ for a commutative noetherian ring $R$, and $\mathfrak p$ a prime ideal with residue field $k(\mathfrak p)$. The
functor
\[
h_{\mathfrak p}=\bigoplus_{i\in\Z}H^i\bigl(-\otimes^{\mathbf L}_Rk(\mathfrak p)\bigr)\colon D(R)\to\Mod k(\mathfrak p)
\]
is homological, preserves coproducts, satisfies $h_{\mathfrak p}\Sigma\cong h_{\mathfrak p}$ (by regrading) and is finite-dimensional on
perfect complexes. The corresponding rank function on $\per(R)$ is $\rho_{\mathfrak p}(C)=\dim_{k(\mathfrak p)}H^*(C\otimes^{\mathbf L}_Rk(\mathfrak p))$.
For $f\in\End(A)$, $h_{\mathfrak p}(f)$ preserves each summand $H^i(A\otimes^{\mathbf L}_Rk(\mathfrak p))$, so
$e(f)=\sum_i\rk_{k(\mathfrak p)[x]}H^i(A\otimes^{\mathbf L}_Rk(\mathfrak p))$. If each $H^i(A\otimes^{\mathbf L}_Rk(\mathfrak p))$ is
finite-dimensional (e.g.\ $A\in D^-(\modc R)$), each summand is a torsion $k(\mathfrak p)[x]$-module and $e(f)=0$ for every $f$. For
$R=\Z$: the Pr\"ufer group $\Z(p^\infty)$ in degree $0$ has $\Z(p^\infty)\otimes^{\mathbf L}\mathbb F_p\cong\Sigma\mathbb F_p$ (from
$\operatorname{Tor}_1^\Z(\Z(p^\infty),\mathbb F_p)=\mathbb F_p$) and $\Z(p^\infty)\otimes^{\mathbf L}\Q=0$, so $e(f)=0$ for every endomorphism $f$,
for $\rho_p$ and for $\rho_0$. Similarly $\Q\otimes^{\mathbf L}\mathbb F_p=0$ and $\Q\otimes^{\mathbf L}\Q=\Q$, so $e\equiv0$ on $\End(\Q)$. On
the other hand, for $A=\Z[x]$ and $f$ the multiplication by $x$, $h_{\mathfrak p}(A)=k(\mathfrak p)[x]$ and $e(f)=1$.
\end{example}

\subsubsection*{Entropy as a derived localization}
Let $\Lambda$ be a dg algebra over a commutative ring $\Bbbk$, $\T=D(\Lambda)$, and
$\Lambda[x]=\Lambda\otimes_{\Bbbk}\Bbbk[x]$ with $x$ central of degree $0$.

\begin{lemma}\label{lem:lift}
Let $A\in D(\Lambda)$ and $f\in\End_{D(\Lambda)}(A)$. Choose a K-projective resolution $P$ of $A$
and a chain map $\pi\colon P\to P$ representing $f$, and let $P_\pi$ be $P$ with $x$ acting
as $\pi$. Then the isomorphism class of $P_\pi$ in $D(\Lambda[x])$ depends only on $(A,f)$.
We denote it by $A_f$. Its restriction to $\Lambda$ is $A$, with $x$ acting as $f$.
\end{lemma}

\begin{proof}
There is a short exact sequence of dg $\Lambda[x]$-modules
\[0\to P[x]\xrightarrow{\,x-\pi\,}P[x]\to P_\pi\to0,\] where $P[x]=P\otimes_\Lambda\Lambda[x]$, so
$P_\pi\cong\Cone(x-\pi)$ in $D(\Lambda[x])$. If $\pi'$ is homotopic to $\pi$, then
$x-\pi$ and $x-\pi'$ are homotopic $\Lambda[x]$-linear maps,
and homotopic maps have isomorphic cones. \unv{If $P'$ is another K-projective resolution, with $\pi'$ representing $f$,
a homotopy equivalence $u\colon P\to P'$ satisfies $\pi'u\simeq u\pi$, so $u[x]$ is a homotopy equivalence with
$(x-\pi')u[x]\simeq u[x](x-\pi)$, and again the cones are isomorphic.}
\end{proof}

\begin{remark}
$A_f$ is not the extension of scalars $A\otimes^{\mathbf L}_\Lambda\Lambda[x]$, but a quotient of it: by the proof, it is the cone of
$x-\pi$ on $P[x]=P\otimes_\Lambda\Lambda[x]$. For a module $M$ over a commutative ring $R$ and $\ph\in\End_R(M)$ this is the familiar
presentation $0\to M[x]\xrightarrow{x-\ph}M[x]\to M_\ph\to0$ of the $R[x]$-module $M_\ph$ defined by $\ph$. The extension of
scalars $A\otimes^{\mathbf L}_\Lambda\Lambda[x]$ itself restricts to $\bigoplus_{i\ge0}A$ with $x$ acting as the shift, i.e.\ to the Bernoulli
situation of Proposition~\ref{prop:basic}(6).
\end{remark}

For a dg $\Lambda[x]$-module $M$, multiplication by the central element $x$ of degree $0$ is a closed $\Lambda$-linear map
$M\to M$ of degree $0$, natural in $M$. It defines an endomorphism $x_M\in\End_{D(\Lambda)}(M|_\Lambda)$ of the restriction of $M$
to $\Lambda$, natural in $M\in D(\Lambda[x])$. By Lemma~\ref{lem:lift}, every pair $(A,f)$ is of this form, $(A,f)\cong(A_f|_\Lambda,x_{A_f})$.
\unv{Conversely $M\cong A_{x_M}$ with $A=M|_\Lambda$: if $Q$ is a K-projective resolution of $M$ over $\Lambda[x]$, then
$Q|_\Lambda$ is K-projective over $\Lambda$, since $\Lambda[x]$ is free over $\Lambda$, and Lemma~\ref{lem:lift} with $P=Q|_\Lambda$ and
$\pi=x$ gives $P_\pi=Q$.}

\begin{theorem}\label{thm:derived}
Let $K$ be a field, $\Lambda\to K$ a morphism of dg algebras ($K$ in degree $0$), and
$\rho(C)=\dim_KH^*(C\otimes^{\mathbf L}_\Lambda K)$ on $\per(\Lambda)$. For every $A\in D(\Lambda)$ and
$f\in\End(A)$,
\[
\begin{gathered}
e(f)=\dim_{K(x)}H^*\bigl(A_f\otimes^{\mathbf L}_{\Lambda[x]}K(x)\bigr),\\
r(f)=\dim_KH^*\bigl(A_f\otimes^{\mathbf L}_{\Lambda[x]}K[x,x^{-1}]\bigr).
\end{gathered}
\]
Hence $M\mapsto e(M|_\Lambda,x_M)$ restricts to the rank function on \unv{$\per(\Lambda[x])$} associated with
$\Lambda[x]\to K(x)$.
\end{theorem}

\begin{proof}
Here $h=H^*(-\otimes^{\mathbf L}_\Lambda K)$. With the notation of Lemma~\ref{lem:lift}, $P[x]$ is
K-projective over $\Lambda[x]$ and $P[x]\otimes_{\Lambda[x]}K[x]=(P\otimes_\Lambda K)[x]$. Applying
$-\otimes_{\Lambda[x]}K[x]$ to the triangle $P[x]\to P[x]\to P_\pi\to$ shows that
$A_f\otimes^{\mathbf L}_{\Lambda[x]}K[x]$ is the complex $P\otimes_\Lambda K$ with $x$ acting as
$\pi\otimes1$. Hence $H^*(A_f\otimes^{\mathbf L}_{\Lambda[x]}K[x])\cong h(A)$ as $K[x]$-modules, with
$x$ acting as $h(f)$.

Since $K(x)$ and $K[x,x^{-1}]$ are flat over $K[x]$,
$H^*(A_f\otimes^{\mathbf L}_{\Lambda[x]}K(x))\cong h(A)\otimes_{K[x]}K(x)$, whose dimension is
$e(f)$ by Example~\ref{ex:homological}(b), and $H^*(A_f\otimes^{\mathbf L}_{\Lambda[x]}K[x,x^{-1}])\cong h(A)[x^{-1}]$, whose dimension over $K$ is $r(f)$ by
Proposition~\ref{prop:transferR}.
\end{proof}

\begin{remark}\label{rem:derivedrank}
\nw{Theorem~\ref{thm:derived} shows that both invariants come from the same derived localization $\Lambda[x]\to K[x,x^{-1}]$. The $K[x^{\pm1}]$-module
$V=H^*(A_f\otimes^{\mathbf L}_{\Lambda[x]}K[x^{\pm1}])$ is the image of the telescope of $f$, and
\[
r(f)=\dim_KV,\qquad e(f)=\rk_{K[x^{\pm1}]}V .
\]
The stable rank is the size of $V$ over the base field, and the entropy its rank over the Laurent polynomial ring. Since a
$K[x^{\pm1}]$-module of finite dimension over $K$ is torsion, $r(f)<\infty$ forces $e(f)=0$. The rank function on $\per(\Lambda[x])$ is the
entropy, and the stable rank is not one, since $r(x)=\dim_KK[x^{\pm1}]=\infty$ for $x$ acting on $\Lambda$.}
\end{remark}

\nw{The entropy extends rank functions from $\per(\Lambda)$ to $\per(\Lambda[x])$.}

\begin{theorem}\label{thm:ext}
Let $\rho$ be any rank function on $\per(\Lambda)$ and put $e(M)=e(x_M)$ for $M\in D(\Lambda[x])$. Then $e$ restricts to a rank
function on $\per(\Lambda[x])$, \unv{integral if $\rho$ is,} which extends $\rho$ along $-\otimes_\Lambda\Lambda[x]$:
\[
e(C\otimes_\Lambda\Lambda[x])=\rho(C)\qquad(C\in\per(\Lambda)).
\]
\end{theorem}

\begin{proof}
We check the conditions (O1)--(O3) of Proposition~\ref{prop:rank-objects} on $\per(\Lambda[x])$. A triangle
$M'\to M\to M''\to$ in $D(\Lambda[x])$ restricts to a triangle in $D(\Lambda)$, and by naturality the endomorphisms $x_{M'}$,
$x_M$, $x_{M''}$ form an endomorphism of this triangle. So (O3) and (O2) follow from Theorem~\ref{thm:tri} and the consequences stated after it,
and (O1) from Proposition~\ref{prop:basic}(2). The last is Proposition~\ref{prop:basic}(6), since
$(C\otimes_\Lambda\Lambda[x])|_\Lambda=\bigoplus_\N C$ with $x$ acting as the shift. The objects with
$e<\infty$ contain $\Lambda[x]$ and are closed under shifts, cones and direct summands.
\unv{If $\rho$ is integral, then so is $e$, by Corollary~\ref{prop:values}.}
\end{proof}

\begin{remark}
This is the derived analogue of the extension of a length function from $R$-modules to
$R[X]$-modules in \cite{SVV} and of \cite[Theorem B]{VirAmenable}. In these papers a length function on $R$-modules
is extended to $R*G$-modules for an amenable group $G$, with value $L(K)$ on the induced module
$R*G\otimes_RK$. Here $\Lambda[x]$ plays the role of $R*G$, with the monoid $\N$ in place of $G$.
\end{remark}

\subsection{Integral rank functions and cohomological length functions}\label{subsec:integral}

\unv{Recall that an object $Z$ of $\T$ is \emph{endofinite} if $\Hom_\T(C,Z)$ has finite length as an $\End_\T(Z)$-module for
every $C\in\Tc$. Endofinite objects are pure-injective and are direct sums of indecomposable objects with local endomorphism
rings \cite{KrauseReichenbach}, \cite{CB}. By Brown representability, the injective objects of $\Mod\Tc$ are, up to
isomorphism, the $H(Z)$ with $Z$ pure-injective, and then $\Hom_\T(X,Z)\cong\Hom(H(X),H(Z))$ for every $X\in\T$
\cite[Corollary 1.10]{KrauseSmashing}. See also \cite[Corollary 6.7]{BennettTennenhaus}.}

\nw{Integral rank functions are described by endofinite objects, and this description extends to the rank of arbitrary objects.}

\begin{proposition}\label{prop:integral}\label{rem:kernel}
\nw{Let $\rho$ be an integral rank function on $\Tc$.
\begin{enumerate}
\item There is a family $(Z_j)_{j\in J}$ of indecomposable endofinite objects, stable under $\Sigma$ up to isomorphism, repetitions
allowed, and locally finite in the sense that for every $C\in\Tc$ only finitely many $\Hom_\T(C,Z_j)$ are non-zero, such that
\[
\rho(C)=\sum_{j\in J}\operatorname{length}_{\End Z_j}\Hom_\T(C,Z_j)\qquad(C\in\Tc).
\]
The family is unique up to isomorphism and a bijection of the index sets.
\item For every $X\in\T$,
\[
\bar\rho(X)=L(H(X))=\sum_{j\in J}\operatorname{length}_{\End Z_j}\Hom_\T(X,Z_j).
\]
\item $\bar\rho(X)=0$ if and only if $X$ lies in the localizing subcategory \[{}^\perp\{Z_j\}=\{X\mid\Hom_\T(X,Z_j)=0\text{ for all }j\}.\] In particular,
for $f\colon A\to\Sigma^kA$, $r(f)=0$ if and only if $A[f^{-1}]\in{}^\perp\{Z_j\}$.
\end{enumerate}}
\end{proposition}

\begin{proof}
\nw{(1) The existence is the theorem of Crawley-Boevey \cite{CB94}, in the form} \unv{\cite[Theorem 2.8]{CGMZ}}\nw{, together with}
\unv{\cite[Theorem 4.2]{CGMZ}}\nw{, where it is shown that every integral rank function has a unique decomposition into irreducible
ones. Each irreducible rank function corresponds to the $\Sigma$-orbit of one of the $Z_j$, which gives the uniqueness.

(2) For all $j$ the functions $L_j(M)=\operatorname{length}_{\End Z_j}\Hom(M,H(Z_j))$ are length functions on $\Mod\Tc$. They are additive since the objects $H(Z_j)$ are injective, and
upper continuous because the functors $\Hom(-,H(Z_j))$ turn every directed union into an inverse limit of a family of epimorphisms of modules of finite
length. The family $(L_j)$ is locally finite on $\modc\Tc$, since every finitely presented object is a quotient of some $H(C)$, so
$\sum_jL_j$ is a length function by Lemma~\ref{lem:sums}. This function coincides with $\rhot$ on $\modc\Tc$ by (1). By the
uniqueness in Theorem~\ref{thm:A} it follows that \begin{align*}L(X)&=L(H(X))=\sum_j\operatorname{length}_{\End Z_j}\Hom(H(X),H(Z_j))\\ &=\sum_j\operatorname{length}_{\End Z_j}\Hom(X,Z_j),\end{align*} where for the last equality we used the isomorphism  $\Hom(H(X),H(Z_j))\cong\Hom_\T(X,Z_j)$ (recall that $Z_j$ are pure-injective).

(3) The first assertion follows from (2). The class ${}^\perp\{Z_j\}$ is closed under coproducts, extensions and all shifts, so it is localizing. The last assertion follows from Theorem~\ref{thm:telescope}.}
\end{proof}

\begin{remark}\label{rem:cohfunctions}
\nw{Krause \cite{KrauseCLF} studies \emph{cohomological functions} $\chi\colon\operatorname{Ob}\C\to\N$ on an essentially small triangulated category $\C$: they are
additive on direct sums, vanish on some suspension of each object, and satisfy, along the long exact sequence
$\cdots\to X_0\to X_1\to\cdots$ of every triangle with $\chi(X_0)=0$, the inequalities $\sum_{i=0}^n(-1)^{i+n}\chi(X_i)\ge0$, with equality when $\chi(X_n)=0$
\cite[Definition 1.3]{KrauseCLF}. He shows that they correspond bijectively to additive functions on the abelianization $\modc\C$
which vanish on some suspension of each object \cite[Lemma 2.2]{KrauseCLF}, and that every such function is a unique locally finite
sum of irreducible ones, which correspond to the indecomposable endofinite cohomological functors \cite[Theorem 1.4]{KrauseCLF}. If
$\C=\Tc$, the latter are the functors $H(Z)$ for indecomposable endofinite objects $Z$ of $\T$ \cite[Remark 1.5]{KrauseCLF}.

Theorem~\ref{thm:CGMZ} is the shift-invariant, real-valued counterpart of \cite[Lemma 2.2]{KrauseCLF}. The two classes of functions
are disjoint, apart from $0$: a non-zero cohomological function is never shift-invariant, while a rank function never vanishes on a
suspension of a non-zero object. They are related by summing over orbits: if $\chi$ is cohomological and, for every $C\in\Tc$, only
finitely many $\chi(\Sigma^nC)$ are non-zero, then $\rho=\sum_{n\in\Z}\chi\circ\Sigma^n$ is an integral rank function, and every integral rank function
arises in this way (Proposition~\ref{prop:integral}). Krause's condition on alternating sums is the form taken, on objects, by the
decomposition of Lemma~\ref{prop:fiveterm}: if $\lambda$ is additive on $\modc\C$ and $\chi(X)=\lambda(H(X))$, then $\chi(X_i)=\lambda(\Img_{i-1})+\lambda(\Img_i)$ along the
long exact sequence of $H$, so the alternating sums telescope to $\lambda(\Img_n)\ge0$. The same computation, for shift-invariant $\lambda$,
gives the rank-nullity formula of Proposition~\ref{prop:barrho}(2). Theorem~\ref{thm:A} adds to this picture the extension from
$\modc\Tc$ to $\Mod\Tc$, and hence to all objects of $\T$, which is needed for the entropy and the stable rank of morphisms between
non-compact objects.}
\end{remark}

\begin{remark}\label{rem:krauseint}
\nw{In the language of \cite{KrauseCLF}, the functions
\[
C\longmapsto\operatorname{length}_{\End Z_j}\Hom_\T(C,Z_j)
\]
are the irreducible cohomological functions
$\chi_{H(Z_j)}$, and Proposition~\ref{prop:integral}(1) says that an integral rank function is a locally finite sum of $\Sigma$-orbits of
points of Krause's space $\operatorname{Sp}\Tc$ of cohomological functions, counted with multiplicities \cite[Theorem 1.4 and Remark 1.5]{KrauseCLF}. The
lengths are taken over $\End Z_j$, and not over a base ring, which is the weighted additivity of \cite[Proposition 3.1]{KrauseCLF}. For
instance, for a commutative ring $R$ and a prime $\mathfrak p$, the rank function $\rho_{\mathfrak p}(C)=\dim_{k(\mathfrak p)}H^*(C\otimes^{\mathbf L}_Rk(\mathfrak p))$ on $\per R$ is the
sum over the $\Sigma$-orbit of the point $\chi_{k(\mathfrak p)}$ of \cite[Theorem 4.4]{KrauseCLF}, since $\Hom(C,\Sigma^nk(\mathfrak p))\cong H^n(C^\vee\otimes^{\mathbf L}_Rk(\mathfrak p))$ for $C$ perfect
and the derived fibres of $C$ and $C^\vee$ have the same total dimension. If $\Tc$ is locally finite, the points of $\operatorname{Sp}\Tc$ are the
indecomposable objects \cite[Proposition 4.6]{KrauseCLF}, and the canonical rank function $\rho_\ell$ is the sum of all of them, each
$\Sigma$-orbit once. This gives another proof that $\rho_\ell$ is invariant under every triangulated autoequivalence, since these permute
the indecomposable objects (Example~\ref{ex:autoeq}(a)).}
\end{remark}

\subsection{Self-extensions}\label{subsec:selfext}

For $f\colon A\to\Sigma A$, e.g.\ $f\in\Ext^1(A,A)$, the morphisms $[\alpha,f]_n$ are built from
$\Sigma\alpha$ and $f\alpha$, then from $\Sigma[\alpha,f]_n$ and $f^{(n)}\alpha$, where
$f^{(n)}\in\Hom(A,\Sigma^nA)$ is the $n$-fold Yoneda power. The two invariants $e(f)\le r(f)$ behave
differently.

\begin{example}\label{ex:k1}
(a) \emph{Twisted Bernoulli shift.} For $C\in\Tc$, $A=\bigoplus_{i\ge0}\Sigma^{-i}C$ and
$f\colon A\to\Sigma A=\Sigma C\oplus A$ the inclusion, $e(f)=\rho(C)$, while $f^{(n)}$ is a split
monomorphism and $r(f)=L(H(A))$, which is infinite if $\rho(C)>0$.

(b) \emph{A compact object.} If $A$ is compact and $f\colon A\to\Sigma A$ is an isomorphism, then
$e(f)=0$ and $r(f)=\rho(A)$. For instance, let $G=\Z/2$, $\Bbbk$ a field of characteristic $2$ and
$\T$ the stable category of $\Bbbk G$-modules, whose compact objects are the finite-dimensional modules,
all isomorphic to $\Bbbk^n$ there, with $\Sigma\Bbbk\cong\Bbbk$. Take $\rho(\Bbbk^n)=n$ and $f$ a non-zero element
of the Tate cohomology group $\widehat{\Ext}{}^1_{\Bbbk G}(\Bbbk,\Bbbk)\cong\Bbbk$ \cite[Chapter VI]{BrownCoh}, \unv{\cite[Section 6]{Carlson}}. Here the stable category of finite-dimensional
modules is equivalent to the category of finite-dimensional vector spaces, since the only non-projective
indecomposable module is $\Bbbk$ and $\underline{\End}(\Bbbk)=\Bbbk$, and $\rho$ is the rank function of
Example~\ref{ex:homological}(b) for $h=\underline{\Hom}_{\Bbbk G}(\Bbbk,-)$, and a non-zero $f\colon\Bbbk\to\Sigma\Bbbk\cong\Bbbk$ is an
isomorphism.

(c) \emph{Modules in $D(R)$.} Let $\T=D(R)$ for a ring $R$ and let $A$ have cohomology bounded above,
e.g.\ $A$ a module and $f\in\Ext^1_R(A,A)$. For every perfect complex $C$,
$\Hom(C,\Sigma^nA)=0$ for $n\gg0$. By Proposition~\ref{prop:basic}(3), $e(f)=r(f)=0$ for every rank
function on $\per(R)$.
\end{example}

\begin{remark}
Example~\ref{ex:k1}(c) does not depend on how many modules are compact. For instance, let $R$ be left noetherian of finite
left global dimension $g$. Then every finitely generated module is perfect, but $\Hom(C,\Sigma^nA)=\Ext^n_R(C,A)=0$ for every
module $A$, every finitely generated module $C$ and $n>g$, and $e(f)=r(f)=0$ for every $f\in\Ext^1_R(A,A)$. Non-trivial values
require compact objects $C$ with $\Hom(C,\Sigma^nA)\neq0$ for infinitely many $n$. This is the situation of the stable module
category of a self-injective algebra, of singularity categories, and of $K(\operatorname{Inj}R)$ for a left noetherian ring $R$:
by \cite{KrauseStable} the compact objects of $K(\operatorname{Inj}R)$ are the injective resolutions $iC$ of the $C\in D^b(\modc R)$,
and for a finitely generated $C$ and any module $A$, $\Hom_{K(\operatorname{Inj}R)}(iC,\Sigma^n\,iA)=\Ext^n_R(C,A)$, because $iA$ is a
bounded below complex of injectives. Rank functions adapted to stable module categories are given below.
\end{remark}

\nw{We now give rank functions on stable module categories for which self-extensions have non-trivial invariants.}
Let $\Lambda$ be a finite-dimensional self-injective algebra over a field $\Bbbk$, and $\T=\operatorname{StMod}\Lambda$, the
stable category of all $\Lambda$-modules, with $\Sigma=\Omega^{-1}$. It is compactly generated and
$\T^c=\operatorname{stmod}\Lambda$ is the stable category of finitely generated modules (see \cite{Rickard} for group
algebras. The argument is the same for self-injective algebras). For modules $N,X$ we have
$\underline{\Hom}_\Lambda(\Omega^iN,X)=\widehat{\Ext}{}^i_\Lambda(N,X)$ (Tate cohomology) for $i\ge0$.

Call a finitely generated module $N$ \emph{$\Omega$-stable} if $\Omega N\cong N$ in $\operatorname{stmod}\Lambda$. If $M$ is
periodic, $\Omega^dM\cong M$, then $N=M\oplus\Omega M\oplus\dots\oplus\Omega^{d-1}M$ is $\Omega$-stable.

\begin{proposition}\label{prop:periodic}
Let $N$ be an $\Omega$-stable finitely generated $\Lambda$-module, with an isomorphism $\sigma\colon\Omega N\to N$ in
$\operatorname{stmod}\Lambda$. Then
\[
\rho_N(C)=\dim_\Bbbk\underline{\Hom}_\Lambda(N,C)\qquad(C\in\operatorname{stmod}\Lambda)
\]
is a rank function on $\operatorname{stmod}\Lambda$, with $\rho_N(g)=\dim_\Bbbk\Img\underline{\Hom}(N,g)$ on morphisms. For a
$\Lambda$-module $A$, $k\in\Z$ and $f\colon A\to\Sigma^kA$ in $\operatorname{StMod}\Lambda$ (for $k=1$, an element of
$\widehat{\Ext}{}^1_\Lambda(A,A)=\Ext^1_\Lambda(A,A)$),
\[
\begin{gathered}
e(f)=\rk_{\Bbbk[x]}\bigl(\underline{\Hom}_\Lambda(N,A),\ \psi\bigr),\\
r(f)=\dim_\Bbbk\underline{\Hom}_\Lambda(N,A)\big/\textstyle\bigcup_n\Ker\psi^n,
\end{gathered}
\]
where $\psi(u)=\Sigma^{-k}(f\circ u)\circ\sigma^{-k}$, i.e.\ $u\colon N\to A$ is sent to the composite
$N\cong\Omega^kN\xrightarrow{\Omega^k(f u)}\Omega^k\Sigma^kA=A$.
\end{proposition}

\begin{proof}
Let $h=\Hom_\T(N,-)$. Since $N$ is compact, $h$ is a coproduct-preserving homological functor $\T\to\Mod\Bbbk$, finite-dimensional
on $\T^c$ because $\operatorname{stmod}\Lambda$ is Hom-finite, and $\tau_X\colon h(\Sigma X)=\Hom(N,\Sigma X)\cong\Hom(\Omega N,X)
\xrightarrow{\sigma^{-1*}}\Hom(N,X)$ is a natural isomorphism. Example~\ref{ex:homological}(b) applies, and
$\tau^k_A\circ h(f)$ is the map $\psi$ described.
\end{proof}

If $M$ is periodic of period $d$ and $N=\bigoplus_{i<d}\Omega^iM$, then
$\underline{\Hom}(N,A)=\bigoplus_{i<d}\widehat{\Ext}{}^i_\Lambda(M,A)$, and $\psi$ is the Yoneda product with $f$ followed by the
periodicity isomorphism.

\begin{example}\label{ex:periodic}
(a) $\Lambda=\Bbbk[t]/(t^n)$, $n\ge2$. The indecomposable non-projective modules are $J_i=\Bbbk[t]/(t^i)$, $1\le i<n$, and
$\Omega J_i\cong J_{n-i}$ \cite[Chapter VI]{ARS}, so $N=J_1\oplus J_{n-1}$ is $\Omega$-stable. One computes
$\dim\underline{\Hom}(J_a,J_b)=\min(a,b)-\max(0,a+b-n)$, so $\rho_N(J_i)=1+1=2$ for all $1\le i<n$: $\rho_N$ is twice the
number of non-projective indecomposable summands.

(b) $\Lambda=\Bbbk[t]/(t^2)$, i.e.\ $\Bbbk C_2$ in characteristic $2$. Here $\Omega\Bbbk\cong\Bbbk$, so $N=\Bbbk$ is $\Omega$-stable.
Every module is $F\oplus V$ with $F$ free and $V$ a $\Bbbk$-vector space with $t$ acting as $0$, and $\operatorname{StMod}\Lambda$
is equivalent to $\Mod\Bbbk$ (with $\Sigma=\mathrm{id}$) via $A\mapsto V=\underline{\Hom}(\Bbbk,A)$. Then
$\widehat{\Ext}{}^1(A,A)=\End_\Bbbk(V)$, and for $f$ corresponding to $\psi\in\End_\Bbbk(V)$, $e(f)=\rk_{\Bbbk[x]}(V,\psi)$. For
instance, if $V=\Bbbk[x]$ and $\psi$ is multiplication by $x$, then $e(f)=1$ and $r(f)=\infty$.

(c) $G$ a finite group and $\operatorname{char}\Bbbk=p$ dividing $|G|$. If $E\le G$ is cyclic of order $p$, the induced
module $M=\Bbbk\uparrow_E^G=\Bbbk G\otimes_{\Bbbk E}\Bbbk$ is periodic \unv{\cite[Section 11]{Carlson}}, \unv{\cite[Chapter 5]{Benson}}: induction is exact and preserves projectives, so it
commutes with $\Omega$ up to projective summands, and $\Omega_E^2\Bbbk\cong\Bbbk$. Hence $N=M\oplus\Omega M$ is $\Omega$-stable,
and every such $G$ carries rank functions $\rho_N$ on $\operatorname{stmod}\Bbbk G$. If $G$ itself is a cyclic $p$-group,
take $N=\Bbbk\oplus\Omega\Bbbk$ (or $N=\Bbbk$ if $|G|=2$): then $\rho_N(C)=\dim\widehat H^0(G,C)+\dim\widehat H^1(G,C)$, in terms of Tate cohomology \cite[Chapter VI]{BrownCoh}, and
$e(f)$ is the rank over $\Bbbk[x]$ of $\widehat H^0(G,A)\oplus\widehat H^1(G,A)$ with $x$ acting through the cup product with
$f\in\widehat{\Ext}{}^1_{\Bbbk G}(A,A)$ and periodicity.
\end{example}

\section*{Acknowledgement}
During the preparation of this work the author used Claude Opus 5.5 (Anthropic),
for discussing proofs and examples, searching and checking the literature, and editing the
\LaTeX{} source. The author takes full responsibility for the content of the paper.

This work was supported by a grant of the Ministry
of Research, Innovation and Digitization, CNCS - UEFISCDI, project number
PN-IV-P1-PCE-2023-0060, within PNCDI IV.

\end{document}